%% file: manuscript-amspreprint.tex
\PassOptionsToPackage{frozencache}{minted}
\IfFileExists{./prepreamble-amspreprint.sty}{\RequirePackage[packages,theorems,changes]{prepreamble-amspreprint}}{}

\makeatletter
\providecommand*{\input@path}{}\edef\input@path{{./scoop-latex/}\input@path}
\makeatother
\PassOptionsToPackage{style = authoryear-comp, backend = biber, dashed = false}{biblatex}
\PassOptionsToPackage{commentmarkup = footnote}{changes}
\PassOptionsToPackage{ngerman, english}{babel}
\PassOptionsToPackage{autostyle = true}{csquotes}
\RequirePackage{algpseudocode}    

\documentclass[]{amsart}

\RequirePackage{biblatex}
\RequirePackage{ltxcmds}
\IfFileExists{./preamble-amspreprint.sty}{\RequirePackage[packages,theorems,changes]{preamble-amspreprint}}{}

\usepackage{scoop-local}

\IfFileExists{./postpreamble-amspreprint.sty}{\RequirePackage[packages,theorems,changes]{postpreamble-amspreprint}}{}

\makeatletter
\@ifpackageloaded{changes}{
\definechangesauthor[name = {Roland Herzog}, color = {TolVibrantOrange}]{RH}
\definechangesauthor[name = {Kirk M. Soodhalter}, color = {red!80!black}]{KMS}
}{}
\makeatother        

\makeatletter
\@ifpackageloaded{hyperref}{%
	\hypersetup{
		pdftitle = {A Unified View of Residual Norm Minimizing Krylov Subspace Methods},
		pdfauthor = {Roland Herzog, Kirk M. Soodhalter},
		pdfkeywords = {generalized minimal residual method, GMRES, MINRES, preconditioning},
		pdfcreator = {Created using the Scoop Template Engine version 1.6.0.}
	}
}{
	\pdfinfo{
		/Title (A Unified View of Residual Norm Minimizing Krylov Subspace Methods)
		/Author (Roland Herzog, Kirk M. Soodhalter)
		/Subject ()
		/Keywords (generalized minimal residual method, GMRES, MINRES, preconditioning)
		/Creator (Created using the Scoop Template Engine version 1.6.0.)
	}
}
\makeatother

\title[Unified View of Residual Norm Minimizing Krylov Subspace Methods]{A Unified View of Residual Norm Minimizing Krylov Subspace Methods}

\author[R. Herzog]{Roland Herzog\orcidlink{0000-0003-2164-6575}}
\address[R. Herzog]{Interdisciplinary Center for Scientific Computing, Heidelberg University, 69120 Heidelberg, Germany and Institute for Mathematics, Heidelberg University, 69120 Heidelberg, Germany}
\email{\detokenize{roland.herzog@iwr.uni-heidelberg.de}}
\urladdr{https://scoop.iwr.uni-heidelberg.de}

\author[K. M. Soodhalter]{Kirk M. Soodhalter\orcidlink{0000-0003-0612-1199}}
\address[K. M. Soodhalter]{Trinity College Dublin, The University of Dublin, Ireland}
\email{\detokenize{ksoodha@maths.tcd.ie}}
\urladdr{http://math.soodhalter.com}

\date{}

\dedicatory{}

\begin{document}

% Insert the abstract.
\begin{abstract}
\input{abstract.tex}
\end{abstract}

% Insert the keywords.

% Insert the Mathematics Subject Classification.
\makeatletter
\ltx@ifpackageloaded{hyperref}{%
\subjclass[2020]{\href{https://mathscinet.ams.org/msc/msc2020.html?t=65F08}{65F08}, \href{https://mathscinet.ams.org/msc/msc2020.html?t=65F10}{65F10}, \href{https://mathscinet.ams.org/msc/msc2020.html?t=65M22}{65M22}}
}{%
}
\makeatother

% Typeset the opening page.
\maketitle

% Insert the document body.
\input{content.tex}

% Insert the appendix.
\appendix
\input{appendix.tex}

% Insert the bibliography.
\printbibliography

\end{document}

%% file: abstract.tex
The generalized minimal residual method (\gmres) introduced in 1986 by Saad and Schultz is arguably the most popular iterative solver for linear systems with non-singular but otherwise generic matrices.
Most implementations and analyses of the method understand the minimization of the residual norm in terms of the norm induced by the standard $\ell_2$-inner product.
In addition, the distinction of left-, right- and split-preconditioning has led to an unfortunate and confusing variety of \gmres implementations.
This requires the mindful user to delve deep into documentations and source code to understand precisely which variant and stopping criterion is being applied.

In this paper, we re-derive \gmres from first principles laid out by Saad and Schultz.
We emphasize that the choice of preconditioner, and the choice of inner product-induced norm for residual minimization are two distinct ideas; a fact that is not reflected by the majority of available \gmres implementations.
We refer to the method ensuing from these first principles as \enquote{canonical} \gmres.
Our derivation provides a unified view and analysis of residual norm minimizing Krylov subspace methods and it untangles the variety of \gmres variants in the literature.
It is guided by a separation of primal (solution-type) and dual (residual-type) vectors, a distinction necessary in infinite dimensions but undoubtedly helpful also for discretized, finite-dimensional linear systems.
We provide a reference implementation of canonical \gmres in \matlab/\octave and \python.

%% file: content.tex
\section{Introduction and Justification}
\label{section:introduction}

The generalized minimal residual method (\gmres) introduced in \cite{SaadSchultz:1986:1} is arguably the most popular iterative solver for linear systems $A \, x = b$ with non-singular but otherwise generic matrices, real or complex.
The authors outlined the method as follows (the emphases being ours):
\begin{quotation}
	We present an iterative method for solving linear systems, which has the property of \textbf{minimizing} at every step the \textbf{norm of the residual} vector over a Krylov subspace.
	The algorithm is derived from the \textbf{Arnoldi process} for constructing an $\ell_2$-orthogonal basis of \textbf{Krylov subspaces}.
\end{quotation}
We note that in this description, a norm is mentioned but not specified, and the standard $\ell_2$-inner product is proposed for the Arnoldi orthogonalization.
Although not explicitly stated, the norm in which the residual vector is minimized is also assumed to be the standard norm.
While preconditioning is used in the experiments, it is not considered explicitly in the proposal of the method.

Most implementations of \gmres follow this by performing the orthogonalization and optimization in the sense of the standard inner product.
Preconditioning is implemented either as right"=preconditioning (where effectively, unpreconditioned \gmres is applied to $A \, P^{-1} y = b$) or left"=preconditioning (where effectively, unpreconditioned \gmres is applied to $P^{-1} \! A \, x = P^{-1} b$), or a combination of both; see, for example, \cite[Section~9.3]{Saad:2003:1}.

Many of the problems to which \gmres (or other Krylov subspace methods) is applied originate from an operator equation with $\cA \in \cL(X,\dualSpace{X})$ being a bounded, invertible linear map from a real Hilbert space~$X$ into its dual~$\dualSpace{X}$, rather than an endomorphism of the space~$X$.
This is the case, for instance, for many stationary partial differential equations; the discretization thereof produces a finite-dimensional linear system.
Additional properties of $\cA$ can be readily interpreted.
For instance, $\cA$ is often self-dual, \ie, $\cA = \dualmap{\cA}$, which translates as the matrix~$A$ representing~$\cA$ being symmetric.
A second motivation to consider the setting $\cA \in \cL(X,\dualSpace{X})$ arises from interpolation problems, where, \eg, a polynomial of maximal degree~$n \in \N_0$ is fit to $n+1$ data points $(t_i,y_i)\in \R \times \R$ for $i = 0, \ldots, n$.
Each data point generates a point evaluation functional, \ie, an element of the dual~$\dualSpace{X}$ of the space~$X$ of polynomials of degree at most~$n$.
More specifically, when $\family{\varphi_j}_j$ for $j = 0, \ldots, n$ is a basis for~$X$, then the matrix~$A$ representing~$\cA$ has entries $a_{ij} = \varphi_j(t_i)$.
Clearly, in this setting, the matrix~$A$ is generically non-symmetric.

For problems in a complex vector space~$X$, we argue that in place of the dual~$\dualSpace{X}$ it is natural from a numerical linear algebra perspective to work with the conjugate dual, or antidual space~$\antiDualSpace{X}$.
Among other consequences, this choice is what preserves the Hermitianness of a matrix regardless of the basis.
We collect the reasons for this choice in \cref{subsection:why-the-antidual-space}.

With this natural setting of $\cA \in \cL(X,\antiDualSpace{X})$ in mind, we aim to rederive \gmres according to the principles laid out by Saad and Schultz.
In doing so, however, we must be attentive to the fact that the primal and antidual spaces $X$ and $\antiDualSpace{X}$ are distinct spaces, even though their finite dimensions agree.
Deriving \gmres in this setting according to the above principles carries with it many consequences.
Fundamentally, primal and antidual quantities are separate and cannot be added.
Typical \pq{primal} quantities are the solution~$\pq{\bx}$ and iterates~$\pq{\bx_k}$ approximating it.
Typical \aq{antidual} quantities are the right-hand side~$\aq{\bb}$ and the residuals~$\aq{\br_k} = \aq{\bb} - \cA \, \pq{\bx_k}$.

The proposal of \gmres calls for a Krylov subspace, and in this setting, a preconditioner $\cP \in \cL(X,\antiDualSpace{X})$ is required to even build such spaces.
In addition, the optimization and orthogonalization components call for two inner products~$\cM \in \cL(X,\antiDualSpace{X})$ and $\cW \in \cL(X,\antiDualSpace{X})$.
These preliminary considerations are enough to follow the principles of Saad and Schultz and to derive what we call \emph{canonical} \gmres.

The resulting algorithm is not new and has been presented in the literature in special cases and under names such as \gmres in a non-standard inner product, or as \emph{weighted \gmres}; see for instance \cite{CaiWidlund:1992:1,XuCai:1992:1,Essai:1998:1,ChanChowSaadYeung:1998:1,ChenKincaidYoung:1999:1,KlawonnStarke:1999:1,SarkisSzyld:2007:1,GuettelPestana:2014:1,Spillane:2024:1}, wherein the idea is expanded upon.
There are a number of further papers that employ this idea for particular use cases.
In addition, \cite{ArioliLoghinWathen:2004:1,Kirby:2010:1} introduced the idea of using mapping properties of~$\cA$ for analysis purposes, and \cite{GuennelHerzogSachs:2014:1,MalekStrakos:2015:1,GillesTownsend:2019:1} pointed out the role of the preconditioner in devising Krylov subspace methods with the natural Hilbert space setting in mind.

In this work, we go beyond.
Deriving from first principles, we demonstrate that both the preconditioner~$\cP$ and a single inner product~$\cM$ are necessary for a full description and understanding of \gmres.
In particular, both are required to achieve a convergence that is invariant under a transformation of bases.
Our presentation also clearly delineates the distinct roles of these components; see \cref{remark:roles-of-preconditioner-and-inner-product}.
Historically we have called $\cP$ the preconditioner.
This is a bit of a misnomer, as it does not simply define a mapping $\aq{v} \mapsto \cA \, \cP^{-1}\aq{v}$ that is \enquote{well conditioned}.
The goal is often to additionally create an endomorphism $\cA \, \cP^{-1}$ with, \eg, tight eigenvalue clustering or better normality properties (\cf \Cref{subsection:short-recursion-and-normality}) or closeness to the identity endomorphism.
Although this may indeed confer beneficial effects on the condition of some computations within a Krylov subspace iteration, the analysis more often concerns convergence rates (a~priori or a~posteriori) of the method in exact arithmetic rather than in finite precision (see \Cref{section:convergence-analysis}).
However, we note that more fundamentally, the choice of $\cP$ determines the Krylov subspaces being built by determining how the dual Krylov subspace is mapped to the primal \cf \eqref{eq:relation-primal-and-dual-Krylov-subspaces} thereby determining how the method explores the solution space.
On the other hand, the inner product~$\cM$ determines the metric in which the magnitude of the residual is minimized and measured.

This paper is structured as follows.
In \cref{section:preliminaries}, we establish the notation and the primal/dual framework used throughout.
We rederive \gmres from first principles in \cref{section:canonical-gmres} and present it as \cref{algorithm:gmres}.
With our nomenclature in place, we also provide a more thorough literature review in \cref{section:variants-of-gmres-in-the-literature}.
In \cref{section:further-observations-using-the-canonical-form-of-gmres}, we explore how these principles filter down to short recurrence methods, flexible preconditioning, and dimensional consistency.
\Cref{section:convergence-analysis} collects selected convergence results and presents or extends them to the setting of canonical \gmres.
In \cref{section:subgmres} we describe a refined implementation which allows the norms of individual residual subvectors to be monitored, with applications to saddle-point problems.
\Cref{section:numerical-experiments} contains numerical experiments.
We close in \cref{section:conclusion} with open questions and directions for future work.
Our implementation of canonical \gmres, along with code generating the experiments in this paper, is publicly available \cite{HerzogSoodhalter:2026:2}.

Readers interested in real linear systems only may simply ignore complex conjugates and read \enquote{Hermitian} as \enquote{symmetric} or \enquote{transpose}, respectively.
They may likewise read \enquote{antidual space} as \enquote{dual space}, since the two spaces coincide when the scalars are real.
Where further adjustments are necessary, they are pointed out.

\section{Preliminaries}
\label{section:preliminaries}

We introduce the primal and antidual spaces and their representation in coordinates in \cref{subsection:primal-and-antidual-spaces}, inner products and the associated Riesz isomorphisms in \cref{subsection:inner-products-and-riesz-isomorphisms}, and our notational conventions in \cref{subsection:notational-conventions}, and we close with the reasons for working with the antidual space in \cref{subsection:why-the-antidual-space}.

\subsection{Primal and Antidual Spaces}
\label{subsection:primal-and-antidual-spaces}

Throughout the paper, we consider linear systems $\cA \, \pq{\bx} = \aq{\bb}$.
Although many of our results extend to infinite dimensions, to avoid technical difficulties, we restrict our considerations to finite-dimensional vector spaces~$X$ over the field~$\C$ (or~$\R$) with \emph{antidual}~$\antiDualSpace{X}$, a choice we motivate in \cref{subsection:why-the-antidual-space}.
The linear system is described by a non-singular (invertible) $\cA \in \cL(X,\antiDualSpace{X})$ and right-hand side $\aq{\bb} \in \antiDualSpace{X}$.
The expression $\cL(X,\antiDualSpace{X})$ is taken to mean linear maps from $X$ into $\antiDualSpace{X}$.

The duality pairing between elements of $X$, termed \pq{primal} quantities, and elements of $\antiDualSpace{X}$, referred to as \aq{antidual} quantities, is denoted by $\dual{\pq{\bx}}{\aq{\br}}_{X,\antiDualSpace{X}}$ or $\dual{\aq{\br}}{\pq{\bx}}_{\antiDualSpace{X},X}$ instead of $\aq{\br}(\pq{\bx})$.
Since the spaces are understood from context, we omit the subscripts and write $\dual{\pq{\bx}}{\aq{\br}}$ or $\dual{\aq{\br}}{\pq{\bx}}$.

We could continue to present everything in the language of operators and abstract, albeit finite-dimensional inner-product spaces~$X$.
Indeed, Krylov subspace methods are often called \enquote{matrix-free} methods, and this can be thought of as communicating that they can be expressed in that language.
Nevertheless, we move to the more familiar matrix-vector notation now.
To this end, let $n \coloneqq \dim X$ and let $\family{\pq{\bvarphi_j}}$ denote a basis for~$X$.
Primal vectors~$\pq{\bx}$ are encoded by their coefficient vectors~$\pq{x} \in \C^n$ \wrt this basis, \ie, $\pq{\bx} = \sum_{j=1}^n \pq{x_j} \, \pq{\bvarphi_j}$.

As a matter of convenience, we consider the basis $\family{\aq{\bpsi_i}}$ of the antidual space~$\antiDualSpace{X}$ to be dual to the basis of~$X$.
Two bases $\family{\pq{\bvarphi_j}}$ and $\family{\aq{\bpsi_i}}$ are dual if $\dual{\aq{\bpsi_i}}{\pq{\bvarphi_j}} = \delta_{ij}$ holds, where $\delta_{ij}$ is the Kronecker delta.
Such a basis of~$\antiDualSpace{X}$ exists and is unique, since an antilinear functional is determined by its values on a basis of~$X$.
This implies that the duality pairing for $\aq{\br}$ and $\pq{\bx}$, represented by coefficient vectors $\aq{r}$ and $\pq{x}$, respectively, takes the form
\begin{equation}
	\label{eq:dual-pairing}
	\dual{\aq{\br}}{\pq{\bx}}
	=
	\dual{\aq{r}}{\pq{x}}
	=
	\aqsup{r}{\transp} \complexconjugate{\pq{x}}
	.
\end{equation}
Since an element of~$\antiDualSpace{X}$ is an antilinear functional, the pairing is \emph{antilinear in the \pq{primal} argument} and linear in the \aq{antidual} one.
Although this is so wherever the primal argument stands, we write dual pairings consistently with the antidual argument first.

We denote the representation matrix of $\cA \in \cL(X,\antiDualSpace{X})$ \wrt the bases $\family{\pq{\bvarphi_j}}$ and $\family{\aq{\bpsi_i}}$ by $A \in \C^{n \times n}$, \ie, we have $\cA \, \pq{\bx} = \sum_{i=1}^n \sum_{j=1}^n a_{ij} \, \pq{x_j} \, \aq{\bpsi_i}$ and $a_{ij} = \dual{\cA \, \pq{\bvarphi_j}}{\pq{\bvarphi_i}}$.
The problem $\cA \, \pq{\bx} = \aq{\bb}$ under consideration is then represented by the matrix-vector equation
\begin{equation}
	\label{eq:linear-system:matrix-vector-form}
	A \, \pq{x}
	=
	\aq{b}
	.
\end{equation}
Notice that although both are vectors in~$\C^n$, we distinguish between \pq{primal} coefficient vectors, representing elements of~$X$, and \aq{antidual} coefficient vectors representing vectors in~$\antiDualSpace{X}$.
The only operation that can be performed between them is the duality pairing~\eqref{eq:dual-pairing}.
In particular, primal and antidual vectors can never be added.

\subsection{Inner Products and Riesz Isomorphisms}
\label{subsection:inner-products-and-riesz-isomorphisms}

In the abstract space~$X$, inner products $\inner{\cdot}{\cdot}_\cW$ are in bijective correspondence with conjugate self-dual, positive-definite operators $\cW \in \cL(X,\antiDualSpace{X})$.
Conjugate self-duality of~$\cW$ means $\dual{\cW \, \pq{\by}}{\pq{\bx}} = \complexconjugate{\dual{\cW \, \pq{\bx}}{\pq{\by}}}$.
Since the representation matrix~$W$ of~$\cW$ has entries $w_{ij} = \dual{\cW \, \pq{\bvarphi_j}}{\pq{\bvarphi_i}}$ and $\dual{\cW \, \pq{\by}}{\pq{\bx}} = \pqsup{x}{\hermitian} W \pq{y}$ holds, we have that~$\cW$ is conjugate self-dual if and only if $W$ is Hermitian.
Therefore, we simply say that~$\cW$ is Hermitian if it is conjugate self-dual.

Recall that (in the complex setting) $\cW$ is Hermitian if and only if it is real on the diagonal, \ie, $\dual{\cW \, \pq{\bx}}{\pq{\bx}} \in \R$ for all $\pq{\bx} \in X$; see, for instance, \cite[Lemma~11.18]{LiesenMehrmann:2025:1}.
Then $\cW$ is positive definite if $\dual{\cW \, \pq{\bx}}{\pq{\bx}} > 0$ holds for all $\pq{\bx} \in X \setminus \set{0}$.
In this case, the inner product induced by the Hermitian, positive-definite~$\cW$ is given by
\begin{equation}
	\label{eq:inner-product-induced-by-W}
	\inner{\pq{\bx}}{\pq{\by}}_\cW
	\coloneqq
	\dual{\cW \, \pq{\by}}{\pq{\bx}}
	=
	\pqsup{x}{\hermitian} W \pq{y}
	.
\end{equation}
Notice that we adopt the convention that all inner products are antilinear in the first argument.
The operation $\pq{\bx} \mapsto \cW \, \pq{\bx}$ is a linear and bijective map from $X$ onto $\antiDualSpace{X}$.
It is called the Riesz isomorphism associated with the inner product~$\inner{\cdot}{\cdot}_\cW$.
When the antidual space~$\antiDualSpace{X}$ is endowed with the natural inner product
\begin{equation}
	\label{eq:inner-product-on-antidual-space-induced-by-W}
	\inner{\aq{\br}}{\aq{\bs}}_{\cW^{-1}}
	\coloneqq
	\dual{\aq{\bs}}{\cW^{-1} \aq{\br}}
	=
	\inner{\cW^{-1} \aq{\br}}{\cW^{-1} \aq{\bs}}_\cW
	=
	\aqsup{r}{\hermitian} W^{-1} \aq{s}
	,
\end{equation}
then $\cW$ becomes a linear isometry between the inner product spaces $(X,\inner{\cdot}{\cdot}_\cW)$ and $(\antiDualSpace{X},\inner{\cdot}{\cdot}_{\cW^{-1}})$.
Moreover, $W$ becomes a linear isometry between the associated coefficient spaces $(\C^n,\inner{\cdot}{\cdot}_W)$ and its antidual $(\C^n,\inner{\cdot}{\cdot}_{W^{-1}})$.

The notions of Hermitian and positive-definite maps pertain to elements of $\cL(X,\antiDualSpace{X})$, which induce sesquilinear forms and inner products.
For an \emph{endomorphism}, we use a separate term: we call $\cC \in \cL(\antiDualSpace{X})$ a \emph{positive endomorphism} \wrt the inner product \eqref{eq:inner-product-on-antidual-space-induced-by-W} if $\inner{\cC \, \aq{\br}}{\aq{\br}}_{\cW^{-1}} > 0$ (and, in particular, real) holds for all $\aq{\br} \in \antiDualSpace{X} \setminus \set{0}$, and analogously for an endomorphism of~$X$ \wrt the inner product \eqref{eq:inner-product-induced-by-W}.
Over a complex vector space, this positivity already forces $\cC$ to be self-adjoint \wrt the respective inner product, \ie, $\inner{\cC \, \aq{\br}}{\aq{\bs}}_{\cW^{-1}} = \inner{\aq{\br}}{\cC \, \aq{\bs}}_{\cW^{-1}}$ for all $\aq{\br}, \aq{\bs} \in \antiDualSpace{X}$; see again \cite[Lemma~11.18]{LiesenMehrmann:2025:1}.
Over a real vector space it does not, and we then include self-adjointness in the definition, so that a positive endomorphism is self-adjoint with positive eigenvalues in either case.

\subsection{Notational Conventions}
\label{subsection:notational-conventions}

We adopt one further convention, for brevity, relevant only in the complex setting.
Since the genuine dual space plays no role in what follows, apart from \cref{subsection:why-the-antidual-space}, we allow ourselves to say simply \enquote{dual} in place of \enquote{antidual} wherever no confusion can arise --- as in \enquote{dual Krylov subspace}, or in speaking of \aq{dual} quantities.
We may, however, at times for emphasis still write \enquote{antidual} explicitly.

We work exclusively with matrices and vectors from this point forward.
In a slight abuse of notation, however, we occasionally see fit to write $A \in \cL(X,\antiDualSpace{X})$ or $A^\hermitian \in \cL(X,\antiDualSpace{X})$ to remind the reader of the type of linear map a matrix stands for.
Our convention is that all matrices denoted by an upper-case letter, notably $A$ and $P$, $W$ and $M$, are taken to represent elements of $\cL(X,\antiDualSpace{X})$.
Consequently, inverses such as $M^{-1}$ are elements of $\cL(\antiDualSpace{X},X)$.
The only exceptions to this rule are the letters $B$ and $C$, which we reserve to denote endomorphisms $B \in \cL(X)$ and $C \in \cL(\antiDualSpace{X})$.
Scalar quantities in $\C$ (or $\R$) are denoted by lower-case Greek letters such as~$\alpha$.
Vectors in $\C^n$ that we are not interpreting as coefficient vectors \wrt the bases of $X$ or $\antiDualSpace{X}$ are denoted by $\vy$ \etc

For the reader's convenience, we summarize the concepts introduced in this section and some additional ones in \cref{table:summary-of-concepts}.
\begin{table}[htb]
	\centering
	\begin{tabularx}{\textwidth}{l>{\raggedright\arraybackslash}X}
		\toprule
		\textbf{Definition}
		&
		\textbf{Remark}
		\\
		\midrule
		$\inner{\pq{x}}{\pq{y}}_M \coloneqq \pqsup{x}{\hermitian} M \, \pq{y}$
		&
		an inner product in the space~$X$ ($M$ Hermitian positive definite)
		\\
		$\norm{\pq{x}}_M^2 = \pqsup{x}{\hermitian} M \, \pq{x}$
		&
		associated squared norm
		\\
		\midrule
		$\inner{\aq{r}}{\aq{s}}_{M^{-1}} \coloneqq \aqsup{r}{\hermitian} M^{-1} \aq{s}$
		&
		an inner product in the antidual space~$\antiDualSpace{X}$
		\\
		$\norm{\aq{r}}_{M^{-1}}^2 = \aqsup{r}{\hermitian} M^{-1} \aq{r}$
		&
		associated squared norm
		\\
		\midrule
		$\dual{\aq{r}}{\pq{x}} \coloneqq \aqsup{r}{\transp} \complexconjugate{\pq{x}}$
		&
		the duality pairing, antilinear in the \pq{primal} argument
		\\
		$\pq{x} \mapsto M \, \pq{x}$
		&
		(linear) Riesz map $X \to \antiDualSpace{X}$
		\\
		$\aq{r} \mapsto M^{-1} \aq{r}$
		&
		inverse Riesz map $\antiDualSpace{X} \to X$
		\\
		\midrule
		$A \in \cL(X,\antiDualSpace{X})$
		&
		a linear map $X \to \antiDualSpace{X}$
		\\
		$A^\hermitian \in \cL(X,\antiDualSpace{X})$
		&
		the conjugate dual map to~$A$
		\\
		\midrule
		$B \in \cL(X)$
		&
		an endomorphism of $X$
		\\
		$\adjointmap{B} = M^{-1} \! B^\hermitian M \in \cL(X)$
		&
		the adjoint of $B$ \wrt the $M$-inner product
		\\
		\midrule
		$C \in \cL(\antiDualSpace{X})$
		&
		an endomorphism of $\antiDualSpace{X}$
		\\
		$\adjointmap{C} = M \, C^\hermitian M^{-1} \in \cL(\antiDualSpace{X})$
		&
		the adjoint of $C$ \wrt the $M^{-1}$-inner product
		\\
		\midrule
		$\numericalrange{M^{-1}}{C}$
		&
		field of values (numerical range) of $C \in \cL(\antiDualSpace{X})$
		\\
		$\coloneqq \setDef{\inner{\aq{z}}{C \aq{z}}_{M^{-1}}}{\norm{\aq{z}}_{M^{-1}} = 1}$
		&
		\wrt the $M^{-1}$-inner product
		\\
		\bottomrule
	\end{tabularx}
	\caption{%
		Summary of concepts in a complex inner product space~$X$ with inner product furnished by the Hermitian positive-definite matrix~$M$.
		$\antiDualSpace{X}$ is the antidual space of~$X$, endowed with the $M^{-1}$-inner product.
	}
	\label{table:summary-of-concepts}
\end{table}

\subsection{Why the Antidual Space?}
\label{subsection:why-the-antidual-space}

Two conventions are in use in the literature for representing functionals on a complex vector space~$X$.
One may take the \emph{dual} space~$\dualSpace{X}$ of \emph{linear} functionals, or the \emph{antidual} space~$\antiDualSpace{X}$ of \emph{antilinear} (conjugate linear) functionals.
The choice matters more than it may first appear, and we collect the reasons for ours in the following list.
Naturally, the distinction between the dual and antidual spaces is only relevant over the field~$\C$ of complex numbers and it vanishes over~$\R$.
Readers interested in real linear systems only may therefore skip this subsection.
\begin{enumerate}
	\item
	\emph{Hermitianness does not depend on the basis.}
	A change of the basis in the complex space~$X$, together with the induced change of the dual basis in~$\antiDualSpace{X}$, transforms the representation matrix of~$\cA \in \cL(X,\antiDualSpace{X})$ via a Hermitian congruence transformation, \ie, $A \mapsto S^\hermitian \! A \, S$.
	Therefore, $A$ is Hermitian in one basis if and only if it is Hermitian in all bases, a property that is not shared by the representation matrix of a map into the \emph{dual} space, which transforms as $A \mapsto S^\transp \! A \, S$.

	\item
	\emph{The Riesz isomorphism is linear.}
	When the dual space~$\dualSpace{X}$ is used, the Riesz isomorphism is necessarily antilinear; see, for instance, \cite[Theorem~V.3.6]{Werner:2018:1} or \cite[Chapter~16]{Clason:2020:1}.
	On the matrix-vector level, the Riesz isomorphism is represented by $\pq{x} \mapsto \complexconjugate{M \, \pq{x}}$, and
	\begin{equation*}
		\inner{\pq{x}}{\pq{y}}_M
		=
		\pqsup{x}{\hermitian} M \, \pq{y}
		=
		\pqsup{y}{\transp} M^\transp \complexconjugate{\pq{x}}
		=
		(\complexconjugate{M \, \pq{y}})^\hermitian M^{-\transp} (\complexconjugate{M \, \pq{x}})
		=
		\inner{\complexconjugate{M \, \pq{y}}}{\complexconjugate{M \, \pq{x}}}_{M^{-\transp}}
	\end{equation*}
	shows that it is an antilinear isometry with the inner product in the dual space~$\dualSpace{X}$ represented by~$M^{-\transp}$.
	On the other hand, when the antidual space~$\antiDualSpace{X}$ is used, the Riesz isomorphism is linear instead; see, for instance, \cite[Section~2.1]{ChandlerWildeHewettMoiolaBesson:2021:1} or \cite[Section~2.1]{PhilippReisSchaller:2025:1}.
	On the matrix-vector level, the Riesz isomorphism is then represented simply by $\pq{x} \mapsto M \, \pq{x}$, and
	\begin{equation*}
		\inner{\pq{x}}{\pq{y}}_M
		=
		\pqsup{x}{\hermitian} M \, \pq{y}
		=
		\pqsup{x}{\hermitian} M^\hermitian M^{-1} M \, \pq{y}
		=
		(M \, \pq{x})^\hermitian M^{-1} (M \, \pq{y})
		=
		\inner{M \, \pq{x}}{M \, \pq{y}}_{M^{-1}}
	\end{equation*}
	shows that it is a linear isometry with the inner product in the antidual space~$\antiDualSpace{X}$ represented by~$M^{-1}$; here we used $M^\hermitian = M$.
	Although the former convention appears to be the more widespread choice, specifically in the functional analysis literature, the simpler formulas make a case for the antidual space in numerical linear algebra, which we adopt.

	The following table summarizes the differences between the two conventions on the matrix-vector level.
	In the row for the dual-space inner product, $\dq{r}$ and $\dq{s}$ denote coefficient vectors of elements of the genuine dual space~$\dualSpace{X}$, which we set in green to distinguish them from \aq{antidual} vectors.
	\begin{center}
		\begin{tabular}{lll}
			\toprule
			&
			antidual space~$\antiDualSpace{X}$
			&
			dual space~$\dualSpace{X}$
			\\
			\midrule
			primal-space inner product
			&
			$\pqsup{x}{\hermitian} M \, \pq{y}$
			&
			$\pqsup{x}{\hermitian} M \, \pq{y}$
			\\
			Riesz isomorphism
			&
			$\pq{x} \mapsto M \, \pq{x}$
			&
			$\pq{x} \mapsto \complexconjugate{M \, \pq{x}} = M^\transp \complexconjugate{\pq{x}}$
			\\
			antidual-space inner product
			&
			$\aqsup{r}{\hermitian} M^{-1} \aq{s}$
			&
			\\
			dual-space inner product
			&
			&
			$\dqsup{r}{\hermitian} M^{-\transp} \dq{s}$
			\\
			isometry property: $\inner{\pq{x}}{\pq{y}}_M$ equals
			&
			$\inner{M \, \pq{x}}{M \, \pq{y}}_{M^{-1}}$
			&
			$\inner{\complexconjugate{M \, \pq{y}}}{\complexconjugate{M \, \pq{x}}}_{M^{-\transp}}$
			\\
			\bottomrule
		\end{tabular}
	\end{center}

	\item
	\emph{All data transform alike.}
	Since $A$, $P$ and $M$ all represent maps into the antidual space, a change of basis transforms all three by one and the same Hermitian congruence, which makes the basis independence of canonical \gmres immediate; see \cref{remark:basis-independence}.
	With the dual space, $A$ and $P$ would transform as $A \mapsto S^\transp \! A \, S$, while the inner product, being the same sesquilinear form on~$X$, would still transform by a Hermitian congruence and would have to be represented on the dual space by~$M^{-\transp}$, as in the table above.

	\item
	\emph{No generality is lost.}
	It is impossible to tell which convention is in place merely from the matrix-vector form $A \, \pq{x} = \aq{b}$ of a linear system.
	The conversion of one form of linear system into the other is possible but requires the introduction of additional structure, namely an abstract conjugation operation on~$X$.
	The interested reader may find more on this in \cref{section:linear-systems-dual-space}, where the Helmholtz problem of \cref{subsection:numerical-experiments:Helmholtz} serves as an example.
\end{enumerate}

\section{Canonical \gmres}
\label{section:canonical-gmres}

In this section we systematically rederive a general residual minimizing Krylov subspace method for the solution of the linear system $A \, \pq{x} = \aq{b}$.
We follow the exact same principles set forth in \cite{SaadSchultz:1986:1}, which led to the derivation of the popular generalized minimal residual method (\gmres).
The perspective of $A$ representing a map in $\cL(X,\antiDualSpace{X})$ requires us to think about the three main concepts of the method (as highlighted in the quote in the introduction) in novel ways.
It turns out that these concepts are indeed sufficient to mathematically define the method in a unique way.
We therefore refer to the method ensuing as \emph{canonical \gmres}.

\subsection{Krylov Subspaces}
\label{subsection:krylov-subspaces}

Let us begin with the notion of Krylov subspaces for treating the equation
\begin{equation}
	\label{eq:A-times-x-equals-b}
	A \, \pq{x}
	=
	\aq{b}
	.
\end{equation}
Since $A$ maps $X$ into $\antiDualSpace{X}$, which we must think of as different spaces, powers of $A$ cannot be formed.
Indeed, we require a second map, $P \in \cL(X,\antiDualSpace{X})$, which we assume to be invertible, \ie, $P^{-1} \in \cL(\antiDualSpace{X},X)$.
As discussed in \Cref{section:introduction}, for historical reasons, $P$ is commonly referred to as a \emph{preconditioner}.
We must \emph{apply} the preconditioner to antidual vectors~$\aq{r}$, by which we mean forming $P^{-1} \aq{r}$.
Since $P$ has the same mapping properties as $A$, the reader may wish to think of $P$ as a simplified version of $A$.
Notice that our motivation to introduce the preconditioner~$P$ is quite different from traditional views.
A preconditioner~$P$ is simply a required entity so that $P^{-1}$ maps the dual (residual) space $\antiDualSpace{X}$ back into $X$ so that powers of $P^{-1} \! A \in \cL(X)$ as well as powers of $A \, P^{-1} \in \cL(\antiDualSpace{X})$ are well defined.

Given a vector $\aq{r_0} \in \antiDualSpace{X}$, the $k$-th \emph{Krylov subspace} generated by $A \, P^{-1}$ and initial vector $\aq{r_0} \in \antiDualSpace{X}$ is defined as
\begin{equation}
	\label{eq:dual-Krylov-subspaces}
	\krylov{k}{A \, P^{-1}}{\aq{r_0}}
	\coloneqq
	\Span \set[big]{ \aq{r_0}, \; (A \, P^{-1}) \, \aq{r_0}, \; \ldots, \; (A \, P^{-1})^{k-1} \, \aq{r_0} }
	\subseteq
	\antiDualSpace{X}
	.
\end{equation}
Since $\krylov{k}{A \, P^{-1}}{\aq{r_0}}$ is a subspace of $\antiDualSpace{X}$, we also refer to it as the $k$-th \emph{dual Krylov subspace} associated with the data $(A,P,\aq{r_0})$.
Similarly, the Krylov subspace generated by $P^{-1} \! A$ and $P^{-1} \aq{r_0}$ is defined as
\begin{align}
	\MoveEqLeft
	\krylov{k}{P^{-1} \! A}{P^{-1} \aq{r_0}}
	\notag
	\\
	\coloneqq
	&
	\Span \set[big]{ P^{-1} \aq{r_0}, \; (P^{-1} \! A) \, P^{-1} \aq{r_0}, \; \ldots, \; (P^{-1} \! A)^{k-1} \, P^{-1} \aq{r_0} }
	\subseteq
	X
	.
	\label{eq:primal-Krylov-subspaces}
\end{align}
We refer to it as the $k$-th \emph{primal Krylov subspace} for the data $(A,P,\aq{r_0})$.
Notice that both spaces \eqref{eq:dual-Krylov-subspaces} and \eqref{eq:primal-Krylov-subspaces} are related to each other via
\begin{equation}
	\label{eq:relation-primal-and-dual-Krylov-subspaces}
	\krylov{k}{P^{-1} \! A}{P^{-1} \aq{r_0}}
	=
	P^{-1} \krylov{k}{A \, P^{-1}}{\aq{r_0}}
\end{equation}
and thus they encode equivalent information, as noted in, \eg, \cite[Section~9.3.4]{Saad:2003:1}.
As we are concerned with residual minimizing methods, it is the dual Krylov subspaces that play the central role.

\subsection{Arnoldi Process}
\label{subsection:arnoldi-process}

We use the Arnoldi process to generate a growing orthonormal basis (ONB) of the dual Krylov subspaces $\krylov{k}{A \, P^{-1}}{\aq{r_0}} \subseteq \antiDualSpace{X}$.
Notice that the notion of orthonormality is necessarily attached to an inner product, which we have not yet chosen.

As our interest is in generating a basis for the dual Krylov subspaces, we define the notion of orthonormality in $\antiDualSpace{X}$ through an inner product of the form \eqref{eq:inner-product-on-antidual-space-induced-by-W}, induced by a Hermitian positive-definite matrix~$W^{-1}$.
We provide as \cref{algorithm:Arnoldi-dual-Krylov-subspaces} the Arnoldi method with modified Gram--Schmidt orthogonalization for increased numerical stability.
We refer to it as
\begin{equation*}
	\paren[big][]{\aq{V_{k+1}},\pq{W_{k+1}},\pq{Z_k},H_{k+1,k}}
	=
	\arnoldi{k}{A}{P^{-1}}{W^{-1}}{\aq{r_0}}
	.
\end{equation*}
This notation emphasizes that the actions of $A$, $P^{-1}$ and $W^{-1}$ are applied, possibly in a matrix-free fashion.
The columns $\aq{v_1}, \aq{v_2}, \ldots, \aq{v_{k+1}}$ of the output matrix $\aq{V_{k+1}} \in \cL(\C^{k+1},\antiDualSpace{X})$ are $W^{-1}$-orthonormal and they span the dual Krylov subspaces in a nested fashion, \ie, $\Span \set{\aq{v_1}, \ldots, \aq{v_\ell}} = \krylov{\ell}{A \, P^{-1}}{\aq{r_0}}$ holds for $\ell = 1,\ldots,k+1$.
The columns $\pq{z_1}, \pq{z_2}, \ldots, \pq{z_k}$ of $\pq{Z_k} \in \cL(\C^k,X)$ are given by
\begin{equation}
	\label{eq:relation-primal-and-dual-Krylov-bases}
	\pq{z_j}
	=
	P^{-1} \aq{v_j}
	,
	\quad
	j = 1, \ldots, k
\end{equation}
and they form a basis of the primal Krylov subspace $\krylov{k}{P^{-1} \! A}{P^{-1} \aq{r_0}}$.
As we are building the Krylov subspaces governed by $A \, P^{-1}$, the evaluation of the primal basis vectors $\pq{z_j}$ according to \eqref{eq:relation-primal-and-dual-Krylov-bases} comes at no additional cost, although storing them is optional.
A second family of primal vectors arises, of a different nature.
Evaluating the $W^{-1}$-inner products requires the application of $W^{-1}$ to dual vectors, and we denote the results by
\begin{equation}
	\label{eq:primal-companions-of-the-dual-Krylov-basis}
	\pq{w_j}
	\coloneqq
	W^{-1} \aq{v_j}
	,
	\quad
	j = 1, \ldots, k+1
	.
\end{equation}
These should be stored, whereas the $\pq{z_j}$ need not be.
Indeed, each $\pq{z_\ell}$ is consumed immediately, in forming $A \, \pq{z_\ell}$, while $\pq{w_j}$ enters the orthogonalization against $\aq{v_j}$ in every subsequent iteration.
Retaining them reduces the number of applications of $W^{-1}$ from $1 + k + k(k+1)/2$ to $k+1$, one per basis vector, since
\begin{equation}
	\label{eq:orthogonalization-coefficients-via-primal-companions}
	\inner{\aq{v_j}}{\aq{v_{\ell+1}}}_{W^{-1}}
	=
	\pqsup{w_j}{\hermitian} \aq{v_{\ell+1}}
\end{equation}
requires none.
Notice that in the modified Gram--Schmidt process the second argument changes with every pass of the inner loop, so it is only the first argument whose image under $W^{-1}$ can be reused.
We write $\pq{W_{k+1}} \in \cL(\C^{k+1},X)$ for the matrix collecting the $\pq{w_j}$, so that $\pq{W_{k+1}} = W^{-1} \aq{V_{k+1}}$.
In any case, observe that the $W^{-1}$-orthogonality of the columns of $\aq{V_k}$ translates into the following result for the primal basis vectors~$\pq{Z_k}$ as well as $\pq{W_{k+1}}$.
\begin{lemma}
	\label{lemma:orthonormal-basis-of-primal-Krylov-subspace}
	The columns of $\pq{Z_k}$ form a $P^\hermitian W^{-1} P$-orthonormal basis of the primal Krylov subspace.
	Moreover, the columns of $\pq{W_{k+1}}$ form a $W$-orthonormal basis of $W^{-1} \krylov{k+1}{A \, P^{-1}}{\aq{r_0}}$.
\end{lemma}
\begin{proof}
	That the columns of $\pq{Z_k}$ form a basis for $\krylov{k}{P^{-1} \! A}{P^{-1} \aq{r_0}}$ follows directly from \eqref{eq:relation-primal-and-dual-Krylov-subspaces} and the invertibility of $P$.
	The Hermitianness of $P^\hermitian W^{-1} P$ is easy to verify.
	Its positive definiteness follows from the fact that $P$ is invertible.
	The $P^\hermitian W^{-1} P$-orthonormality of the primal basis now follows from
	\begin{equation*}
		\delta_{ij}
		=
		\aqsup{v_i}{\hermitian} W^{-1} \aq{v_j}
		=
		(P \pq{z_i})^\hermitian W^{-1} P \pq{z_j}
		=
		\pqsup{z_i}{\hermitian} P^\hermitian W^{-1} P \pq{z_j}
		,
	\end{equation*}
	where $\delta_{ij}$ is the Kronecker delta.
	The statement about $\pq{W_{k+1}}$ is precisely the isometry property of the Riesz map recorded in \eqref{eq:inner-product-on-antidual-space-induced-by-W}, namely
	\begin{equation*}
		\inner{\pq{w_i}}{\pq{w_j}}_W
		=
		\inner{W^{-1} \aq{v_i}}{W^{-1} \aq{v_j}}_W
		=
		\inner{\aq{v_i}}{\aq{v_j}}_{W^{-1}}
		=
		\delta_{ij}
		,
	\end{equation*}
	together with the invertibility of $W$, which turns the spanning property of $\aq{V_{k+1}}$ into that of $\pq{W_{k+1}}$.
\end{proof}

The Arnoldi process gives rise to $H_{k+1,k} \in \C^{(k+1) \times k}$, an upper Hessenberg matrix with entries $h_{i,j}$.
It is easy to verify that the Arnoldi relation
\begin{equation}
	\label{eq:Arnoldi-relation}
	\aq{V_{k+1}} \, H_{k+1,k}
	=
	A \, P^{-1} \, \aq{V_k}
\end{equation}
holds and that $H_{k+1,k}$ is given by
\begin{equation}
	\label{eq:upper-Hessenberg-matrix-entries}
	H_{k+1,k}
	=
	\begin{bmatrix}
		\inner{\aq{v_1}}{A \, P^{-1} \aq{v_1}}_{W^{-1}}
		&
		\inner{\aq{v_1}}{A \, P^{-1} \aq{v_2}}_{W^{-1}}
		&
		\cdots
		\\
		\inner{\aq{v_2}}{A \, P^{-1} \aq{v_1}}_{W^{-1}}
		&
		\inner{\aq{v_2}}{A \, P^{-1} \aq{v_2}}_{W^{-1}}
		&
		\cdots
		\\
		0
		&
		\inner{\aq{v_3}}{A \, P^{-1} \aq{v_2}}_{W^{-1}}
		&
		\cdots
		\\
		\vdots
		&
		0
		&
		\\
		\vdots
		&
		\vdots
		&
	\end{bmatrix}
	\in
	\C^{(k+1) \times k}
	.
\end{equation}
Consider now the matrix $H_k \in \C^{k\times k}$, which is obtained by deleting the $(k+1)$-st row of $H_{k+1,k}$.
The relation \eqref{eq:Arnoldi-relation} can also be written in a less compact form as
\begin{equation}
	\label{eq:Arnoldi-relation-extended}
	\aq{V_k}
	\,
	H_k
	+
	h_{k+1,k}^{\vphantom{\transp}}
	\,
	\aqsup{v_{k+1}}{\vphantom{\transp}}
	\,
	\ve_k^{\,\transp}
	=
	A \, P^{-1} \, \aq{V_k}
	,
\end{equation}
where $\ve_k \in \C^k$ is the $k$-th standard basis vector.

Since the derivation of \cref{algorithm:Arnoldi-dual-Krylov-subspaces} is straightforward, we need not provide further details.

\begin{algorithm}[Arnoldi process] \hfill
	\label{algorithm:Arnoldi-dual-Krylov-subspaces}
	\begin{algorithmic}[1]
		\Statex $\paren[big][]{\aq{V_{k+1}},\pq{W_{k+1}},\pq{Z_k},H_{k+1,k}} = \arnoldi{k}{A}{P^{-1}}{W^{-1}}{\aq{r_0}}$
		\Require $A \in \cL(X,\antiDualSpace{X})$
		\Require $P\in \cL(X,\antiDualSpace{X})$ invertible
		\Require $W \in \cL(X,\antiDualSpace{X})$ Hermitian positive definite
		\Require initial vector $\aq{r_0}$ $\in \antiDualSpace{X}$
		\Ensure $W^{-1}$-ONB $\aq{v_1}, \aq{v_2}, \ldots, \aq{v_{k+1}} \in \antiDualSpace{X}$
		\Statex with $\Span \set{ \aq{v_1}, \ldots, \aq{v_\ell} } = \krylov{\ell}{A \, P^{-1}}{\aq{r_0}}$ for $\ell = 1,\ldots,k+1$
		\Ensure $W$-ONB $\pq{w_1}, \pq{w_2}, \ldots, \pq{w_{k+1}} \in X$
		\Statex with $\Span \set{ \pq{w_1}, \ldots, \pq{w_\ell} } = W^{-1} \krylov{\ell}{A \, P^{-1}}{\aq{r_0}}$ for $\ell = 1,\ldots,k+1$
		\Ensure $P^\hermitian W^{-1} P$-ONB $\pq{z_1}, \pq{z_2}, \ldots, \pq{z_k} \in X$
		\Statex with $\Span \set{ \pq{z_1}, \ldots, \pq{z_\ell} } = P^{-1} \krylov{\ell}{A \, P^{-1}}{\aq{r_0}}$ for $\ell = 1,\ldots,k$
		\Comment{optional output}
		\Ensure upper Hessenberg matrix $H_{k+1,k} \in \C^{(k+1) \times k}$
		\State Set $\pq{w_1} \coloneqq W^{-1} \aq{r_0}$
		\State Set $\aq{v_1} \coloneqq \aq{r_0}/\norm{\aq{r_0}}_{W^{-1}}$ and $\pq{w_1} \coloneqq \pq{w_1}/\norm{\aq{r_0}}_{W^{-1}}$
		\Comment{$\norm{\aq{r_0}}_{W^{-1}}^2 = \aqsup{r_0}{\hermitian} \pq{w_1}$}
		\For{$\ell=1,2,\ldots,k$}
		\State Set $\pq{z_\ell} \coloneqq P^{-1} \aq{v_\ell}$
		\Comment{new primal basis vector}
		\State Set $\aq{v_{\ell+1}} \coloneqq A \, \pq{z_\ell}$
		\Comment{new Krylov vector}
		\For{$j = 1, 2, \ldots, \ell$}
		\State Set $h_{j,\ell} \coloneqq \inner{\aq{v_j}}{\aq{v_{\ell+1}}}_{W^{-1}}$
		\label{line:Arnoldi-dual-Krylov-subspaces:orthogonalization-coefficients}
		\Comment{orthogonalization coefficients,}
		\Statex
		\Comment{evaluated as $\pqsup{w_j}{\hermitian} \aq{v_{\ell+1}}$ by \eqref{eq:orthogonalization-coefficients-via-primal-companions}}
		\State Set $\aq{v_{\ell+1}} \coloneqq \aq{v_{\ell+1}} - h_{j,\ell} \, \aq{v_j}$
		\EndFor
		\State Set $\pq{w_{\ell+1}} \coloneqq W^{-1} \aq{v_{\ell+1}}$
		\State Set $h_{\ell+1,\ell} \coloneqq \norm{\aq{v_{\ell+1}}}_{W^{-1}}$
		\label{line:Arnoldi-dual-Krylov-subspaces:normalization}
		\Comment{$h_{\ell+1,\ell}^2 = \aqsup{v_{\ell+1}}{\hermitian} \pq{w_{\ell+1}}$}
		\If{$h_{\ell+1,\ell} = 0$}
		\State \Return $\paren[big][]{\aq{V_\ell},\pq{W_\ell},\pq{Z_\ell},H_{\ell,\ell}}$
		\Comment{lucky breakdown; $A \, \pq{Z_\ell} = \aq{V_\ell} \, H_{\ell,\ell}$}
		\EndIf
		\State Set $\aq{v_{\ell+1}} \coloneqq \aq{v_{\ell+1}}/h_{\ell+1,\ell}$
		\Comment{$\norm{\aq{v_{\ell+1}}}_{W^{-1}} = 1$}
		\State Set $\pq{w_{\ell+1}} \coloneqq \pq{w_{\ell+1}}/h_{\ell+1,\ell}$
		\Comment{$\norm{\pq{w_{\ell+1}}}_W = 1$}
		\EndFor
	\end{algorithmic}
\end{algorithm}
In a practical realization of this algorithm, we need to be able to implement the action of $A$ to primal vectors, as well as the actions of $P^{-1}$ and $W^{-1}$ to dual vectors.
The choice of the inner product $W$ does not change the Krylov spaces $\krylov{k}{A \, P^{-1}}{\aq{r_0}}$, only the bases representing them.
Therefore, this does not change the theoretical properties of a method built on these subspaces, such as a residual minimizing scheme, in exact arithmetic.
However, different choices of $W$ will lead to different bases $\aq{V_k}$ as well as $\pq{Z_k}$.
We may therefore choose $W$ for algorithmic convenience, which we address in subsequent subsections.

The reader can appreciate that one does not need to store the basis $\pq{Z_k}$ as the Arnoldi iteration does not require the history of these vectors to produce subsequent Arnoldi vectors.
As is well established in the literature, a \gmres iteration also does not require the storage of $\pq{Z_k}$ to reconstruct the solution in the primal space at the end of the iteration; see \cref{algorithm:gmres}.
However, if a flexible \gmres iteration is used (\cref{subsection:fmgres}), one does require this history.

\subsection{Residual Norm Minimization}
\label{subsection:residual-norm-minimization}

Minimal residual methods minimize at every iteration the norm of the residual vector over a Krylov subspace.
More precisely, given an initial iterate $\pq{x_0}$ and initial residual $\aq{r_0} = \aq{b} - A \, \pq{x_0}$, subsequent iterates and residuals are defined such that
\begin{align}
	\pq{x_k} - \pq{x_0}
	&
	\in
	\phantom{A} P^{-1} \krylov{k}{A \, P^{-1}}{\aq{r_0}}
	\notag
	\\
	\text{and therefore}
	\quad
	\aq{r_k} - \aq{r_0}
	&
	\in
	A \, P^{-1} \krylov{k}{A \, P^{-1}}{\aq{r_0}}
	=
	\range A \, P^{-1} \, \aq{V_k}
	.
	\label{eq:iterates_and_residuals}
\end{align}
Exactly which norm of the residual should be minimized has not yet been defined.
Meaningful choices of this norm depend on the problem to be solved and therefore should be left to the user.
In fact, we argue that $M$, alongside $A$ and $b$, should be considered part of the problem data; see, \eg, \Cref{remark:philosophical-reason-for-working-with-dual-Krylov-subspaces}.
Suppose that we assign an inner product for this, represented by a Hermitian positive-definite $M \in \cL(X,\antiDualSpace{X})$, so that the corresponding dual norm $\norm{\aq{r_k}}_{M^{-1}}$ of $\aq{r_k} \in \antiDualSpace{X}$ is minimized.
By \eqref{eq:iterates_and_residuals}, $\aq{r_k}$ can be expressed as $\aq{r_k} = \aq{r_0} - A \, P^{-1} \, \aq{V_k} \, \vy$ for some coefficient vector $\vy \in \C^k$.
We obtain
\begin{align}
	\norm{\aq{r_k}}_{M^{-1}}^2
	&
	=
	\norm{\aq{r_0} - A \, P^{-1} \, \aq{V_k} \, \vy}_{M^{-1}}^2 & &
	\notag
	\\
	&
	=
	\norm{\aq{r_0} - \aq{V_{k+1}} \, H_{k+1,k} \, \vy}_{M^{-1}}^2 & & \text{due to \eqref{eq:Arnoldi-relation}}
	\notag
	\\
	&
	=
	\norm{\norm{\aq{r_0}}_{W^{-1}} \, \aq{v_1} - \aq{V_{k+1}} \, H_{k+1,k} \, \vy}_{M^{-1}}^2 & & \text{since } \aq{v_1} = \aq{r_0} / \norm{\aq{r_0}}_{W^{-1}}
	\notag
	\\
	&
	=
	\norm[big]{\aq{V_{k+1}} \paren[big](){\norm{\aq{r_0}}_{W^{-1}} \, \ve_1 - H_{k+1,k} \, \vy}}_{M^{-1}}^2
	,
	\label{eq:Arnoldi_residual_minimization_objective}
\end{align}
where $\ve_1 \in \C^{k+1}$ is the first column of a $(k+1) \times (k+1)$ identity matrix.

Minimization of the first line of \eqref{eq:Arnoldi_residual_minimization_objective} amounts to finding the best approximation of the initial residual $\aq{r_0}$ in $A \, P^{-1} \krylov{k}{A \, P^{-1}}{\aq{r_0}}$ \wrt the $M^{-1}$-norm.
This is attained by the $M^{-1}$-orthogonal projection of $\aq{r_0}$ onto that space, denoted by $\operatorname{proj}_k^{M^{-1}} \aq{r_0}$.
In other words,
\begin{equation}
	\label{eq:projection_constraint}
	\aq{r_k}
	=
	\paren[big](){\idmatrix - \operatorname{proj}_k^{M^{-1}}} \, \aq{r_0}
	,
	\text{ which implies }
	\aq{r_k}
	\perp_{M^{-1}}
	A \, P^{-1} \krylov{k}{A \, P^{-1}}{\aq{r_0}}
	.
\end{equation}

To actually carry out the minimization of \eqref{eq:Arnoldi_residual_minimization_objective}, we must further specify the relationship between $M$ and $W$.
This is treated in \cref{subsection:M-equals-W-hpd}.

\subsection{Why not Use Primal Krylov Subspaces?}
\label{subsection:GMRES-in-the-primal-space}

Up to this point we have done all our derivations using the dual Krylov spaces, which is the natural choice since we are considering residual norm minimizing methods.
Notwithstanding, we have stated that the same information is encoded in the primal Krylov spaces.
One might ask why we do not perform our calculations in the primal space.
A short chain of equalities similar to \eqref{eq:Arnoldi_residual_minimization_objective} demonstrates that even when one starts in the primal, one must access basis vectors from the antidual space one does not have in order to minimize the residual in the norm induced by the antidual-space inner product.
Indeed, if we denote by $\pq{u_1}, \ldots, \pq{u_k}$ the columns of $\pq{U_k} \in \cL(\C^k,X)$, a $W$-orthonormal basis of the primal Krylov space \eqref{eq:primal-Krylov-subspaces}, then we obtain an Arnoldi relation of the form $P^{-1} \! A \, \pq{U_k} = \pq{U_{k+1}} \widetilde{H}_{k+1,k}$ with an initial vector $\pq{u_1} = P^{-1} \aq{r_0} / \norm{P^{-1} \aq{r_0}}_W$.
From this we see
\begin{align}
	\norm{\aq{r_k}}_{M^{-1}}^2
	&
	=
	\norm{\aq{r_0} - A \, \pq{U_k} \, \vy}_{M^{-1}}^2
	\notag
	\\
	&
	=
	\norm[big]{P^{-1} \aq{r_0} - \pq{U_{k+1}} \, \widetilde{H}_{k+1,k} \, \vy}_{P^\hermitian M^{-1} \! P}^2
	\notag
	\\
	&
	=
	\norm[big]{\norm{P^{-1} \aq{r_0}}_W \, \pq{u_1} - \pq{U_{k+1}} \, \widetilde{H}_{k+1,k} \, \vy}_{P^\hermitian M^{-1} \! P}^2
	\notag
	\\
	&
	=
	\norm[big]{\pq{U_{k+1}} \paren[big](){\norm{P^{-1} \aq{r_0}}_W \, \ve_1 - \widetilde{H}_{k+1,k} \, \vy}}_{P^\hermitian M^{-1} \! P}^2
	.
	\label{eq:Arnoldi_residual_minimization_objective_using_primal_basis}
\end{align}
It follows that we must access $P \, \pq{U_{k+1}}$, a basis of the dual Krylov subspace \eqref{eq:dual-Krylov-subspaces}.
However, we cannot generally expect to be able to apply $P$.
For instance, in multigrid preconditioners for matrices arising from discretizations of partial differential equations, matrix-vector products with $P$ are not available.

\begin{remark}
	\label{remark:philosophical-reason-for-working-with-dual-Krylov-subspaces}
	We often differentiate between the conditioning of the problem being treated, and the stability of the particular algorithm meant to approximate the solution.
	These concepts are clearly intertwined in a practical sense, but it still behooves us to separate them when possible.

	The mapping $A$ generally encodes some sort of underlying physics, and $M^{-1}$ is chosen to imbue $\norm{\aq{r_k}}_{M^{-1}}^2$ with a physically interpretable meaning; see \cref{subsection:dimensional-consistency} for examples.
	Thus we can consider $(A, \aq{b}, M^{-1})$ to be problem data.

	\gmres is a residual norm minimizing method.
	The preconditioner~$P$ is a user-defined quantity associated with the algorithm, \ie, not part of the problem description.
	The inner product~$W$ is an internal algorithmic parameter.
	Equation \eqref{eq:Arnoldi_residual_minimization_objective_using_primal_basis}, demonstrates that primal \gmres using the $W$-inner product inextricibly intertwines problem data and algorithmic choices.
	Working completely with the dual Krylov subspace separates them.
\end{remark}

In the following subsections, we discuss the consequences of different choices for $M$ and $W$ leading to different implementation requirements.
For brevity of language, we denote the property of an operator in $\cL(X,\antiDualSpace{X})$ being positive definite by PD.
We recall that a map $M \in \cL(X,\antiDualSpace{X})$ is PD by definition, if $\pqsup{x}{\hermitian} M \, \pq{x} > 0$ (and, in particular, real) for all non-zero $\pq{x} \in X$.
If, in addition, the map is Hermitian in $\cL(X,\antiDualSpace{X})$, we denote this by HPD.
Over a complex vector space~$X$, the PD and HPD properties are equivalent; see for instance \cite[Lemma~11.18]{LiesenMehrmann:2025:1}.
For an endomorphism $C \in \cL(\antiDualSpace{X})$, we recall from \cref{subsection:inner-products-and-riesz-isomorphisms} that $C$ is called a positive endomorphism \wrt the $M^{-1}$-inner product if $\inner{C \, \aq{r}}{\aq{r}}_{M^{-1}} > 0$ holds for all non-zero $\aq{r} \in \antiDualSpace{X}$, and that $C$ is then self-adjoint, by implication over~$\C$ and by definition over~$\R$.

\subsection{\texorpdfstring{$W = M$}{W = M} Hermitian Positive-Definite}
\label{subsection:M-equals-W-hpd}

The discussion above left open how to efficiently minimize the residual norm \eqref{eq:Arnoldi_residual_minimization_objective}.
In principle, we are free to choose the algorithm-internal parameter $W^{-1}$, the inner product determining the construction of the columns of~$\aq{V_k}$; it does not affect the Krylov subspaces and therefore not the minimizer~$\aq{r_k}$.
From \eqref{eq:Arnoldi_residual_minimization_objective} we see that for arbitrary $W$, it is not clear how to efficiently minimize \eqref{eq:Arnoldi_residual_minimization_objective}.
However, the choice $W = M$ allows for simplifications making this minimization convenient.

For $W = M$, the chain of equalities from the minimization of \eqref{eq:Arnoldi_residual_minimization_objective} can be continued, leading to the conclusion
\begin{equation}
	\label{eq:Arnoldi_residual_minimization_objective_M_equals_W}
	\norm{\aq{r_k}}_{M^{-1}}^2
	=
	\norm[big]{\norm{\aq{r_0}}_{M^{-1}} \, \ve_1 - H_{k+1,k} \, \vy}_{\idmatrix}^2
	.
\end{equation}
The treatment in standard implementations is to progressively construct QR factorizations of $H_{k+1,k}$ where $Q_k \in \C^{(k+1) \times (k+1)}$ is a matrix with orthonormal columns \wrt the standard inner product such that $Q_k^\hermitian$ is the product of Givens rotations, and $\widehat{R}_k = \begin{bsmallmatrix} R_k \\ 0 \end{bsmallmatrix} \in \C^{(k+1) \times k}$ is upper triangular.
The minimizer $\vy_k$ in \eqref{eq:Arnoldi_residual_minimization_objective_M_equals_W} can be expressed as
\begin{equation*}
	\vy_k
	=
	R_k^{-1} \paren[big][]{Q_k^\hermitian \, \norm{\aq{r_0}}_{M^{-1}} \, \ve_1}_{1:k},
\end{equation*}
where $\paren[][]{\,\cdot\,}_{1:k}$ indicates that we take the first $k$~rows of the argument.
We can thus construct the $k$-th \gmres solution as
\begin{equation}
	\label{eq:progressive_update}
	\pq{x_k}
	=
	\pq{x_0}
	+
	P^{-1} \, \aq{V_k} \, \vy_k
	=
	\pq{x_0}
	+
	P^{-1} \, \aqsup{V_k}{\vphantom{-1}} \, R_k^{-1} \paren[big][]{Q_k^\hermitian \, \norm{\aq{r_0}}_{M^{-1}} \, \ve_1}_{1:k}
	.
\end{equation}
As $R_k^{-1}$ is upper triangular, the columns of
\begin{equation}
	\label{eq:primal-progressive-update-vectors}
	\pq{N_k}
	=
	P^{-1} \, \aqsup{V_k}{\vphantom{-1}} \, R_k^{-1}
	\in
	\cL(\C^k,X)
\end{equation}
span successively the same primal Krylov subspaces as $P^{-1} \, \aq{V_k}$, and the last column $\pq{n_k}$ of $\pq{N_k}$ can be calculated from $\pq{z_k}$ and $\pq{N_{k-1}}$.
We observe that the columns of $\pq{N_k}$ form an orthonormal basis of the primal Krylov subspace in an appropriate inner product, as specified in the following lemma.
\begin{lemma}
	\label{lemma:N-forms-an-ONB}
	The progressive updating correction directions form an orthonormal basis for the primal Krylov subspace with respect to the $A^\hermitian M^{-1} \! A$-inner product.
\end{lemma}
\begin{proof}
	We begin by observing that $A^\hermitian M^{-1} \! A$ induces an inner product in $X$ by the same reasoning as in the proof of \cref{lemma:orthonormal-basis-of-primal-Krylov-subspace}.
	The result of the lemma can be proved by direct calculation,
	\begin{alignat*}{2}
		\MoveEqLeft
		\pqsup{N_k}{\hermitian} A^\hermitian M^{-1} \! A \pq{N_k}
		\\
		&
		=
		\paren[big](){P^{-1} \, \aqsup{V_k}{\vphantom{-1}} \, R_k^{-1}}^\hermitian
		A^\hermitian M^{-1} \! A
		\,
		\paren[big](){P^{-1} \, \aqsup{V_k}{\vphantom{-1}} \, R_k^{-1}}
		\\
		&
		=
		\paren[big](){\aqsup{V_{k+1}}{\vphantom{-1}} \, H_{k+1,k}^{\vphantom{-1}} \, R_k^{-1}}^\hermitian
		M^{-1}
		\paren[big](){\aqsup{V_{k+1}}{\vphantom{-1}} \, H_{k+1,k}^{\vphantom{-1}} \, R_k^{-1}}
		&
		&
		\quad
		\begin{aligned}
			&
			\text{using the Arnoldi}
			\\[-1.5mm]
			&
			\text{relation \eqref{eq:Arnoldi-relation}}
		\end{aligned}
		\\
		&
		=
		\paren[big](){\aqsup{V_{k+1}}{\vphantom{-1}} \, Q_k^{\vphantom{-1}} \, \widehat{R}_k^{\vphantom{-1}} \, R_k^{-1}}^\hermitian
		M^{-1}
		\paren[big](){\aqsup{V_{k+1}}{\vphantom{-1}} \, Q_k^{\vphantom{-1}} \, \widehat{R}_k^{\vphantom{-1}} \, R_k^{-1}}
		&
		&
		\quad
		\begin{aligned}
			&
			\text{using the QR}
			\\[-1.5mm]
			&
			\text{factorization of $H_{k+1,k}$}
		\end{aligned}
		\\
		&
		=
		\paren[Big](){\aqsup{V_{k+1}}{\vphantom{-1}} \, Q_k^{\vphantom{-1}} \begin{bsmallmatrix} \idmatrix_k \\ \vnull \end{bsmallmatrix}}^\hermitian
		M^{-1}
		\paren[Big](){\aqsup{V_{k+1}}{\vphantom{-1}} \, Q_k^{\vphantom{-1}} \begin{bsmallmatrix} \idmatrix_k \\ \vnull \end{bsmallmatrix}}
		\\
		&
		=
		\begin{bsmallmatrix} \idmatrix_k & \vnull \end{bsmallmatrix} \, Q_k^\hermitian
		\,
		\paren[big](){\aqsup{V_{k+1}}{\hermitian} \, M^{-1} \aqsup{V_{k+1}}{\vphantom{-1}}}
		\,
		Q_k^{\vphantom{-1}} \begin{bsmallmatrix} \idmatrix_k \\ \vnull \end{bsmallmatrix}
		\\
		&
		=
		\begin{bsmallmatrix} \idmatrix_k & \vnull \end{bsmallmatrix} \,
		Q_k^\hermitian \, Q_k^{\vphantom{-1}}
		\begin{bsmallmatrix} \idmatrix_k \\ \vnull \end{bsmallmatrix}
		\\
		&
		=
		\idmatrix_k
		.
	\end{alignat*}
	This concludes the proof.
\end{proof}
It can be shown that $\vg_k \coloneqq \paren[big][]{Q_k^\hermitian \, \norm{\aq{r_0}}_{M^{-1}} \, \ve_1}_{1:k}$ has the nested representation $\vg_k = \begin{psmallmatrix} \vg_{k-1} \\ \gamma_k \end{psmallmatrix}$ and thus we obtain the progressive update formulation
\begin{equation*}
	\pq{x_k}
	=
	\pq{x_{k-1}}
	+
	\gamma_k \, \pq{n_k}
	.
\end{equation*}
For further details, see, \eg, \cite[Section~2.5]{Greenbaum:1997:1} and \cite[Section~6.5.3]{Saad:2003:1}.

\subsection{Short Recursion and Normality}
\label{subsection:short-recursion-and-normality}

The previous considerations require us to store a complete basis $\aq{V_k}$ of the dual Krylov subspaces.
In this subsection, we consider what is required to have a limit on the number of vectors required to be stored.
This is directly connected to the results of \cite{FaberManteuffel:1984:1}.
Suppose that the Hessenberg matrices have band structure of width $s+2$ for some $s \ge 1$, then for any $k \in \N$, the factor~$R_k$ is an upper triangular matrix with only $s+2$ non-zero diagonals.
By the progressive update formula \eqref{eq:progressive_update} and the identity $\pq{N_k} \, R_k = P^{-1} \, \aq{V_k}$, we see that to construct the progressive correction direction~$\pq{n_k}$, we must store only~$s$~previous columns of~$\pq{N_k}$ and also $P^{-1} \aq{v_k}$; \ie, we can obtain $\pq{n_k}$ via
\begin{equation*}
	r_{kk} \, \pq{n_k}
	=
	P^{-1}\aq{v_k}
	-
	\sum_{i=1}^{k-1} r_{ik} \, \pq{n_i}
	.
\end{equation*}

\cite{FaberManteuffel:1984:1} showed that this occurs, for arbitrary initial residuals $\aq{r_0}$, if and only if the adjoint operator $\adjointmap{(A \, P^{-1})}$ is a polynomial of $A \, P^{-1}$ of degree at most~$s$, or the minimal polynomial of $A \, P^{-1}$ has degree at most~$s+2$.
The existence of such a polynomial (of any degree) is observed to be equivalent to normality of $A \, P^{-1}$ \wrt the $M^{-1}$-inner product.
These conditions have been refined and reformulated by subsequent authors \cite{FaberLiesenTichy:2008:1,FaberLiesenTichy:2008:2,LiesenStrakos:2008:1}.

In our context, one must define the notion of normality.
Suppose that $C \in \cL(\antiDualSpace{X})$ is an endomorphism on the antidual space~$\antiDualSpace{X}$, then its dual $\dualmap{C} \in \cL(X)$ is defined via $\dual{C \aq{v}}{\pq{x}} = \dual{\aq{v}}{\dualmap{C} \pq{x}}$ for all $\pq{x} \in X$ and $\aq{v} \in \antiDualSpace{X}$.
This should be distinguished from the adjoint $\adjointmap{C} \in \cL(\antiDualSpace{X})$, which depends on the inner product in~$\antiDualSpace{X}$ (given by, \eg, $M^{-1}$) and is defined by
\begin{equation*}
	\inner{C \, \aq{r}}{\aq{s}}_{M^{-1}}
	=
	\inner{\aq{r}}{\adjointmap{C} \aq{s}}_{M^{-1}}
	,
\end{equation*}
amounting to $\adjointmap{C} = M C^\hermitian M^{-1}$.
(For completeness, we remark that the $M$-adjoint of a primal endomorphism $B \in \cL(X)$ is given by $\adjointmap{B} = M^{-1} B^\hermitian M$.)

In the case of $A \, P^{-1} \in \cL(\antiDualSpace{X})$, the adjoint of $A \, P^{-1}$ is therefore given by
\begin{equation}
	\label{eq:adjoint-of-A-Pinverse}
	\adjointmap{(A \, P^{-1})}
	=
	M (A \, P^{-1})^\hermitian M^{-1}
	\in
	\cL(\antiDualSpace{X})
	.
\end{equation}
The normality condition for $A \, P^{-1}$ thus becomes
\begin{equation}
	\label{eq:normality-of-A-Pinverse}
	A \, P^{-1} \adjointmap{(A \, P^{-1})}
	=
	\adjointmap{(A \, P^{-1})} A \, P^{-1}
	.
\end{equation}
\cite{FaberManteuffel:1984:1} showed, in the finite-dimensional setting, that the only interesting case is that of polynomial degree $s \le 1$.
In their paper, the authors present three separate sub-cases due to how the discussion develops and the nature of their proofs.
However, we encapsulate these as a single case.
The case $s \le 1$ corresponds to
\begin{equation}
	\label{eq:Faber-Manteuffel-operator-structure}
	A \, P^{-1}
	=
	\alpha_0 \, \idmatrix
	+
	\alpha_1 \, \adjointmap{(A \, P^{-1})}
\end{equation}
for some $\alpha_0, \alpha_1 \in \C$.
The three cases of interest in \cite{FaberManteuffel:1984:1} are:
$(\alpha_0,\alpha_1)=(0,1)$, \ie, $A \, P^{-1}$ is self-adjoint with respect to the $M^{-1}$-inner product
\begin{equation}
	\label{eq:A-Pinverse-is-Hermitian}
	A \, P^{-1}
	=
	\adjointmap{(A \, P^{-1})}
	=
	M (A \, P^{-1})^\hermitian M^{-1};
\end{equation}
$(\alpha_0,\alpha_1) = (r,0)$ with $r \in \C$ arbitrary, \ie, the degree of the minimum polynomial is $1$;
and a third case we develop as a corollary to the Faber--Manteuffel result.

\begin{corollary}[of Lemma~3 in \cite{FaberManteuffel:1984:1}]
	\label{corollary:faber-manteuffel-third-structure}
	The third matrix structure described by Faber--Manteuffel has the form $(\alpha_0,\alpha_1) = (r \, \e^{\iu\theta},-\e^{2\iu\theta})$ with $r,\theta \in \R$ arbitrary, which corresponds to the eigenvalues of $A \, P^{-1}$ lying on some line in the complex plane.
\end{corollary}
\begin{proof}
	The structure shown in \cite{FaberManteuffel:1984:1} is shown to be (using our language)
	\begin{align}
		A \, P^{-1}
		=
		\e^{\iu\theta}
		\paren[auto]{(}{)}{\frac{r}{2} \idmatrix + C}
		,
		\label{eqn:APinv-as-shifted-skew}
	\end{align}
	where $C\in\cL(X^\ast)$ is some skew-adjoint endomorphism (\ie $\adjointmap{C} = - C$), with respect to the $M^{-1}$-inner product.
	It follows from some linear algebraic manipulation
	\begin{align*}
		\adjointmap{(A \, P^{-1})}
		&
		=
		\e^{-\iu\theta}
		\paren[auto]{(}{)}{\frac{r}{2} \idmatrix - C}
		\\
		\iff
		C
		=
		&
		\frac{r}{2} \idmatrix
		-
		\e^{\iu\theta} \adjointmap{(A \, P^{-1})}
		.
	\end{align*}
	Substituting into \eqref{eqn:APinv-as-shifted-skew} yields
	\begin{equation*}
		A \, P^{-1}
		=
		r \, \e^{\iu\theta} \idmatrix - \e^{2\iu\theta} \adjointmap{(A \, P^{-1})}
		,
	\end{equation*}
	which is the form we sought to prove.

		Any eigenvalue $\lambda\eqqcolon x + \iu \, y$ of an endomorphism exhibiting this structure would necessarily satisfy
		\begin{align*}
			\lambda
			=
			r \, \e^{\iu\theta}
			-
			\e^{2\iu\theta} \, \complexconjugate{\lambda}
			.
		\end{align*}
		Multiplying through by $\e^{-\iu\theta}$ and rearranging yields the equation
		\begin{align*}
			\e^{-\iu\theta}\lambda
			+
			\complexconjugate{\e^{-\iu\theta} \, \lambda}
			=
			r
			\implies
			\Re{(\e^{-\iu\theta} \, \lambda)}
			=
			r/2
			\implies
			x \cos \theta + y \sin \theta
			=
			r/2
			,
		\end{align*}
		which is the equation of a line in the complex plane.
\end{proof}
In other words, $A \, P^{-1}$ is a shifted version of the skew-adjoint endomorphism~$C$, \ie, $A \, P^{-1} = \frac{r}{2} \idmatrix + C$, with the spectrum subsequently rotated by the angle~$\theta$ about the origin through the factor~$\e^{\iu\theta}$.
Its eigenvalues therefore lie on the line $\Re \paren[auto](){\e^{-\iu\theta} \lambda} = r/2$ in the complex plane.
Over a real vector space, both sides of $A \, P^{-1} = r \, \e^{\iu\theta} \idmatrix - \e^{2\iu\theta} \adjointmap{(A \, P^{-1})}$ are real, and a comparison with the complex conjugate relation yields $\sin(2\theta) \, \adjointmap{(A \, P^{-1})} = r \sin(\theta) \, \idmatrix$.
Unless $A \, P^{-1}$ is a multiple of the identity, this forces $\theta \in \set{0, \pi/2}$ modulo~$\pi$: for $\theta = 0$, the operator is shifted skew-adjoint without rotation and its eigenvalues lie on a vertical line, while $\theta = \pi/2$ forces $r = 0$, which is the self-adjoint first case.
This is one of the places announced in \cref{section:introduction} where the real case asks for more than dropping complex conjugates.
One can see that the case $\alpha_1 = 0$ would not be realistically produced by any preconditioner $P$.
However, there are examples of preconditioners producing some other cases arising in the literature.
For practical examples thereof, see \cref{section:variants-of-gmres-in-the-literature}, and \cref{subsection:short-recurrences} for the resulting short-recurrent canonical minimal residual method.

\subsection{Does Allowing \texorpdfstring{$M$}{M} or \texorpdfstring{$W$}{W} to be Definite Increase Algorithmic Flexibility?}
\label{subsection:M-hpd-W-definite}

Throughout this section we have required $M$ and $W$ to be HPD.
Weakening this requirement to PD achieves nothing over a complex space, where the two properties coincide.
There is, however, a genuinely weaker condition under which the constructions above still make sense, and it is under this condition that Faber and Manteuffel studied the present question in a follow-up \cite{FaberManteuffel:1987:1} to their seminal paper.
Following them, we call $M$ \emph{definite} if
\begin{equation}
	\label{eq:definite-sesquilinear-form}
	\dual{M \, \pq{x}}{\pq{x}}
	=
	\pqsup{x}{\hermitian} M \, \pq{x}
	\ne
	0
	\quad
	\text{for all } \pq{x} \in X, \; \pq{x} \ne 0
	,
\end{equation}
\ie, if the quadratic form induced by~$M$ has no zero other than $\pq{x} = 0$, and analogously for~$W$.
The inverse $M^{-1} \in \cL(\antiDualSpace{X},X)$ is then definite in the same sense, since $\aqsup{r}{\hermitian} M^{-1} \aq{r} = \complexconjugate{\pqsup{x}{\hermitian} M \, \pq{x}}$ holds for $\aq{r} = M \, \pq{x}$, so that we may speak of a definite $M^{-1}$ or $W^{-1}$ as well.
Two comments on the terminology are in order.
The form is termed \emph{bilinear} in \cite{FaberManteuffel:1987:1}, yet it is sesquilinear in today's terminology: antilinear in its second argument, just as our duality pairing is.
We refrain from describing condition \eqref{eq:definite-sesquilinear-form} in terms of the field of values, since the latter is reserved for endomorphisms in this paper, which~$M$ is not.
An equivalent formulation of \eqref{eq:definite-sesquilinear-form} is that the Hermitian part of $\e^{\iu \theta} M$ is HPD for some $\theta \in \R$, which follows from the convexity of the range of the quadratic form induced by~$M$, together with a separation argument.
The definite matrices are therefore precisely the unimodular rotations of the matrices with HPD Hermitian part, and they constitute a strictly larger class than the HPD ones.
Over a real vector space the picture collapses to two cases: the only unimodular scalars being $\pm 1$, a definite matrix is either positive definite or negative definite.
This is also seen directly from the intermediate value theorem, the quadratic form being continuous and free of zeros on the connected unit sphere.
The relaxation retains content in the real case nonetheless, since the quadratic form sees only the symmetric part of the matrix, so that a definite matrix need not itself be symmetric; this is the situation considered in \cite[p.~183]{FaberManteuffel:1987:1}.
This is one of the places announced in \cref{section:introduction} where the real case asks for more than dropping complex conjugates.

Definite matrices which are not Hermitian are easy to come by.
Whenever the Hermitian part of~$M$ is HPD, we have
\begin{equation*}
	\Re \paren[normal](){\pqsup{x}{\hermitian} M \, \pq{x}}
	=
	\frac{1}{2} \pqsup{x}{\hermitian} (M + M^\hermitian) \, \pq{x}
	>
	0
	\quad
	\text{for all } \pq{x} \ne 0
	,
\end{equation*}
so that $M$ is definite.
Adding a non-zero skew-Hermitian matrix to an HPD one produces such an~$M$, definite but not Hermitian.
Shifted skew-Hermitian operators of this kind are among the practically relevant instances singled out in \cite[Section~4]{FaberManteuffel:1987:1}.

We first consider whether there is any benefit in allowing $M$ to be definite but not Hermitian.

Observe that $M^{-1}$ is only used in the minimization process of $\norm{\aq{r}}_{M^{-1}}^2$, which agrees with $\dual{\aq{r}}{M^{-1} \aq{r}}$ in case $M^{-1}$ is HPD.
If $M^{-1}$ is definite but not Hermitian, then $\dual{\aq{r}}{M^{-1} \aq{r}}$ fails to be real, and there is no longer a quantity to be minimized.
The most one can ask of a definite~$M^{-1}$ is that the real part of this expression be positive, and minimize that instead.
Nothing is gained by doing so, since
\begin{equation*}
	\Re \dual{\aq{r}}{M^{-1} \aq{r}}
	=
	\frac{1}{2} \paren[big](){\dual{\aq{r}}{M^{-1} \aq{r}} + \dual{\aq{r}}{M^{-\hermitian} \aq{r}}}
	=
	\frac{1}{2} \dual[normal]{\aq{r}}{(M^{-1} + M^{-\hermitian}) \, \aq{r}}
	.
\end{equation*}
Here we used $\complexconjugate{\dual{\aq{r}}{M^{-1} \aq{r}}} = \dual{\aq{r}}{M^{-\hermitian} \aq{r}}$.
The right-hand side is the quadratic form of the Hermitian part of~$M^{-1}$, and it is positive for all $\aq{r} \ne 0$ precisely when that Hermitian part is HPD.
Therefore it suffices to replace $M^{-1}$ by its Hermitian part $\paren[normal](){M^{-1} + M^{-\hermitian}} / 2$, and no generality is lost.
Thus without loss of generality, we consider only the case $M^{-1}$ HPD, which is equivalent to $M$ HPD.

Let us now consider $W^{-1} \ne M^{-1}$, definite but not necessarily Hermitian.
Here the symmetrization just carried out is unavailable.
The map $W^{-1}$ does not enter an objective to be minimized, but rather the orthogonality conditions of the Arnoldi process, and replacing it by its Hermitian part alters those conditions.
It is this asymmetry between the roles of~$M$ and~$W$ which makes the question worth asking at all.
This case is considered in \cite{FaberManteuffel:1987:1}, and we demonstrate how results from this paper can be derived using the more modern Arnoldi-based presentation of \gmres \cite{SaadSchultz:1986:1} upon which we build this work.

A consequence of the assumption that $W^{-1}$ is definite but not necessarily Hermitian is that it no longer induces an inner product.
The sesquilinear form it induces, which we refer to as a \emph{definite $W^{-1}$-form}, is neither Hermitian nor positive.
In particular, $\omega_j \coloneqq \dual{\aq{v_j}}{W^{-1} \aq{v_j}}$, which is non-zero by definiteness, need not be real, so that $\norm{\,\cdot\,}_{W^{-1}}$ is undefined.
This relaxes the requirement of \cref{algorithm:Arnoldi-dual-Krylov-subspaces} that $W$ be HPD, but the steps of that algorithm do not survive the relaxation unchanged.
Its orthogonalization coefficients have to be taken as $h_{j,\ell} \coloneqq \dual{\aq{v_{\ell+1}}}{W^{-1} \aq{v_j}} / \omega_j$; the step in \cref{line:Arnoldi-dual-Krylov-subspaces:orthogonalization-coefficients} of \cref{algorithm:Arnoldi-dual-Krylov-subspaces} is the special case $\omega_j = 1$, which is available only when $W$ is HPD.
Nor can the~$\omega_j$ be normalized to one: rescaling $\aq{v_j}$ by~$\alpha$ multiplies $\omega_j$ by $\abs{\alpha}^2$, so that the modulus of~$\omega_j$ may be set to one while its phase is left invariant.
The subdiagonal entries $h_{\ell+1,\ell}$, which normalize the new basis vectors in \cref{line:Arnoldi-dual-Krylov-subspaces:normalization} of \cref{algorithm:Arnoldi-dual-Krylov-subspaces}, thereby lose their meaning as norms.
They become mere scaling factors, which may be any non-zero numbers, \eg, chosen such that $\abs{\omega_{\ell+1}} = 1$, and nothing in the following depends on this choice.
The vectors $\aq{v_1}, \ldots, \aq{v_k}$ which form a basis of $\krylov{k}{A \, P^{-1}}{\aq{r_0}}$ now exhibit only a one-sided orthogonality.
This amounts to
\begin{equation}
	\label{eq:one-sided-orthogonality}
	\Omega_k
	\coloneqq
	\aqsup{V_k}{\hermitian} W^{-1} \aq{V_k}
\end{equation}
being an upper-triangular matrix whose entries are $(\Omega_k)_{ij} = \aqsup{v_i}{\hermitian} W^{-1} \aq{v_j}$ and whose diagonal carries the $\complexconjugate{\omega_j}$, non-zero but not equal to one.

Apart from these modifications the Arnoldi iteration is unchanged, but there is a further price for orthogonalizing with a definite $W^{-1}$-form: \emph{we can no longer implement \gmres using Givens rotations}.
Since $\norm{\,\cdot\,}_{W^{-1}}$ is undefined, we normalize $\aq{v_1} \coloneqq \aq{r_0} / \norm{\aq{r_0}}_{M^{-1}}$ instead, so that $\norm{\aq{r_0}}_{W^{-1}}$ is replaced by $\norm{\aq{r_0}}_{M^{-1}}$ in \eqref{eq:Arnoldi_residual_minimization_objective}.
Proceeding with the minimization of \eqref{eq:Arnoldi_residual_minimization_objective}, we recognize that the associated normal equations are
\begin{equation}
	\label{eq:normal_equations}
	H_{k+1,k}^\hermitian \, \Gamma_{k+1}^{\vphantom{\hermitian}} \, H_{k+1,k}^{\vphantom{\hermitian}} \, \vy
	=
	H_{k+1,k}^\hermitian \, \Gamma_{k+1}^{\vphantom{\hermitian}} \, \norm{\aq{r_0}}_{M^{-1}} \, \ve_1
	,
\end{equation}
where $\Gamma_{k+1} = \aqsup{V_{k+1}}{\hermitian} M^{-1} \aq{V_{k+1}}$ is HPD since $M$ is HPD.
Inserting the solution of \eqref{eq:normal_equations} into the middle term of the equality \eqref{eq:progressive_update} yields
\begin{equation}
	\label{eq:primal_correction}
	\pq{x_k}
	=
	\pq{x_0}
	+
	P^{-1}
	\,
	\aq{V_k}
	\,
	\paren[big](){H_{k+1,k}^\hermitian \, \Gamma_{k+1}^{\vphantom{\hermitian}} \, H_{k+1,k}^{\vphantom{\hermitian}}}^{-1}
	H_{k+1,k}^\hermitian
	\,
	\Gamma_{k+1}^{\vphantom{\hermitian}}
	\,
	\norm{\aq{r_0}}_{M^{-1}}
	\,
	\ve_1
	.
\end{equation}
This implies that the standard Givens rotations approach to progressive computation of the minimizer in each iteration is not available to us.

Before one considers whether or not an efficient implementation does exist, one must ask a more fundamental question: does this method introduce a type of iteration algorithmically different from standard \gmres?
One can indeed show that it does \emph{not}.

\begin{theorem}
	\label{theorem:gmres-in-definite-form-is-equivalent-to-inner-product}
	A \gmres iteration wherein the Arnoldi method is carried out \wrt a definite $W^{-1}$-form and residual minimization \wrt an $M^{-1}$-inner product is algorithmically equivalent to a \gmres iteration completely carried out \wrt the true inner product induced by $M^{-1}$.
\end{theorem}
\begin{proof}
	We proceed by showing constructively that a \gmres iteration built on Arnoldi orthogonalization using the definite $W^{-1}$-form with residual minimization \wrt an $M^{-1}$-inner product can be equivalently expressed in terms of an alternative basis for the dual Krylov subspace built by an Arnoldi process \wrt the $M^{-1}$-inner product.

	Observe that $\Gamma_{k+1}$ is HPD and thus admits the Cholesky factorization $\Gamma_{k+1} = S_{k+1}^\hermitian S_{k+1}^{\vphantom{\hermitian}}$.
	We can insert this into \eqref{eq:primal_correction}, resulting in
	\begin{equation}
		\label{eq:primal_correction_with_modified_Hessenberg}
		\pq{x_k}
		=
		\pq{x_0}
		+
		P^{-1}
		\,
		\aq{V_k}
		\,
		\paren[big](){%
			H_{k+1,k}^\hermitian
			\,
			S_{k+1}^\hermitian
			\,
			S_{k+1}^{\vphantom{\hermitian}}
			\,
			H_{k+1,k}^{\vphantom{\hermitian}}
		}^{-1}
		H_{k+1,k}^\hermitian
			\,
		S_{k+1}^\hermitian
			\,
		S_{k+1}^{\vphantom{\hermitian}}
		\,
		\norm{\aq{r_0}}_{M^{-1}}
		\,
		\ve_1
		.
	\end{equation}
	Notice that $S_{k+1} \, H_{k+1,k}$ is still upper Hessenberg, as it is the product of an upper triangular and an upper Hessenberg matrix.
	Furthermore, observe that since $S_{k+1}$ is upper triangular, $\ve_1$ is an eigenvector of $S_{k+1}$.
	Consequently, the last three terms in \eqref{eq:primal_correction_with_modified_Hessenberg} become
	\begin{equation}
		\label{eq:upper-triangular-S-eig}
		S_{k+1}
		\,
		\norm{\aq{r_0}}_{M^{-1}}
		\,
		\ve_1
		=
		s_{1,1}
		\,
		\norm{\aq{r_0}}_{M^{-1}}
		\,
		\ve_1
	\end{equation}
	where $s_{1,1}$ is the real and positive $(1,1)$ entry of $S_{k+1}$.
	The resulting expression resembles the \gmres update \wrt the primal Krylov subspace and \emph{some} inner product.
	It is straightforward to check that the basis $\aq{T_k} \coloneqq \aqsup{V_k}{\vphantom{-1}} \, S_k^{-1}$ satisfies \emph{an} Arnoldi-like relation \wrt $A \, P^{-1}$, namely
	\begin{equation*}
		A \, P^{-1} \aq{T_k}
		=
		\aqsup{V_{k+1}}{\vphantom{-1}}
		\,
		H_{k+1,k}^{\vphantom{-1}}
		\,
		S_k^{-1}
		=
		\aqsup{V_{k+1}}{\vphantom{-1}}
		\,
		S_{k+1}^{-1}
		\,
		S_{k+1}^{\vphantom{-1}}
		\,
		H_{k+1,k}^{\vphantom{-1}}
		\,
		S_k^{-1}
		=
		\aq{T_{k+1}}
		\,
		\widehat{H}_{k+1,k}
		,
	\end{equation*}
	where $\widehat{H}_{k+1,k} = S_{k+1}^{\vphantom{-1}} \, H_{k+1,k}^{\vphantom{-1}} \, S_k^{-1}$, and we observe that $\widehat{H}_{k+1,k}$ is upper Hessenberg as it is the product of triangular and Hessenberg matrices.

	Furthermore, since $\aq{V_k}$ and $\aq{T_k}$ are related by right multiplication by an upper-triangular matrix, the columns successively span the same sequentially contained family of subspaces.
	Thus, we are able to conclude that the columns of $\aq{T_k}$ successively span the Krylov subspace for each iteration~$k$ and that the columns can be built by an Arnoldi-like process described by the Hessenberg matrix $\widehat{H}_{k+1,k}$.

	Lastly, we show that the correction term from \eqref{eq:primal_correction_with_modified_Hessenberg} can be represented as a \gmres-like minimization in terms of this new basis $\aq{T_k}$ with this Arnoldi-like relation.
	Indeed, inserting $S_k^{-1} S_k^{\vphantom{-1}}$ and $S_k^\hermitian S_k^{-\hermitian}$ into \eqref{eq:primal_correction_with_modified_Hessenberg}, the correction term can be written as
	\begin{align*}
		\MoveEqLeft
		P^{-1}
		\,
		\aqsup{V_k}{\vphantom{-1}}
		\,
		S_k^{-1}
		S_k^{\vphantom{-1}}
		\paren[big](){%
			H_{k+1,k}^\hermitian
			\,
			S_{k+1}^\hermitian
			S_{k+1}^{\vphantom{-1}}
			\,
			H_{k+1,k}
		}^{-1}
		S_k^\hermitian
		\,
		S_k^{-\hermitian}
		\,
		H_{k+1,k}^\hermitian
		\,
		S_{k+1}^\hermitian
		\,
		s_{1,1}
		\norm{\aq{r_0}}_{M^{-1}}
		\,
		\ve_1
		\\
		&
		=
		P^{-1} \aq{T_k} \paren[big](){%
			\widehat{H}_{k+1,k}^\hermitian
			\,
			\widehat{H}_{k+1,k}^{\vphantom{\hermitian}}
		}^{-1}
		\widehat{H}_{k+1,k}^\hermitian
		\,
		s_{1,1}
		\,
		\norm{\aq{r_0}}_{M^{-1}}
		\,
		\ve_1
		.
	\end{align*}
	It remains only to show that $\aq{T_k}$ \emph{is} a true orthonormal basis \wrt the true inner product induced by $M^{-1}$.
	This is due to
	\begin{equation*}
		\aqsup{T_k}{\hermitian} M^{-1} \aq{T_k}
		=
		S_k^{-\hermitian}
		\,
		\aqsup{V_k}{\hermitian}
		\,
		M^{-1}
		\aq{V_k}
		\,
		S_k^{-1}
		=
		S_k^{-\hermitian}
		\,
		\Gamma_k^{\vphantom{-1}}
		\,
		S_k^{-1}
		=
		\idmatrix
		.
		\qedhere
	\end{equation*}
\end{proof}

Note that mathematically it was already clear that minimizing $\norm{\aq{r}}_{M^{-1}}$ would produce the same solution regardless of the choice of definite $W^{-1}$-form for orthogonalization.
Rather, the question of interest we sought to answer here is whether an algorithmic advantage could be gained through orthonormalization in a definite $W^{-1}$-form.
We have arrived at a conclusion analogous to that of \cite{FaberManteuffel:1987:1}, by a different and simpler route.
In our setting, the definite form enters only the basis and not the iterates.
Therein, the authors show from the perspective of error minimization methods (\ie, operating in what we call the primal setting) that working with a definite sesquilinear form does not yield any additional possibility of a short recurrence method.
Furthermore, they show that a matrix admits an $s$-term \enquote{orthogonal error} method with respect to a definite sesquilinear form if and only if it admits an $s$-term error minimization method with respect to a related true inner product.
They append a practical caveat which applies to our setting as well: while a definite form admits no method which a true inner product does not admit as well, it may be considerably cheaper to compute with the definite form than to determine the inner product equivalent to it; see \cite[p.~183]{FaberManteuffel:1987:1}.

With the alternative \gmres algorithm built on orthogonalization in a definite $W^{-1}$-form having been proven to be equivalent to true \gmres \wrt an $M^{-1}$-inner product, we can directly avail ourselves of the original Faber--Manteuffel results regarding the possibility of short-recurrences using a definite $W^{-1}$-form for orthogonalization.
\begin{corollary}
	\label{corollary:short-term-recurrences-in-gmres}
	If a \gmres method using a definite $W^{-1}$-form in the manner described in \cref{theorem:gmres-in-definite-form-is-equivalent-to-inner-product} admits a primal short recurrence, progressive updating formulation, it follows that, unless the minimal polynomial of $A \, P^{-1}$ has low degree, the triplet $(A,P,M)$ has the structure \eqref{eq:Faber-Manteuffel-operator-structure} described in \cite{FaberManteuffel:1984:1}.
\end{corollary}
\begin{proof}
	Most of the elements of this corollary have already been proven; thus it remains only to bring the pieces together to formulate the proof.
	If \gmres using the definite $W^{-1}$-form admits a primal short recurrence progressive update, this means we can write the \gmres update as $\pq{x_k} = \pq{x_{k-1}} + \gamma_k \, \pq{n_k}$, where $\pq{n_k}$ is the $k$-th column of the progressive update direction matrix $\pq{N_k}$ as defined in \eqref{eq:primal-progressive-update-vectors} and that $\pq{n_k}$ and $\gamma_k$ are constructable via short recurrences.

	From \eqref{eq:progressive_update}, the \gmres update can be expressed in the progressive updating basis as $\pq{x_0} + \pq{N_k} \paren[big][]{Q_k^\hermitian \, \norm{\aq{r_0}}_{M^{-1}} \, \ve_1}_{1:k}$.
	In this setting, the primal correction takes the form \eqref{eq:primal_correction_with_modified_Hessenberg}.
	We note that from \eqref{eq:upper-triangular-S-eig}, we can write
	\begin{equation*}
		H_{k+1,k}^\hermitian
		\,
		S_{k+1}^\hermitian
		\,
		S_{k+1}^{\vphantom{\hermitian}}
		\,
		\norm{\aq{r_0}}_{M^{-1}}
		\,
		\ve_1
		=
		H_{k+1,k}^\hermitian
		\,
		S_{k+1}^\hermitian
		\,
		\paren[big](){s_{1,1} \norm{\aq{r_0}}_{M^{-1}}} \, \ve_1
		.
	\end{equation*}
	Let
	\begin{math}
		\widehat{Q}_k
		\begin{bsmallmatrix}
			\widehat{R}_k
			\\
			\vnull^\transp
		\end{bsmallmatrix}
		=
		S_{k+1}
		\,
		H_{k+1,k}
	\end{math}
	be the full $QR$-factorization, with $\widehat{Q}_k \in \C^{(k+1) \times (k+1)}$ unitary and $\widehat{R}_k \in \C^{k \times k}$ upper triangular.
	Then \eqref{eq:primal_correction_with_modified_Hessenberg} becomes
	\begin{align*}
		\pq{x_k}
		&
		=
		\pq{x_0}
		+
		P^{-1}
		\,
		\aq{V_k}
		\,
		\paren[big](){%
			\widehat{R}_k^\hermitian
			\widehat{R}_k
		}^{-1}
		\begin{bsmallmatrix} \widehat{R}_k^\hermitian & \vnull \end{bsmallmatrix}
		\,
		\widehat{Q}_k^\hermitian
		\,
		\paren[big](){%
			s_{1,1}
			\norm{\aq{r_0}}_{M^{-1}}
		}
		\,
		\ve_1
		\\
		&
		=
		\pq{x_0}
		+
		P^{-1}
		\,
		\aq{V_k}
		\,
		\widehat{R}_k^{-1}
		\widehat{R}_k^{-\hermitian}
		\begin{bsmallmatrix} \widehat{R}_k^\hermitian & \vnull \end{bsmallmatrix}
		\,
		\widehat{Q}_k^\hermitian
		\,
		\paren[big](){%
			s_{1,1}
			\norm{\aq{r_0}}_{M^{-1}}
		}
		\,
		\ve_1
		\\
		&
		=
		\pq{x_0}
		+
		P^{-1}
		\,
		\aq{V_k}
		\,
		\widehat{R}_k^{-1}
		\paren[big][]{%
			\widehat{Q}_k^\hermitian
			\,
			\paren[big](){%
				s_{1,1}
				\norm{\aq{r_0}}_{M^{-1}}
			}
			\,
			\ve_1
		}_{1:k}
		.
	\end{align*}
	We note that this is the exact same updating formula we would have obtained by first applying \Cref{theorem:gmres-in-definite-form-is-equivalent-to-inner-product} to convert this to a \gmres iteration completely implemented with respect to the true $M^{-1}$-inner product with Hessenberg matrix $\widehat{H}_{k+1,k}$ and then passing to the progressive formulation \eqref{eq:progressive_update} directly.

	Thus, we can conclude that if a \gmres method using a definite $W^{-1}$-form can be expressed in terms of primal short recurrences, it must follow that the equivalent \gmres iteration with respect to the true $M^{-1}$-inner product must as well.
	The circumstances in which this will occur are precisely those described in \cite{FaberManteuffel:1984:1}.
\end{proof}
The goal in this section was to understand whether or not the use of an inner product or a definite $W^{-1}$-form distinct from $M^{-1}$ would yield additional algorithmic benefits, namely short recurrences.
It follows from \cref{theorem:gmres-in-definite-form-is-equivalent-to-inner-product} and \cref{corollary:short-term-recurrences-in-gmres} that the answer is negative.
Replacing the HPD requirement on~$W$ by definiteness therefore enlarges the class of admissible~$W$, but not the class of resulting iterations.
Additionally, we see that choosing $W = M$ brings about natural simplifications in the implementation of \gmres.
This choice, present in much of the literature, is the canonical choice.

\subsection{Presentation of Canonical \gmres Algorithm}
\label{subsection:canonical-gmres-algorithm}

For convenience, we provide here a complete description of the canonical \gmres for the solution of $A \, \pq{x} = \aq{b}$ where $A \in \cL(X,\antiDualSpace{X})$ and $\aq{b} \in \antiDualSpace{X}$.
As is customary in implementations, the upper Hessenberg matrix $H$ is generated one column at a time and then immediately triangularized by means of Givens rotations; see \cite[Algorithm~1]{BindelDemmelKahanMarques:2002:1}.
In \cref{algorithm:gmres}, we refer to the progressively triangularized matrix as $H$.
Note we also omit the changing index for~$H$.
In the implementation we provide, we additionally retain the original Hessenberg matrix for educational purposes.
The $M^{-1}$-orthonormal basis $\aq{V_k} = \begin{bsmallmatrix} \aq{v_1} & \cdots & \aq{v_k} \end{bsmallmatrix}$ of the dual Krylov subspace $\krylov{k}{A \, P^{-1}}{\aq{r_0}}$ is an additional, optional output.
The matrix $\pq{W_k} = \begin{bsmallmatrix} \pq{w_1} & \cdots & \pq{w_k} \end{bsmallmatrix}$ is available as an optional output as well.
So is the primal Krylov basis $\pq{Z_k} = \begin{bsmallmatrix} \pq{z_1} & \cdots & \pq{z_k} \end{bsmallmatrix}$, and the three are returned in the order $\aq{V}$, $\pq{W}$, $\pq{Z}$, as in \cref{algorithm:Arnoldi-dual-Krylov-subspaces}.
Since $W = M$ here, the vectors $\pq{w_j}$ are precisely the primal companions \eqref{eq:primal-companions-of-the-dual-Krylov-basis} of the dual Arnoldi basis.
They are carried along for the reason given there --- each one is reused in every subsequent iteration --- and they are $M$-orthonormal by \cref{lemma:orthonormal-basis-of-primal-Krylov-subspace}.
The vectors $\pq{z_\ell} = P^{-1} \aq{v_\ell}$, by contrast, are consumed immediately in forming $A \, \pq{z_\ell}$, and they are $P^\hermitian M^{-1} \! P$-orthonormal by the same lemma.
Note that \cref{step:gmres:evaluation-of-iterate} forms the iterate with a single application of $P^{-1}$ at the end, so that $\pq{Z_k}$ never has to be stored; it is retained only when it is requested.

\begin{algorithm}[The canonical \gmres method \protect{for solving $A \, \pq{x} = \aq{b}$}] \hfill
	\label{algorithm:gmres}
	\begin{algorithmic}[1]
		\Require $A \in \cL(X, \antiDualSpace{X})$ invertible
		\Require right-hand side $\aq{b} \in \antiDualSpace{X}$
		\Require initial guess $\pq{x_0} \in X$
		\Require $M \in \cL(X,\antiDualSpace{X})$ HPD
		\Comment{$M^{-1}$ represents a user-defined inner product in the space~$\antiDualSpace{X}$ and may be provided in the form of matrix-vector products $M^{-1} \aq{v}$}
		\Require $P \in \cL(X,\antiDualSpace{X})$ invertible
		\Comment{$P$ is a general \enquote{preconditioner} and may be provided in the form of matrix-vector products $P^{-1} \aq{v}$}
		\Ensure $\pq{x} \in X$ such that $\norm{\aq{r}}_{M^{-1}} = \norm{\aq{b} - A \, \pq{x}}_{M^{-1}}$ satisfies some convergence criteria
		\State Set $\aq{v_1} \coloneqq \aq{b} - A \, \pq{x_0}$
		\State Set $\pq{w_1} \coloneqq M^{-1} \aq{v_1}$
		\State Set $\gamma \coloneqq \dual{\aq{v_1}}{\pq{w_1}}^{1/2} = \paren[big](){\aqsup{v_1}{\transp} \complexconjugate{\pq{w_1}}}^{1/2}$
		\Comment{$\gamma = \norm{\aq{r_0}}_{M^{-1}}$}
		\State Set $\vg \coloneqq \gamma$
		\Comment{initially, $\vg = \norm{\aq{r_0}}_{M^{-1}}$}
		\State Set $\aq{v_1} \coloneqq \aq{v_1}/\gamma$
		\Comment{$\norm{\aq{v_1}}_{M^{-1}} = 1$}
		\State Set $\pq{w_1} \coloneqq \pq{w_1}/\gamma$
		\Comment{$\norm{\pq{w_1}}_M = 1$}
		\State Set $\aq{m} \coloneqq \aq{v_1}$
		\State Set $\eta_0 \coloneqq \gamma$
		\Comment{$\eta_0 = \norm{\aq{r_0}}_{M^{-1}}$}
		\For{$\ell = 1, 2, \ldots$}
		\Comment{preconditioned Arnoldi loop}
		\State{Test for convergence}
		\label{step:gmres:test_for_convergence}
		\State Set $\pq{z_\ell} \coloneqq P^{-1} \aq{v_\ell}$
		\Comment{new primal basis vector}
		\State Set $\aq{v_{\ell+1}} \coloneqq A \, \pq{z_\ell}$
		\Comment{new Krylov vector}
		\For{$j = 1, 2, \ldots, \ell$}
		\State Set $h_{j,\ell} \coloneqq \dual{\aq{v_{\ell+1}}}{\pq{w_j}} = \aqsup{v_{\ell+1}}{\transp} \complexconjugate{\pq{w_j}}$
		\Comment{orthogonalization coefficients}
		\State Set $\aq{v_{\ell+1}} \coloneqq \aq{v_{\ell+1}} - h_{j,\ell} \, \aq{v_j}$
		\Comment{$\aq{v_{\ell+1}} \perp_{M^{-1}} \aq{v_j}$}
		\EndFor
		\State Set $\pq{w_{\ell+1}} \coloneqq M^{-1} \aq{v_{\ell+1}}$
		\label{step:gmres:primal-companion}
		\State Set $h_{\ell+1,\ell} \coloneqq \dual{\aq{v_{\ell+1}}}{\pq{w_{\ell+1}}}^{1/2} = \paren[big](){\aqsup{v_{\ell+1}}{\transp} \complexconjugate{\pq{w_{\ell+1}}}}^{1/2}$
		\Comment{$h_{\ell+1,\ell} = \norm{\aq{v_{\ell+1}}}_{M^{-1}}$}
		\Statex
		\Comment{$h_{\ell+1,\ell} = \norm{\pq{w_{\ell+1}}}_M$}
		\If{$h_{\ell+1,\ell} \neq 0$}
		\State Set $\aq{v_{\ell+1}} \coloneqq \aq{v_{\ell+1}}/h_{\ell+1,\ell}$
		\Comment{$\norm{\aq{v_{\ell+1}}}_{M^{-1}} = 1$}
		\State Set $\pq{w_{\ell+1}} \coloneqq \pq{w_{\ell+1}}/h_{\ell+1,\ell}$
		\Comment{$\norm{\pq{w_{\ell+1}}}_M = 1$}
		\EndIf
		\For{$j = 1, 2, \ldots, \ell-1$}
		\Comment{apply previous Givens rotations}
		\State Set $\xi_1 \coloneqq h_{j,\ell}$ and $\xi_2 \coloneqq h_{j+1,\ell}$
		\State Set $h_{j,\ell} \coloneqq c_j \, \xi_1 + s_j \, \xi_2$
		\State Set $h_{j+1,\ell} \coloneqq -\complexconjugate{s_j} \, \xi_1 + \complexconjugate{c_j} \, \xi_2$
		\EndFor
		\State Set $\alpha \coloneqq \paren[big](){\abs{h_{\ell,\ell}}^2 + \abs{h_{\ell+1,\ell}}^2}^{1/2}$
		\State Set $c_\ell \coloneqq \abs{h_{\ell,\ell}} / \alpha$ and $s_\ell \coloneqq \sgn(h_{\ell,\ell}) \, \complexconjugate{h_{\ell+1,\ell}} / \alpha$
		\label{step:gmres:cosine-and-sine}
		\Comment{new Givens rotation}
		\State Set $h_{\ell,\ell} \coloneqq \sgn(h_{\ell,\ell}) \, \alpha$
		\State Set $h_{\ell+1,\ell}\coloneqq 0$
		\State Set $\vg \coloneqq \begin{psmallmatrix} \vg \\ -\complexconjugate{s_\ell} \, g_\ell \end{psmallmatrix} \in \C^{\ell+1}$
		\Comment{extend least-squares right-hand side}
		\State Set $g_\ell \coloneqq c_\ell \, g_\ell$
		\Comment{apply Givens rotation}
		\State Set $\eta \coloneqq \abs{g_{\ell+1}}$
		\Comment{$\eta = \norm{\aq{r_\ell}}_{M^{-1}}$}
		\State Set $\aq{m} \coloneqq - s_\ell \, \aq{m} + c_\ell \, \aq{v_{\ell+1}}$
		\State Set $\vy_\ell \coloneqq \paren[normal][]{H}_{1:\ell,1:\ell}^{-1}\paren[big][]{\vg}_{1:\ell}$
		\label{step:gmres:evaluation-of-least-squares-solution}
		\Comment{$\paren[normal][]{H}_{1:\ell,1:\ell}$ is upper triangular}
		\State Set $\pq{x_\ell} \coloneqq \pq{x_0} + P^{-1} [\aq{V}]_{:,1:\ell} \, \vy_\ell$
		\label{step:gmres:evaluation-of-iterate}
		\Comment{$[\aq{V}]_{:,1:\ell} = \begin{bsmallmatrix} \aq{v_1} & \cdots & \aq{v_\ell} \end{bsmallmatrix}$}
		\EndFor
	\end{algorithmic}
\end{algorithm}
In \cref{step:gmres:cosine-and-sine}, $\sgn(h)$ for $h \neq 0$ is defined as $h / \abs{h}$, which for real~$h$ is the usual sign, and we set $\sgn(0) \coloneqq 1$.

We refer to \cref{algorithm:gmres} as
\begin{equation}
	\label{eq:gmres-calling-convention}
	\GMRES{A}{P^{-1}}{M^{-1}}{\aq{b}}{\pq{x_0}}
	,
\end{equation}
considering it as a function that produces a sequence of iterates $\family{\pq{x_0}, \pq{x_1}, \ldots}$ in~$X$.
The execution pattern in \eqref{eq:gmres-calling-convention} is chosen with the convention in mind that the first three arguments, $A$, $P^{-1}$ and $M^{-1}$, are user-defined maps that the algorithm will need to be able to apply.
In accordance with our naming convention, $A$ is applied to primal vectors in~$X$ while $P^{-1}$ and $M^{-1}$ are applied to antidual vectors in~$\antiDualSpace{X}$, but all of the above are represented by coefficient vectors in~$\C^n$.
In terms of matrices, the user must therefore provide \cref{algorithm:gmres} with functions that evaluate matrix-vector products with $A$, $P^{-1}$ and $M^{-1}$.
An implementation need not demand these actions in that form.
The one accompanying this paper \cite{HerzogSoodhalter:2026:2}, for instance, also accepts the matrices $P$ and $M$ themselves, factorizes each once and solves against it.
The distinction is worth keeping in mind when transcribing~\eqref{eq:gmres-calling-convention}: a matrix argument is read as the operator, a function argument as its inverse action.

Note that \cref{step:gmres:evaluation-of-least-squares-solution,step:gmres:evaluation-of-iterate} of \cref{algorithm:gmres} are not strictly necessary until after the end of the main for loop but they are meant to clarify the sequence of iterates output by \eqref{eq:gmres-calling-convention}.

\begin{remark}[separation of roles of preconditioner and inner product]
	\label{remark:roles-of-preconditioner-and-inner-product}
	The above derivation of canonical \gmres clearly separates the roles of the preconditioner~$P$ and the inner product~$M$.
	The preconditioner acts to dictate the order in which the primal correction and dual residual Krylov spaces are explored.
	The notion of the residual $\aq{r} = \aq{b} - A \, \pq{x}$ is not affected by the preconditioner.
	The role of the $M^{-1}$-inner product is to provide a meaningful way to measure the residual norm.
	Details and examples are provided in \cref{subsection:dimensional-consistency} and \cref{section:numerical-experiments}.

	The separation is not merely conceptual: it permits choices that a method tying the two together cannot make.
	\minres is such a method, in that the preconditioner induces the norm in which the residual is measured, so that $M = P$ is forced upon it.
	Canonical \gmres imposes no such link, and the two need not even depend on the same data: in the parameter study of \cref{section:numerical-experiments} the preconditioner depends on both constants of the problem, while the inner product depends on only one of them.
	The price is the short recurrence, which survives only when $A \, P^{-1}$ is normal \wrt $\inner{\cdot}{\cdot}_{M^{-1}}$, and for Hermitian~$A$ with $P \ne M$ it generally is not; see \cref{subsection:short-recursion-and-normality}.
	Even for a Hermitian problem, then, there is something to weigh: a residual norm that stays meaningful across a parameter family, against a recurrence of fixed length.

	The independence of the ideas of preconditioning and inner product for residual norm minimization has been pointed out previously in \cite{Essai:1998:1,SarkisSzyld:2007:1,GuettelPestana:2014:1,SpillaneSzyld:2024:1}.
	In the discussion of left- and right"=preconditioned versions of \gmres in the literature, the preconditioner is often presented as an entity that modifies the original problem $A \, \pq{x} = \aq{b}$.
	In canonical \gmres, instead, we are led to leaving the problem unchanged and viewing the preconditioner as an algorithmic component.
	We refer to the literature review in \cref{section:variants-of-gmres-in-the-literature} regarding how to reconcile these different views.
\end{remark}

\begin{remark}[basis independence]
	\label{remark:basis-independence}
	Canonical \gmres is defined through the operators $A$, $P$ and $M$ in $\cL(X,\antiDualSpace{X})$ and the inner products they induce, which are all basis-free.
		Passing to a matrix representation, as we have done in \cref{subsection:primal-and-antidual-spaces}, amounts to choosing a basis of~$X$ together with the corresponding dual basis of~$\antiDualSpace{X}$.
		Let $S \in \C^{n \times n}$ denote the invertible basis transformation matrix, under which a primal coefficient vector transforms as $\pq{x} \mapsto S^{-1} \pq{x}$ and an antidual one as $\aq{r} \mapsto S^\hermitian \aq{r}$.
		The data then transform as $A \mapsto S^\hermitian A S$, $P \mapsto S^\hermitian P S$ and $M \mapsto S^\hermitian M S$ --- one and the same Hermitian congruence for all three, because all three represent sesquilinear forms on~$X$, \ie, linear maps into the antidual space~$\antiDualSpace{X}$.
	Transforming the right-hand side and the initial guess accordingly, $\aq{b} \mapsto S^\hermitian \aq{b}$ and $\pq{x_0} \mapsto S^{-1} \pq{x_0}$, the iterates and residuals produced by \cref{algorithm:gmres} satisfy $\pq{x_k} \mapsto S^{-1} \pq{x_k}$ and $\aq{r_k} \mapsto S^\hermitian \aq{r_k}$, so that the residual norms $\norm{\aq{r_k}}_{M^{-1}}$ and the stopping criterion are unchanged and the method is independent of the chosen basis.
	A traditional implementation with $M = \idmatrix$ does not share this property: fixing $M = \idmatrix$ ties the residual measurement to one particular basis, so under a change of basis one transforms $A$ and $P$ but continues to measure the residual in the standard norm, and both the residual magnitude and the stopping criterion then depend on the basis.
	The familiar instance of this is $P = M$.
	That choice makes canonical \gmres coincide with \minres, at least for Hermitian~$A$, for which the name is reserved; the resulting method is then \minres implemented expensively, since it builds a full Arnoldi basis where a short recurrence would do.
	The converse does not hold: standard \gmres, with $M = \idmatrix$ fixed, is not \minres in disguise for any choice of preconditioner (other than $P = \idmatrix$), because no preconditioner can make the $\idmatrix$-norm of the residual into the norm the problem calls for.
	The inner product is what decides that, and it is precisely the argument a traditional implementation does not offer.
	The corresponding statement for the primal-only variant of \cref{subsection:case-A-endomorphism} is different, in that the data no longer obey a single transformation law; it is given in \cref{section:primal-only-gmres}.
\end{remark}

\begin{remark}[restarts]
	\label{remark:restarts}
	We must store the dual Arnoldi basis $\aq{V_k}$, together with the growing cost of orthogonalizing against it, is the well-known reason to limit the iteration count in practice, which is classically achieved by restarting.
	In the present framework, a restarted method requires no additional machinery.
	Since canonical \gmres is formulated for an arbitrary initial guess~$\pq{x_0}$, one simply re-invokes $\GMRES{A}{P^{-1}}{M^{-1}}{\aq{b}}{\pq{x_0}}$ after every $m$ steps with $\pq{x_0}$ set to the iterate produced by the previous cycle.
	Each cycle then minimizes the residual $\norm{\,\cdot\,}_{M^{-1}}$-norm over the dual Krylov subspace $\krylov{m}{A \, P^{-1}}{\aq{r_0}}$ generated from the current residual, and the algorithmic choices of preconditioner~$P$ and inner product~$M$ carry over unchanged.
	Restarts are demonstrated in our public code repository \cite{HerzogSoodhalter:2026:2} but they are not built into our implementation of canonical \gmres.
\end{remark}

A reasonable stopping criterion for \cref{algorithm:gmres} in \cref{step:gmres:test_for_convergence} is a combination of relative and absolute criteria, \eg,
\begin{equation}
	\label{eq:stopping_criterion_gmres}
	\eta
	\le
	\min \set[big]{\RTOL \, \eta_0, \; \ATOL}
	\quad
	\Leftrightarrow
	\quad
	\norm{\aq{r}}_{M^{-1}}
	\le
	\min \set[big]{\RTOL \, \norm{\aq{r_0}}_{M^{-1}}, \; \ATOL}
	.
\end{equation}
A relative-only criterion is then obtained by setting $\ATOL = \infty$, while an absolute-only criterion results from setting $\RTOL$ to any number larger than~$1$.

In addition to the stopping criterion \eqref{eq:stopping_criterion_gmres}, the iteration terminates in the event of a \emph{lucky} (or \emph{happy}) \emph{breakdown}, \ie, when $h_{\ell+1,\ell} = 0$.
In exact arithmetic, this occurs if and only if $\pq{x_\ell}$ is already the exact solution (equivalently, $\aq{r_\ell} = 0$), in which case the dual Krylov subspace $\krylov{\ell}{A \, P^{-1}}{\aq{r_0}}$ is $A \, P^{-1}$-invariant; see \cite[Propositions~6.6 and~6.10]{Saad:2003:1}.

\subsection{The Case \texorpdfstring{$A \in \cL(X)$}{A an Endomorphism}}
\label{subsection:case-A-endomorphism}

Certain linear systems arise from a case where the underlying system matrix~$A$ represents an endomorphism, \ie, $A \in \cL(X)$, rather than a map in $\cL(X,\antiDualSpace{X})$.
This means the linear equation
\begin{equation*}
	A \, \pq{x}
	=
	\pq{b}
\end{equation*}
is entirely posed in the primal space~$X$.
A class of examples emerges from computing steady states of linear compartment models $\dot{\pq{x}} = \pq{b} - A \, \pq{x}$, which solve the linear system $A \, \pq{x} = \pq{b}$; see for instance \cite[Chapter~2]{CalvettiSomersalo:2012:1}.
Similar problems arise in finding the stationary distribution of a discrete-time Markov process.

In this setting, a preconditioner is not needed to form Krylov subspaces, but if a preconditioner is to be used, it necessarily is an invertible $P \in \cL(X)$.
We note that the inner product on the primal space is still induced by a Hermitian positive-definite matrix $M \in \cL(X,\antiDualSpace{X})$.
The relevant Krylov subspace for the residual $\pq{r} = \pq{b} - A \, \pq{x}$ is still $\krylov{k}{A \, P^{-1}}{\pq{r_0}}$, but now a subspace of $X$.
The derivation of \cref{algorithm:gmres} from first principles in this setting can be carried out completely analogously as above.
Adhering to our nomenclature conventions, minimization of the residual and orthogonalization of the Arnoldi basis are now carried out \wrt the $M$-inner product in~$X$ (rather than the $M^{-1}$-inner product of~$\antiDualSpace{X}$).
Formally, the changes in the resulting algorithm compared to \cref{algorithm:gmres} are that all occurrences of $\antiDualSpace{X}$ are replaced by $X$, all \aq{dual} vectors become \pq{primal}, and vice versa, and all occurrences of $M^{-1}$ are replaced by $M$ (again, just to maintain our naming conventions).
In contrast to \cref{algorithm:gmres}, we require matrix-vector products with $A$, $P^{-1}$ and $M$.
These changes are purely \emph{conceptual} in nature and have no algebraic implications: given the form of the expected inner product, the two algorithms produce the same basis, the same Hessenberg matrix and the same iterates.
What does change is how the orthogonalization coefficient is \emph{written}.
Both need a coefficient antilinear in the argument from the previous iteration, and the duality pairing is antilinear in its \pq{primal} argument; in \cref{algorithm:gmres} the vector from the previous iteration is the primal one, so the pairing supplies the conjugation, whereas here the roles are exchanged and it must be restored explicitly.
The conjugate is a feature of the notation, not of the computation --- but omitting it would produce a genuinely different, and incorrect, algorithm.
The resulting method is written out as \cref{algorithm:gmres-primal} in \cref{section:primal-only-gmres}, where it is also compared line by line with \cref{algorithm:gmres}.

\section{Variants of \gmres in the Literature}
\label{section:variants-of-gmres-in-the-literature}

In the literature, many authors have taken an approach to developing or analyzing a \gmres-type method similar to the canonical \gmres that we describe.
However, to the best of our knowledge, almost all works consider the algorithm in a completely algebraic context, \ie, $\R^n$ or $\C^n$.
We review these systematically, categorizing them by cases and interpreting them in the language we use in this paper.
Specifically, we use the function call pattern from \eqref{eq:gmres-calling-convention} to express algorithms in the literature in terms of canonical \gmres.
It should be noted that many incarnations of \gmres in the literature implicitly involve equations of endomorphisms.
To bring these into our nomenclature may require combining or splitting operators in ways that do not respect mapping properties.
We therefore read the calling convention~\eqref{eq:gmres-calling-convention} as follows throughout this section.
At the moment \gmres is invoked, its arguments are matrices and vectors and nothing more, and the mapping properties that we emphasize elsewhere in this paper are set aside.
This is a statement about how we invoke the method for exposition purposes of this section; it is not meant to communicate new claims about these non-canonical \gmres variants.
It is legitimate rather than merely expedient, since the algorithm performs the same arithmetic whichever interpretation its arguments carry.
One requirement is not set aside: the third argument must still represent a Hermitian positive-definite inner product, since otherwise the quantity being minimized is not a norm.

Wherever we can, we give two equivalent expressions for a variant, one of which respects the mapping properties while the other abuses notation for exposition purposes, as noted above.
The order is chosen so that the first expression is the one a reader will recognize as the variant under discussion.
The first line of~\eqref{eq:right-preconditioned-gmres-in-terms-of-canonical-gmres} is an instance: read $A$ and $P_R$ as maps in $\cL(X,\antiDualSpace{X})$, and $\idmatrix$ as the representation matrix of a Hermitian positive-definite inner product, and every argument is of the type the canonical algorithm expects.
In such an expression we keep the \pq{primal} and \aq{antidual} coloring.
In fact we keep it throughout this section: only vectors carry color, operators never do, and in every display below the vectors can be assigned unambiguously --- with the caveat that $\pq{b}$ is primal in the endomorphism case treated at the end of this section, whose problem is posed in~$X$ to begin with.
What differs from one expression to the next is the space the modified problem is posed in, and that we note case by case.

\subsection*{Right Preconditioning}

The \emph{right"=preconditioned \gmres} as in \cite[Section~9.3.2]{Saad:2003:1} with right preconditioner $P_R$ is usually understood to work with the standard $\ell_2$-inner product (represented by the identity matrix~$\idmatrix$) for orthogonalization and residual norm minimization; see for example the \matlab and \petsc implementations \cite{BarrettBerryChanDemmelDonatoDongarraEijkhoutPozoRomineVanDerVorst:1994:1} (cited in \matlab's documentation), \cite{BalayAbhyankarAdamsBrownBruneBuschelmanConstantinescuDenerFaibussowitschGroppIsaacKaushikKnepleyKongMcInnesMunsonRuppSananSarichSmithZhangZhangBensonSuhDalcinEijkhoutHaplaJolivetKarpeevKrugerMayMitchellRomanZampiniMillsZhang:2024:1}, respectively.
We can express it as
\begin{equation}
	\label{eq:right-preconditioned-gmres-in-terms-of-canonical-gmres}
	\begin{aligned}
		&
		\mrep{}{P_R^{-1}} \GMRES{A}{P_R^{-1}}{\idmatrix}{\aq{b}}{\pq{x_0}}
		\\
		\text{or equivalently}
		\quad
		&
		P_R^{-1} \GMRES{A \, P_R^{-1}}{\idmatrix}{\idmatrix}{\aq{b}}{P_R \, \pq{x_0}}
	\end{aligned}
\end{equation}
in terms of canonical \gmres.
Here and throughout, the application of $P_R^{-1}$ to the output of $\GMRES{A \, P_R^{-1}}{\idmatrix}{\idmatrix}{\aq{b}}{P_R \, \pq{x_0}}$ means that $P_R^{-1}$ is applied to each member of the sequence of iterates $x_0, x_1, \ldots$ individually.

The first line in \eqref{eq:right-preconditioned-gmres-in-terms-of-canonical-gmres} shows that right"=preconditioned \gmres can be understood as an instance of canonical \gmres, where the preconditioner $P_R$ acts as an \emph{algorithmic} choice.
On the other hand, the second line presents the perspective from which it can also be viewed as an application of canonical \gmres to a modified problem with the \enquote{preconditioned} matrix $A \, P_R^{-1}$.

We also note that canonical \gmres in full generality, \ie, with a user-defined inner product, would amount to
\begin{equation}
	\label{eq:canonical-gmres-in-terms-of-right-preconditioned-gmres}
	\begin{aligned}
		&
		\mrep{}{P^{-1}} \GMRES{A}{P^{-1}}{M^{-1}}{\aq{b}}{\pq{x_0}}
		\\
		\text{or equivalently}
		\quad
		&
		P^{-1} \GMRES{A \, P^{-1}}{\idmatrix}{M^{-1}}{\aq{b}}{P \, \pq{x_0}}
	\end{aligned}
\end{equation}
in the language of right preconditioning.

\subsection*{Left Preconditioning}

The \emph{left"=preconditioned \gmres} as in \cite[Section~9.3.1]{Saad:2003:1} with left preconditioner $P_L$ is likewise usually understood to work with the standard inner product for orthogonalization and residual norm minimization; we refer the reader again, for instance, to the \matlab and \petsc implementations, as well as \scipy's version of \gmres \cite{VirtanenGommersOliphantHaberlandReddyCournapeauBurovskiPetersonWeckesserBrightVanDerWaltBrettWilsonMillmanMayorovNelsonJonesKernLarsonCareyPolatFengMooreVanderPlasLaxaldePerktoldCimrmanHenriksenQuinteroHarrisArchibaldRibeiroPedregosaVanMulbregt:2020:1}.
We can express left"=preconditioned \gmres as
\begin{equation}
	\label{eq:left-preconditioned-gmres-in-terms-of-canonical-gmres}
	\begin{aligned}
		&
		\GMRES{P_L^{-1} A}{\idmatrix}{\idmatrix}{P_L^{-1} \aq{b}}{\pq{x_0}}
		\\
		\text{or equivalently}
		\quad
		&
		\GMRES{A}{P_L^{-1}}{P_L^{-\hermitian} \idmatrix \, P_L^{-1}}{\aq{b}}{\pq{x_0}}
		.
	\end{aligned}
\end{equation}
The first expression in \eqref{eq:left-preconditioned-gmres-in-terms-of-canonical-gmres} emphasizes the fact that left preconditioning produces a modified problem $P_L^{-1} A \, \pq{x} = P_L^{-1} \aq{b}$ and thus a modified notion of residual.
The second expression, which treats the left preconditioner as an algorithmic component, highlights the fact that left preconditioning produces minimization of the original residual in a norm impacted by an unrelated algorithmic component, namely, the $P_L^{-\hermitian} P_L^{-1}$-norm.
The two readings are posed in different spaces, and we abuse notation as described above for clarity.
In the first, $P_L^{-1} A$ is an endomorphism of~$X$ and the right"=hand side $P_L^{-1} \aq{b}$ is primal, so the modified problem and its residual live entirely in~$X$; this is the situation of \cref{subsection:case-A-endomorphism}.
In the second, every argument is of the type the canonical algorithm expects, once the inner product is read as the congruence $P_L^{-\hermitian} \idmatrix \, P_L^{-1}$: the outer factors map $\antiDualSpace{X} \to X$, the identity in the middle supplies the map $X \to \antiDualSpace{X}$ that a Hermitian positive-definite inner product represents, and the composition is again a map $\antiDualSpace{X} \to X$, as the third argument must be.
Right preconditioning is the mirror image: its modified problem is posed in~$\antiDualSpace{X}$, this one in~$X$.

In the same setting, \cite{CaiWidlund:1992:1} for example considered the same approach but with a non-standard inner product.
We can express this with the execution pattern
\begin{equation}
	\label{eq:left-preconditioned-gmres-with-non-standard-inner-product-in-terms-of-canonical-gmres}
	\begin{aligned}
		&
		\GMRES{P_L^{-1} A}{\idmatrix}{M}{P_L^{-1} \aq{b}}{\pq{x_0}}
		\\
		\text{or equivalently}
		\quad
		&
		\GMRES{A}{P_L^{-1}}{P_L^{-\hermitian} M \, P_L^{-1}}{\aq{b}}{\pq{x_0}}
		.
	\end{aligned}
\end{equation}
Following the same line of thinking, \cite{SarkisSzyld:2007:1} start from the left"=preconditioning perspective $\GMRES{P_L^{-1} \! A}{\idmatrix}{M}{P_L^{-1} \aq{b}}{\pq{x_0}}$ with a non-standard inner product~$M$ for residual minimization and orthogonalization.
They also transform this into the equivalent right"=preconditioned \gmres iteration
\begin{equation*}
	\begin{aligned}
		&
		\mrep{}{P_L^{-1}} \GMRES{A}{P_L^{-1}}{P_L^{-\hermitian} M \, P_L^{-1}}{\aq{b}}{\pq{x_0}}
		\\
		\text{or equivalently}
		\quad
		&
		P_L^{-1} \GMRES{A \, P_L^{-1}}{\idmatrix}{P_L^{-\hermitian} M \, P_L^{-1}}{\aq{b}}{P_L \, \pq{x_0}}
		.
	\end{aligned}
\end{equation*}
Notice that the very same operator~$P_L$, introduced as a left preconditioner, ends up in the position of a right preconditioner.
What distinguishes the two forms is not the operator but the inner product in which the residual is measured.

Vice versa, if we wanted to view canonical \gmres as in \eqref{eq:gmres-calling-convention} as a classical left"=preconditioned iteration, this would amount to
\begin{equation*}
	\begin{aligned}
		&
		\GMRES{A}{P^{-1}}{M^{-1}}{\aq{b}}{\pq{x_0}}
		\\
		\text{or equivalently}
		\quad
		&
		\GMRES{P^{-1} \! A}{\idmatrix}{P^\hermitian M^{-1} \! P}{P^{-1} \aq{b}}{\pq{x_0}}
		.
	\end{aligned}
\end{equation*}
This reading is again posed in~$X$: $P^{-1} \! A$ is an endomorphism, $P^{-1} \aq{b}$ is primal, and $P^\hermitian M^{-1} \! P$ is the inner product the modified problem carries.
This clearly shows that left"=preconditioning does not allow for a clear separation of the roles of the preconditioner and the inner product used for residual norm minimization.

\subsection*{Split Preconditioning}

\emph{Split"=preconditioned \gmres} is a combination of left and right preconditioning with preconditioners $P_L$ and $P_R$; see \cite[Section~9.3.3]{Saad:2003:1}.
We can express it as
\begin{equation}
	\label{eq:split-preconditioned-gmres-in-terms-of-canonical-gmres}
	\begin{aligned}
		&
		P_R^{-1} \GMRES{P_L^{-1} A \, P_R^{-1}}{\idmatrix}{\idmatrix}{P_L^{-1} \aq{b}}{P_R \, \pq{x_0}}
		\\
		\text{or equivalently}
		\quad
		&
		\mrep{}{P_R^{-1}} \GMRES{P_L^{-1} A}{P_R^{-1}}{\idmatrix}{P_L^{-1} \aq{b}}{\pq{x_0}}
		\\
		\text{or equivalently}
		\quad
		&
		\mrep{}{P_R^{-1}} \GMRES{A}{P_R^{-1} \idmatrix \, P_L^{-1}}{P_L^{-\hermitian} \idmatrix \, P_L^{-1}}{\aq{b}}{\pq{x_0}}
		.
	\end{aligned}
\end{equation}

Of the three expressions in~\eqref{eq:split-preconditioned-gmres-in-terms-of-canonical-gmres}, the last is the one that respects the mapping properties, once the two suppressed identities are written: in both the second and the third argument the outer factors map $\antiDualSpace{X} \to X$, and the identity between them supplies the map $X \to \antiDualSpace{X}$, so that each composition is again a map $\antiDualSpace{X} \to X$.
The first expression is of a kind we have not met before.
Its operator $P_L^{-1} A \, P_R^{-1}$ maps $\antiDualSpace{X} \to X$, the unknown $P_R \, \pq{x}$ is antidual, and both sides of the modified equation are primal; split preconditioning divides the preconditioner between the two sides and the resulting problem inherits neither of the two configurations seen so far.
The second expression is mixed and cannot be read consistently at all: its first argument is an endomorphism of~$X$, while its second acts on $\antiDualSpace{X}$.

Vice versa, if we wanted to view canonical \gmres as in \eqref{eq:gmres-calling-convention} as a classical split"=preconditioned iteration, we would need to relate $P_L$ and $P_R$ to the given $P$ and $M$.
To this end, suppose that $M = P_L^{\vphantom{\hermitian}} P_L^\hermitian$ is the factorization of choice, then canonical \gmres as in \eqref{eq:gmres-calling-convention} amounts to
\begin{equation}
	\label{eq:canonical-gmres-in-terms-of-split-preconditioned-gmres}
	\begin{aligned}
		&
		\mrep{}{P^{-1} P_L} \GMRES{A}{P^{-1}}{M^{-1}}{\aq{b}}{\pq{x_0}}
		\\
		\text{or equivalently}
		\quad
		&
		P^{-1} P_L \GMRES{P_L^{-1} A \, P^{-1} P_L}{\idmatrix}{\idmatrix}{P_L^{-1} \aq{b}}{P_L^{-1} P \, \pq{x_0}}
		.
	\end{aligned}
\end{equation}
Here the abuse of notation from the preamble covers something more than a composition: the factorization $M = P_L^{\vphantom{\hermitian}} P_L^\hermitian$ itself.
For it to compose, $P_L$ would have to map some auxiliary space into~$\antiDualSpace{X}$ and $P_L^\hermitian$ would have to map~$X$ into that space, factoring the Riesz map of \cref{subsection:inner-products-and-riesz-isomorphisms} through a third space.
Our setting provides no such space: $M$ maps $X$ onto~$\antiDualSpace{X}$ and that is all.

\subsection*{The Case \texorpdfstring{$P$}{P} is a Bramble--Pasciak-Type Preconditioner for a Saddle-Point Problem}

A number of authors including \cite{BramblePasciak:1988:1,Klawonn:1998:2,SchoeberlZulehner:2007:1,StollWathen:2008:1} consider the special case of designing block preconditioners for saddle-point problems that are tailored to the structure of the problem and induce a short-recurrence iteration with respect to a problem-specific inner product, exemplifying the short-recurrence conditions of \cref{subsection:short-recursion-and-normality}.
In \cite{StollWathen:2008:1}, the authors observe that the Bramble--Pasciak preconditioner proposed in \cite{BramblePasciak:1988:1} induces a preconditioned operator that is a positive endomorphism in a particular inner product but that ensuring this positivity in the construction of the preconditioner is computationally difficult.
Instead, they propose an alternate inner product (induced by HPD $M$, referred to as $H^+$ in the paper) for which a block-structured preconditioner~$P$ (referred to as $P^+$ in the paper) can be easily constructed that ensures self-adjointness of the left"=preconditioned operator $P^{-1} \! A$ with respect to~$M$.
The resulting preconditioned operator is, however, not a positive endomorphism.

Thus, they propose solving the problem using a \minres iteration in the $M$-inner product.
They call this the Bramble--Pasciak$^+$ preconditioner.
The resulting residual norm minimizing procedure can be expressed as
\begin{equation}
	\label{eq:Bramble-Pasciak-plus-preconditioned-minres-in-terms-of-canonical-gmres}
	\begin{aligned}
		&
		\GMRES{P^{-1} \! A}{\idmatrix}{M}{P^{-1} \aq{b}}{\pq{x_0}}
		\\
		\text{or equivalently}
		\quad
		&
		\GMRES{A}{P^{-1}}{P^{-\hermitian} M \, P^{-1}}{\aq{b}}{\pq{x_0}}
		.
	\end{aligned}
\end{equation}
This is the pair of \eqref{eq:left-preconditioned-gmres-with-non-standard-inner-product-in-terms-of-canonical-gmres} again, as it must be: the Bramble--Pasciak$^+$ iteration is a left"=preconditioned one with a non-standard inner product.
The second expression respects the mapping properties as printed, no identity having to be supplied, since $M$ already stands between the two outer factors of the congruence $P^{-\hermitian} M \, P^{-1}$.
The first is the modified problem posed in~$X$: $P^{-1} \! A$ is an endomorphism, $P^{-1} \aq{b}$ is primal, and $M$ is applied forward.

\subsection*{The Case \texorpdfstring{$P = M$}{P Equal to M} HPD}

The case where $P = M$ is HPD, \ie,
\begin{equation}
	\label{eq:canonical-gmres-with-P-equal-to-M}
	\GMRES{A}{M^{-1}}{M^{-1}}{\aq{b}}{\pq{x_0}}
	,
\end{equation}
has been discussed, for instance, in \cite{Starke:1997:1}, \cite[Algorithm~2.3]{ChanChowSaadYeung:1998:1} and \cite[Section~4.6]{Ernst:2000:1}.
This is the one variant in this section that calls for no abuse of notation at all: with the preconditioner equal to the Riesz map, every argument is already of the type the canonical algorithm expects.
By a minor rearrangement of steps in the Arnoldi process, similar to standard implementations of \minres, \cref{algorithm:gmres} can be rewritten so that only one application of $P^{-1}$ and no further applications of $M^{-1}$ are required per iteration in this case.

\subsection*{The Case \texorpdfstring{$A \in \cL(X)$}{A an Endomorphism}}

\cite{PestanaWathen:2013:1} consider the setting where $A$ and the left preconditioner $P_L$ represent endomorphisms, \ie, maps in $\cL(X)$ as laid out in \cref{subsection:case-A-endomorphism}.
In keeping with the relaxation of mapping properties announced at the beginning of this section, we nonetheless express their method in terms of canonical \gmres.
They assume that $A$ and $P_L$ are self-adjoint with respect to one and the same Hermitian, possibly indefinite, sesquilinear form, represented here by an invertible Hermitian~$M$, \ie, $M A = A^\hermitian M$ and $M P_L = P_L^\hermitian M$.
Then $P_L^{-1} A$ is self-adjoint with respect to the Hermitian form induced by~$M \, P_L$ \cite[eq.~(19)]{PestanaWathen:2013:1}.
The convergence analysis in the published version concerns a minimum residual method in a different inner product, derived from the eigenvectors of~$P_L^{-1} A$ \cite[Theorem~2]{PestanaWathen:2013:1}.
The preprint version \cite[Section~4]{PestanaWathen:2010:1} considers instead the case in which $M \, P_L$ is positive definite, and minimizes the residual in the $M \, P_L$-inner product, which amounts to the execution of
\begin{equation}
	\label{eq:pestana-wathen-as-canonical-gmres}
	\begin{aligned}
		&
		\GMRES{P_L^{-1} A}{\idmatrix}{M \, P_L}{P_L^{-1} \pq{b}}{\pq{x_0}}
		\\
		\text{or equivalently}
		\quad
		&
		\GMRES{A}{P_L^{-1}}{P_L^{-\hermitian} M}{\pq{b}}{\pq{x_0}}
		.
	\end{aligned}
\end{equation}
Both expressions are consistent throughout, in the setting of \cref{subsection:case-A-endomorphism} to which this subsection belongs: the problem $A \, \pq{x} = \pq{b}$ is posed entirely in~$X$, so $\pq{b}$ is primal here, unlike elsewhere in this section; $P_L^{-1} \! A$ and $P_L^{-1}$ are endomorphisms of~$X$; and $M \, P_L$ and $P_L^{-\hermitian} M$ are maps $X \to \antiDualSpace{X}$, the inner product applied forward, as that setting requires.
What the abuse of notation covers here is only the name: the arguments are of consistent types, but they are not the types the canonical calling convention~\eqref{eq:gmres-calling-convention} was written for.
This iteration admits short recurrences, as we now show in the endomorphism setting of \cref{subsection:case-A-endomorphism}.
The roles of $A \, P^{-1} \in \cL(\antiDualSpace{X})$ and of the $M^{-1}$-inner product in the short recurrence condition \eqref{eq:A-Pinverse-is-Hermitian} are taken by $A \, P^{-1} \in \cL(X)$ and the $M$-inner product, so that the condition reads $A \, P^{-1} = \adjointmap{(A \, P^{-1})} = M^{-1} (A \, P^{-1})^\hermitian M$.
In the first form of \eqref{eq:pestana-wathen-as-canonical-gmres}, the operator is $P_L^{-1} A$ and the inner product is induced by $M \, P_L$.
The condition therefore requires $M \, P_L \, P_L^{-1} A = M \, A$ to be Hermitian, which holds by assumption.
Hence $P_L^{-1} A$ is self-adjoint \wrt the $M \, P_L$-inner product, and the Arnoldi iteration admits short recurrences.

\section{Further Observations using the Canonical Form of \gmres}
\label{section:further-observations-using-the-canonical-form-of-gmres}

In this section, we discuss several further aspects of residual minimizing Krylov subspace methods in the language of canonical \gmres.
These include the occurrence of short recurrences, flexible preconditioning, and dimensional consistency.

\subsection{Short Recurrences}
\label{subsection:short-recurrences}

The general framework for the canonical minimal residual method allows us to develop a broader view on short recurrent \enquote{canonical \minres} than, \eg, in \cite[Section~4.1]{ElmanSilvesterWathen:2014:1} and \cite{GuennelHerzogSachs:2013:1}.
In these references, the authors considered real vector spaces, self-dual~$A$ (\ie, $A = A^\transp$) and symmetric positive definite $P = M$.
This turns out to be a special case of what follows, where we switch again to the complex setting for generality.

Consider the problem triplet $(A,\aq{b},M^{-1})$ for the case that $A \in \cL(X,\antiDualSpace{X})$ is \emph{not} necessarily Hermitian.
Suppose, however, we can select a preconditioner $P \in \cL(X,\antiDualSpace{X})$ such that $A \, P^{-1} \in \cL(\antiDualSpace{X})$ becomes self-adjoint with respect to the $M^{-1}$-inner product, \ie, $A \, P^{-1} = \adjointmap{(A \, P^{-1})}$.
By \eqref{eq:adjoint-of-A-Pinverse}, this reads
\begin{equation}
	\label{eq:self-adjointness-of-A}
	A \, P^{-1}
	=
	M (A \, P^{-1})^\hermitian M^{-1}
	\quad
	\text{or equivalently,}
	\quad
	M^{-1} \! A \, P^{-1}
	=
	(M^{-1} \! A \, P^{-1})^\hermitian
	.
\end{equation}
It is well documented that the associated Arnoldi iteration \wrt the $M^{-1}$-inner product can be executed via short recurrences with $s = 1$.
The easiest way to see this is to take the $M^{-1}$-inner product of \eqref{eq:Arnoldi-relation-extended} with $\aq{V_k}$, yielding
\begin{alignat*}{2}
	\MoveEqLeft
	\aqsup{V_k}{\hermitian}
	M^{-1}
	\!
	A
	\,
	P^{-1}
	\,
	\aq{V_k}
	\\
	&
	=
	\aqsup{V_k}{\hermitian}
	M^{-1}
	\paren[big][]{%
		\aq{V_k} \, H_k
		+
		h_{k+1,k}^{\vphantom{\transp}} \, \aqsup{v_{k+1}}{\vphantom{\transp}} \, \ve_k^{\,\transp}
	}
	&
	&
	\quad
	\text{by \eqref{eq:Arnoldi-relation-extended}}
	\\
	&
	=
	H_k
	+
	h_{k+1,k}^{\vphantom{\transp}}
	\aqsup{V_k}{\hermitian}
	M^{-1}
	\aqsup{v_{k+1}}{\vphantom{\transp}}
	\,
	\ve_k^{\,\transp}
	&
	&
	\quad
	\text{since $\aq{V_k}$ has $M^{-1}$-orthonormal columns}
	\\
	&
	=
	H_k
	&
	&
	\quad
	\text{since $\aqsup{V_k}{\hermitian} M^{-1} \aq{v_{k+1}} = 0 \in \C^k$}
	.
\end{alignat*}
The last equality holds because the Arnoldi process orthogonalizes each new basis vector against all previous ones.
As noted in \eqref{eq:self-adjointness-of-A}, $M^{-1} \! A \, P^{-1}$ is Hermitian, thus $H_k$ is Hermitian as well.
As $H_k$ has already been established to be upper Hessenberg, we can infer that it must be tridiagonal.
From this, we conclude that in any given iteration of Arnoldi's method, all but two of the orthogonalization coefficients are automatically zero.
As is customary in the literature, Arnoldi's method is recast as the short-recurrence Hermitian Lanczos method.

Multiple authors have derived the minimal residual method (\minres, introduced in \cite{PaigeSaunders:1975:1}) from the Hermitian Lanczos iteration; so we give an abbreviated derivation of \minres in this setting.
As $H_{k+1,k}$ is tri-diagonal, it admits a QR-factorization $H_{k+1,k} = Q_k \widehat{R}_k$ such that $\widehat{R}_k$ (and its upper $k\times k$ block $R_k$) is upper tri-diagonal.
We can further simplify \eqref{eq:progressive_update} since the correction directions $\pq{N_k}$ satisfy the relation
\begin{equation}
	\label{eq:relation-between-Nk-and-Vk}
	\pq{N_k} \, R_k
	=
	P^{-1} \, \aq{V_k}
	.
\end{equation}
The tri-diagonality of $R_k$ implies that each new column of $\pq{N_k}$ satisfies the short recurrence
\begin{equation}
	\label{eq:short-recurrence-for-Nk}
	\pq{n_k}
	=
	\frac{1}{r_{kk}}\paren[big](){P^{-1}\aq{v_k} - r_{k-1,k} \, \pq{n_{k-1}} - r_{k-2,k} \, \pq{n_{k-2}}}
	.
\end{equation}
Thus the storage requirements are reduced to the two previous Lanczos vectors and two most recent columns of $\pq{N_k} \in \cL(\C^k,X)$ to use in the short recurrences; and as we know from \cref{lemma:N-forms-an-ONB}, $\pq{N_k}$ forms an $A^\hermitian M^{-1} \! A$-orthonormal basis of search directions.
The procedure for the Givens rotations does not change, except that we only need to store the two most recent rotations to apply to the newest column of $H_{k+1,k}$.

To the best of our knowledge, the term \minres has been reserved for the case of Hermitian $A$ and $P = M$ HPD and corresponds to $(\alpha_0,\alpha_1) = (0,1)$ in \cite{FaberManteuffel:1984:1}; see \eqref{eq:A-Pinverse-is-Hermitian}.
We refer the reader to, for instance, \cite[Section~4.1]{ElmanSilvesterWathen:2014:1} and \cite{GuennelHerzogSachs:2013:1} in the setting of real vector spaces, and \cite[Section~2.5]{Greenbaum:1997:1} or \cite[Section~3.1.3]{Sogabe:2022:1} for the complex case, although preconditioning is not explicitly considered in the latter two.
A short recurrent version of \cref{algorithm:gmres} generalizes this and is applicable to the more general setting of \eqref{eq:self-adjointness-of-A}.

\subsection{Flexibly (Right-)Preconditioned \gmres is a Krylov Subspace Method}
\label{subsection:fmgres}

In practical terms, there are a variety of situations in which one does not commit to the choice of a preconditioner before the iteration, \eg, due to the expense of applying one fixed $P^{-1}$ exactly, or due to the availability of multiple preconditioners.
This situation led to the development of the flexible \gmres method; see \cite{Saad:1993:1} and \cite[Section~9.4]{Saad:2003:1}.
At each iteration~$k$, rather than applying a fixed (right) preconditioner $P^{-1}$, one instead applies an operator $P_k^{-1}$ in its place, which can vary from iteration to iteration.
This has a number of practical consequences for implementation and analysis.
An implementation of \gmres produces an approximation of the form $\pq{x_k} = \pq{x_0} + P^{-1} \, \aq{V_k} \, \vy_k$.
Since the residual norm can be measured implicitly without constructing the approximation, the basis $\pq{Z_k} = P^{-1} \, \aq{V_k}$ need not be stored; $P^{-1}$ can be applied to $\aq{V_k} \, \vy_k$ once the residual norm is below the requested tolerance.
We cannot take advantage of this convenience for flexibly preconditioned \gmres.
Instead, each $\pq{z_k} = P_k^{-1} \aq{v_k}$ must be stored to construct an approximation at the end of the iteration.

However, despite this difference in implementation and the fact that no fixed, single preconditioner is explicitly used, we point out that flexible right"=preconditioned \gmres still fits into the canonical \gmres framework we lay out in this paper.
Consider that, in the generic case and provided the applied vectors $\pq{z_k} = P_k^{-1} \aq{v_k}$ remain linearly independent, if one carries out the flexible \gmres iteration for $n = \dim(X)$~steps, this process would implicitly define a fixed preconditioner $P$, via the application of its inverse as follows,
\begin{equation}
	\label{eq:flexible-preconditioner}
	P^{-1}
	\colon
	\aq{v_k} \mapsto P_k^{-1} \aq{v_k}
	,
	\quad
	k = 1, 2, \ldots, n
	.
\end{equation}
Since the $\aq{v_k}$ are linearly independent --- and, by that assumption, so are the $\pq{z_k}$ ---, at iteration~$n$, this unambiguously defines a unique invertible preconditioner $P \in \cL(X,\antiDualSpace{X})$.
If instead the iteration terminates at some step $k < n$ --- because the residual tolerance is reached or a lucky breakdown occurs --- then $P^{-1}$ is prescribed only on $\Span \set{\aq{v_1}, \ldots, \aq{v_k}} = \krylov{k}{A \, P^{-1}}{\aq{r_0}}$.
Since the flexible iterates depend on $P^{-1}$ only through its action on this subspace, this suffices to identify the method with canonical \gmres; a globally defined preconditioner is recovered by extending $P^{-1}$ to any invertible operator in $\cL(\antiDualSpace{X},X)$ agreeing with these values, now without uniqueness.
This is the same interpretation that is considered in \cite{Notay:2000:1} for flexible conjugate gradients and is used in the analysis thereof.

Thus, in a flexible Arnoldi iteration, one generates an orthonormal basis for the Krylov subspace associated to the preconditioned operator $\krylov{k}{A \, P^{-1}}{\aq{r_0}}$; however, as one is not explicitly able to apply $P^{-1}$ to an arbitrary vector, one must store a basis for $P^{-1} \krylov{k}{A \, P^{-1}}{\aq{r_0}}$ as it is being generated in order to compute $\pq{Z_k} \, \vy_k = P^{-1} \, \aq{V_k} \, \vy_k$ at the end of the iteration.
Thus, what is often called the \emph{flexible Arnoldi relation}
\begin{equation}\label{eq:fl-arnoldi-relation}
	A \, \pq{Z_k}
	=
	\aq{V_{k+1}} \, H_{k+1,k}
\end{equation}
is, in fact, simply the Arnoldi relation \eqref{eq:Arnoldi-relation} with the fixed, implicitly-defined preconditioner~$P$.
We note that we have shown in \cref{lemma:orthonormal-basis-of-primal-Krylov-subspace} that the flexible Arnoldi vectors $\pq{Z_k}$ are $P^\hermitian M^{-1} \! P$-orthonormal.
The functional which is minimized at each iteration is the same as for \gmres in \eqref{eq:Arnoldi_residual_minimization_objective_M_equals_W}.
It is pointed out in \cite{Saad:1993:1} that one can store $\pq{Z_k}$ \enquote{offline} since it is not needed until the end of the computation.
Again, see, \eg, \cite[Section~9.4.1]{Saad:2003:1} for further details.

\subsection{Dimensional Consistency}
\label{subsection:dimensional-consistency}

We argue in \Cref{remark:philosophical-reason-for-working-with-dual-Krylov-subspaces} that problem \eqref{eq:A-times-x-equals-b} is described by the triplet $(A,\aq{b},M^{-1})$.
Here $M^{-1}$ fixes the norm in which we measure the residual in a way meaningful to the problem.
Consequently, $M$ can be conceived of as a quantity that is part of the \emph{problem} under consideration.
By contrast, the preconditioner~$P$ is a quantity associated with the \gmres \emph{algorithm} and its role is to control the generation of Krylov subspaces \eqref{eq:dual-Krylov-subspaces}.

In this section we demonstrate that these observations are in line with the concept of dimensionally consistent preconditioning introduced in \cite{Herzog:2021:1} for the specific case of symmetric operators~$A = A^\transp \in \cL(X,\antiDualSpace{X})$ on a real vector space~$X$ and \minres, in which the preconditioner~$P$ is taken identical to~$M$.
We extend this concept here to the case of general saddle-point problems in complex vector spaces and \gmres, where $P$ and $M$ are generally different.

Dimensionally consistent preconditioning is best motivated when the linear system under consideration has a $2 \times 2$-saddle-point structure that describes some physical system.
Such systems typically arise from partial differential equations.
To keep aspects of discretization out of the discussion, we present the example below in function spaces.
\gmres itself is applied to a conforming Galerkin discretization, in which the function spaces are replaced by finite-dimensional subspaces and the operators by the restrictions of the underlying forms to these subspaces, which affects neither the forms nor their physical units.

In a generic saddle-point setting, we have $X = V \times Q$ and $\antiDualSpace{X} = \antiDualSpace{V} \times \antiDualSpace{Q}$ and $A \, \pq{x} = \aq{b}$ can be partitioned as
\begin{equation}
	\label{eq:saddle-point_problem}
	\begin{bmatrix}
		A_0 & \dualmap{B_2}
		\\
		B_1 & -C
	\end{bmatrix}
	\begin{pmatrix}
		\pq{u}
		\\
		\pq{p}
	\end{pmatrix}
	=
	\begin{pmatrix}
		\aq{b_1}
		\\
		\aq{b_2}
	\end{pmatrix}
	.
\end{equation}
A typical example is the Oseen fluid flow problem; see for instance \cite[Section~8.2]{ElmanSilvesterWathen:2014:1}, where the unknowns represent fluid velocity~$\pq{u}$ and pressure~$\pq{p}$ on a bounded domain $\Omega \subseteq \R^3$.
For simplicity of the presentation, we choose no-slip boundary conditions.
Then the problem is formulated as follows: find $\pq{u} \in V \coloneqq H^1_0(\Omega)^3$ and $\pq{p} \in Q \coloneqq L^2_0(\Omega)$ satisfying \eqref{eq:saddle-point_problem}, where $A_0 \in \cL(V,\antiDualSpace{V})$, $B \coloneqq B_1 = B_2 \in \cL(V,\antiDualSpace{Q})$ and $C \in \cL(Q,\antiDualSpace{Q})$ are defined as
\begin{subequations}
	\label{eq:building_blocks_Oseen}
	\begin{align}
		\label{eq:building_blocks_Oseen_1}
		\dual{A_0 \pq{u}}{\pq{v}}
		&
		=
		\mu \int_\Omega D \pq{u} \dprod D \pq{v} \dx
		+
		\rho \int_\Omega \pqsup{v}{\transp} (D \pq{u}) \, U \dx
		,
		\\
		\label{eq:building_blocks_Oseen_2}
		\dual{B \pq{u}}{\pq{q}}
		&
		=
		- \int_\Omega (\div \pq{u}) \, \pq{q} \dx
		,
		\\
		\label{eq:building_blocks_Oseen_3}
		\dual{C \pq{p}}{\pq{q}}
		&
		=
		0
		.
	\end{align}
\end{subequations}
Here $D \pq{u}$ denotes the Jacobian of the velocity~$\pq{u}$, $D \pq{u} \dprod D \pq{v} = \trace((D \pq{u})^\transp D \pq{v})$ is the Frobenius inner product, and $U$ is a given velocity field.
Moreover, we have right-hand sides $\aq{b_2} = 0$ and $\dual{\aq{b_1}}{\pq{v}} = \int_\Omega F \cdot \pq{v} \dx$, where $F$ is a given volume force density (\eg, due to gravity).
Here $H^1_0(\Omega)^3$ is the $\R$-Sobolev space of vector-valued functions with zero traces, and $L^2_0(\Omega)$ denotes the space of square integrable functions with zero mean.
Since these spaces are real, the dual map $\dualmap{B} \in \cL(Q,\antiDualSpace{V})$ of~$B$ is defined by $\dual{\dualmap{B} \pq{p}}{\pq{v}} = \dual{B \pq{v}}{\pq{p}}$, and it is represented by the transpose~$B^\transp$ of the matrix representing~$B$.
The constants $\mu$ and $\rho$ denote the fluid's dynamic viscosity and density, respectively.

In the setting at hand, the quantities involved have the following physical units: $\unit{\pq{u}} = \unit{V} = \si{\meter\per\second}$, $\unit{\pq{p}} = \unit{Q} = \si{\newton\per\meter\squared}$, $\unit{F} = \si{\newton\per\meter\cubed}$, $\unit{\mu} = \si{\newton\second\per\meter\squared}$ and $\unit{\rho} = \si{\kilogram\per\meter\cubed}$.
This shows that the expression in the first block row of \eqref{eq:saddle-point_problem}, tested with a velocity test function $\pq{v}$, has the physical unit
\begin{equation*}
	\unit[auto]{\dual{A_0 \pq{u}}{\pq{v}} + \dual{\dualmap{B_2} \pq{p}}{\pq{v}} - \dual{\aq{b_1}}{\pq{v}}}
	=
	\si{\watt}
	\quad
	(\textup{Watt})
\end{equation*}
and consequently, the unit of the first residual space is $\unit{\antiDualSpace{V}} = \si{\watt} / \unit{\pq{v}} = \si{\newton}$, reminding us of the fact that the first equation in \eqref{eq:saddle-point_problem} represents a balance of forces.
Likewise, the second block row has the physical unit
\begin{equation*}
	\unit[auto]{\dual{B_1 \pq{u}}{\pq{q}} - \dual{C \pq{p}}{\pq{q}} - \dual{\aq{b_2}}{\pq{q}}}
	=
	\si{\watt}
\end{equation*}
and thus the second residual space has unit $\unit{\antiDualSpace{Q}} = \si{\watt} / \unit{\pq{q}} = \si{\meter\cubed\per\second}$, representing a volumetric fluid production rate.

Algebraically, as seen in \eqref{eq:Arnoldi_residual_minimization_objective}, \gmres minimizes and monitors the combined residual norm (squared), \ie,
\begin{equation}
	\label{eq:saddle-point_problem_combined_residual_norm}
	\norm[auto]{%
		\begin{pmatrix}
			\aq{r_1}
			\\
			\aq{r_2}
		\end{pmatrix}
	}_{M^{-1}}^2
	=
	\norm[auto]{%
		\begin{pmatrix}
			\aq{b_1} - A_0 \pq{u} - \dualmap{B_2} \pq{p}
			\\
			\aq{b_2} - B_1 \pq{u} + C \pq{p}
		\end{pmatrix}
	}_{M^{-1}}^2
	.
\end{equation}
Since the first and second residuals have different physical significance, $M \in \cL(X,\antiDualSpace{X})$ is naturally chosen to be block-diagonal as
\begin{equation*}
	M
	=
	\begin{bmatrix}
		M_1 & 0
		\\
		0 & M_2
	\end{bmatrix}
\end{equation*}
with $M_1 \in \cL(V,\antiDualSpace{V})$ and $M_2 \in \cL(Q,\antiDualSpace{Q})$ representing inner products in $V$ and $Q$, respectively.
By this we mean that $M_1$ not only maps $V$ into $\antiDualSpace{V}$ algebraically, but it also respects the respective physical units.
For instance, for the Oseen problem above, $\dual{M_1 \pq{u}}{\pq{v}} = \mu \int_\Omega D \pq{u} \dprod D \pq{v} \dx$ and $\dual{M_2 \pq{p}}{\pq{q}} = \mu^{-1} \int_\Omega \pq{p} \, \pq{q} \dx$ are acceptable since $\unit{\dual{M_1 \pq{u}}{\pq{v}}} = \unit{\dual{M_2 \pq{p}}{\pq{q}}} = \si{\watt}$ holds.
On the other hand, using the same blocks but without constants, \ie, $\dual{M_1 \pq{u}}{\pq{v}} = \int_\Omega D \pq{u} \dprod D \pq{v} \dx$ and $\dual{M_2 \pq{p}}{\pq{q}} = \int_\Omega \pq{p} \, \pq{q} \dx$ is not acceptable.
With any acceptable choice, \eqref{eq:saddle-point_problem_combined_residual_norm} becomes $\norm{\aq{r_1}}_{M_1^{-1}}^2 + \norm{\aq{r_2}}_{M_2^{-1}}^2$ and its physical unit is $\unit{V} \cdot \unit{\antiDualSpace{V}} = \unit{Q} \cdot \unit{\antiDualSpace{Q}} = \si{\watt}$.
We present in \cref{section:subgmres} a refined version of \gmres that allows the norms $\norm{\aq{r_1}}_{M_1^{-1}}^2$ and $\norm{\aq{r_2}}_{M_2^{-1}}^2$ of the two residual subvectors $\aq{r_1}$ and $\aq{r_2}$ to be monitored individually, at no additional cost.

The preconditioner~$P$ on the other hand can be any non-singular element of $\cL(V \times Q, \antiDualSpace{V} \times \antiDualSpace{Q})$, not necessarily block-diagonal.
Its structure is
\begin{equation*}
	P
	=
	\begin{bmatrix}
		P_{VV} & P_{QV} \\
		P_{VQ} & P_{QQ}
	\end{bmatrix}
	,
\end{equation*}
where $P_{VV} \in \cL(V,\antiDualSpace{V})$, $P_{QV} \in \cL(Q,\antiDualSpace{V})$, $P_{VQ} \in \cL(V,\antiDualSpace{Q})$ and $P_{QQ} \in \cL(Q,\antiDualSpace{Q})$.
The additional requirement that $P$ respects the physical units becomes $\unit{\dual{P_{VV} \pq{u}}{\pq{v}}} = \unit{\dual{P_{QV} \pq{p}}{\pq{v}}} = \unit{\dual{P_{VQ} \pq{u}}{\pq{q}}} = \unit{\dual{P_{QQ} \pq{p}}{\pq{q}}} = \si{\watt}$, so that $A \, P^{-1}$ is dimensionless.

As an example, we briefly analyze the ideal preconditioner and residual norm from \cite{KlawonnStarke:1999:1} (see also \cite{ElmanSilvester:1996:1} for the variant with a scaled pressure mass matrix in place of the Schur complement, which is the one we use in \cref{subsection:numerical-experiments:Oseen}) for the Oseen problem \eqref{eq:building_blocks_Oseen} from the perspective of dimensional consistency.
Their choice
\begin{equation*}
	P
	=
	\begin{bmatrix}
		A_0 & \dualmap{B} \\
		0 & - B A_0^{-1} \dualmap{B}
	\end{bmatrix}
\end{equation*}
is dimensionally consistent by construction.
The inner product~$M^{-1}$ in which the norm of the residual is measured is determined by
\begin{equation*}
	M
	=
	\begin{bmatrix}
		M_1 & 0
		\\
		0 & M_2
	\end{bmatrix}
	.
\end{equation*}
As we argued above, the choice $\dual{M_1 \pq{u}}{\pq{v}} = \mu \int_\Omega D \pq{u} \dprod D \pq{v} \dx$ and $\dual{M_2 \pq{p}}{\pq{q}} = \mu^{-1} \int_\Omega \pq{p} \, \pq{q} \dx$ is dimensionally consistent.
As we shall confirm in \cref{subsection:numerical-experiments:Oseen:parameter-robustness}, we also obtain a convergence result which is robust in both the dynamic viscosity~$\mu$ and density~$\rho$.
In \cite{KlawonnStarke:1999:1}, the factor $\mu^{-1}$ in $M_2$ is not present, and their convergence estimate incurs a weak dependence on~$\mu$.
With the ideal preconditioner~$P$ defined above, \gmres terminates after two steps in any inner product, since $A \, P^{-1} - \idmatrix$ is nilpotent; see \cite[Remark~4]{MurphyGolubWathen:2000:1}.
Still, without the factor $\mu^{-1}$ in $M_2$, the residual reduction achieved in the first step depends on~$\mu$.
In iteration counts, the dependence becomes visible once the Schur complement $B A_0^{-1} \dualmap{B}$ in~$P$ is replaced by an approximation, such as a multiple of the pressure mass matrix: with $M_2$ taken as the pressure mass matrix, the counts grow by about one iteration per factor of~$10$ that $\mu$ decreases, whereas with the factor $\mu^{-1}$ in place they are independent of~$\mu$.
To be precise, in their formulation, \eqref{eq:building_blocks_Oseen_1} is multiplied by $\rho^{-1} = \nu/\mu$, where $\nu \coloneqq \mu/\rho$ denotes the kinematic viscosity, and a factor $\rho$ is absorbed into the pressure, but the observation remains that a factor of $\nu^{-1}$ would be needed in $M_2$ for dimensional consistency.
We conjecture that dimensional consistency is strongly related to robust convergence.
Further examples which confirm this can be found in \cite{Herzog:2021:1}.

\section{Convergence Analysis}
\label{section:convergence-analysis}

In this section we address convergence properties framed in the context of canonical \gmres.
As usual, it is convenient to distinguish between the normal and non-normal cases.
We re-iterate that the normality of the endomorphism $A \, P^{-1} \in \cL(\antiDualSpace{X})$ is a property dependent on the choice of an inner product, here $M^{-1}$.
In this section, we require various matrix (operator) norms.
For a matrix $C \in \C^{n \times n}$ representing an endomorphism in $\cL(\antiDualSpace{X})$, we denote by
\begin{equation*}
	\EndoNorm{C}{M^{-1}}
	\coloneqq
	\max_{\aq{r} \in \C^n \setminus \set{0}} \frac{\norm{C \, \aq{r}}_{M^{-1}}}{\norm{\aq{r}}_{M^{-1}}}
\end{equation*}
the operator norm of~$C$ induced by the $M^{-1}$-inner product.
A matrix $S \in \C^{n \times n}$ representing a mere transformation of coordinates is measured in the standard norm, giving the operator norm $\EndoNorm{S}{\idmatrix} \coloneqq \max_{\vy \in \C^n \setminus \set{0}} \norm{S \, \vy}_{\idmatrix} / \norm{\vy}_{\idmatrix}$.
Further norms are introduced as needed.

A word on real vector spaces is in order, since this section works with eigenvalues.
When $X$ is real, so are $A \, P^{-1}$ and $\aq{r_0}$, but the characteristic polynomial of $A \, P^{-1}$ may have non-real roots.
We therefore carry out the analysis on the complexification of~$\antiDualSpace{X}$, with the $M^{-1}$-inner product extended sesquilinearly.
There these roots become eigenvalues, with complex eigenvectors.
The resulting bounds involve a minimum over complex polynomials~$\pi_k$ with $\pi_k(0) = 1$, whereas \gmres run in real arithmetic minimizes over real polynomials.
However, the two minima coincide.
To see this, split $\pi_k = p_k + \iu \, q_k$ into real polynomials $p_k$ and $q_k$, so that $p_k(0) = 1$ and $q_k(0) = 0$.
The vectors $p_k(A \, P^{-1}) \, \aq{r_0}$ and $q_k(A \, P^{-1}) \, \aq{r_0}$ are real, and so is their $M^{-1}$-inner product, since $M$ is real.
Consequently,
\begin{align*}
	\norm{\pi_k(A \, P^{-1}) \, \aq{r_0}}_{M^{-1}}^2
	&
	=
	\norm{p_k(A \, P^{-1}) \, \aq{r_0}}_{M^{-1}}^2
	+
	\norm{q_k(A \, P^{-1}) \, \aq{r_0}}_{M^{-1}}^2
	\\
	&
	\ge
	\norm{p_k(A \, P^{-1}) \, \aq{r_0}}_{M^{-1}}^2
	,
\end{align*}
\ie, replacing $\pi_k$ by its real part does not increase the residual norm.
Hence the minimum over complex polynomials is attained at a real polynomial, and it equals the residual norm of \gmres run in real arithmetic.
Every bound of this section, beginning with \eqref{eq:estimate_norm_kth_residual_normal_case} below and including those of \cref{subsection:convergence-analysis:field-of-values} in terms of the field of values, starts from this minimum and estimates it from above, and therefore applies verbatim to real problems, with the quantities on their right-hand sides computed over~$\C$.
This is one of the places announced in \cref{section:introduction} where the real case asks for more than dropping complex conjugates.

\subsection{Convergence Analysis in the Normal Case Based on Eigenvalues}
\label{subsection:convergence-analysis-normal-case}

We begin with the case of the endomorphism $A \, P^{-1} \in \cL(\antiDualSpace{X})$ being normal \wrt the $M^{-1}$-inner product in the antidual space $\antiDualSpace{X}$.
By \eqref{eq:normality-of-A-Pinverse}, this means
\begin{equation}
	\label{eq:normality-of-A-Pinverse-repeated}
	(A \, P^{-1})
	\,
	M (A \, P^{-1})^\hermitian M^{-1}
	=
	M (A \, P^{-1})^\hermitian M^{-1}
	\,
	(A \, P^{-1})
	.
\end{equation}
As is well known, $M^{-1}$-normality of $A \, P^{-1}$ implies the existence of a basis of $M^{-1}$-orthonormal eigenvectors.
When we take the columns~$\aq{u_i}$ of $\aq{U} \in \cL(\C^n,\antiDualSpace{X})$ to be these eigenvectors, we have $\inner{\aq{u_i}}{\aq{u_j}}_{M^{-1}} = \delta_{ij}$, and
\begin{equation}
	\label{eq:diagonalizability-of-A-Pinverse}
	A \, P^{-1} \aq{U}
	=
	\aq{U} \Lambda
	,
\end{equation}
where $\Lambda = \diag(\lambda_1, \ldots, \lambda_n)$ is the diagonal matrix of complex eigenvalues of $A \, P^{-1}$.
Even when $X$ is real, these eigenvalues, taken on the complexification, need not be real; see the discussion at the beginning of \cref{section:convergence-analysis}.
Denoting by $\Pi_k^0$ the set of complex polynomials of degree at most~$k$ satisfying $\pi_k(0) = 1$, it follows from \eqref{eq:iterates_and_residuals} and the fact that \gmres is minimizing the residual norm that
\begin{align}
	\norm{\aq{r_k}}_{M^{-1}}
	&
	=
	\min_{\pi_k \in \Pi_k^0} \norm{\pi_k(A \, P^{-1}) \, \aq{r_0}}_{M^{-1}}
	\le
	\min_{\pi_k \in \Pi_k^0} \EndoNorm{\pi_k(A \, P^{-1})}{M^{-1}} \, \norm{\aq{r_0}}_{M^{-1}}
	\notag
	\\
	&
	=
	\min_{\pi_k \in \Pi_k^0} \EndoNorm{\aq{U} \, \pi_k(\Lambda) \, \aqsup{U}{-1}}{M^{-1}} \, \norm{\aq{r_0}}_{M^{-1}}
	\notag
	\\
	&
	=
	\min_{\pi_k \in \Pi_k^0} \max_{\aq{r} \in \C^n \setminus \set{0}} \frac{\norm{\aq{U} \, \pi_k(\Lambda) \, \aqsup{U}{-1} \aq{r}}_{M^{-1}}}{\norm{\aq{r}}_{M^{-1}}} \, \norm{\aq{r_0}}_{M^{-1}}
	\notag
	\\
	&
	=
	\min_{\pi_k \in \Pi_k^0} \max_{\vy \in \C^n \setminus \set{0}} \frac{\norm{\pi_k(\Lambda) \, \vy}_{\idmatrix}}{\norm{\vy}_{\idmatrix}} \, \norm{\aq{r_0}}_{M^{-1}}
	=
	\min_{\pi_k \in \Pi_k^0} \EndoNorm{\pi_k(\Lambda)}{\idmatrix} \, \norm{\aq{r_0}}_{M^{-1}}
	.
	\label{eq:estimate_norm_kth_residual_normal_case}
\end{align}
The second equality is an immediate consequence of \eqref{eq:diagonalizability-of-A-Pinverse}.
Since
\begin{equation*}
	\EndoNorm{\pi_k(\Lambda)}{\idmatrix}
	=
	\max_{i = 1, \ldots, n} \abs{\pi_k(\lambda_i)}
\end{equation*}
holds due to the diagonality of~$\Lambda$, we have the following result.

\begin{theorem}[Residual norm estimate in the normal case]
	\label{theorem:residual_norm_estimate_normal_case}
	Suppose that $A \, P^{-1} \in \cL(\antiDualSpace{X})$ is normal \wrt the $M^{-1}$-inner product; see \eqref{eq:normality-of-A-Pinverse-repeated}.
	Let $\lambda_1, \ldots, \lambda_n \in \C$ denote the eigenvalues of $A \, P^{-1}$ according to multiplicity.
	Then the residuals $\aq{r_k}$ associated with \cref{algorithm:gmres} satisfy
	\begin{equation}
		\label{eq:GMRES_convergence_bound_normal_case}
		\norm{\aq{r_k}}_{M^{-1}}
		\le
		\norm{\aq{r_0}}_{M^{-1}}
		\min_{\pi_k \in \Pi_k^0} \max_{i = 1, \ldots, n} \abs{\pi_k(\lambda_i)}
		.
	\end{equation}
\end{theorem}
From here, we can compute further bounds using standard techniques for estimating upper bounds for minimax problems; see for instance \cite[Section~6.11]{Saad:2003:1}.

\subsection{Convergence Analysis in the General Case Based on the Spectral Decomposition}
\label{subsection:convergence-analysis-general-case:eigen-decomposition}

In this subsection we suppose that $A \, P^{-1} \in \cL(\antiDualSpace{X})$ is diagonalizable, but not necessarily normal \wrt the $M^{-1}$-inner product, so that
\begin{equation}
	\label{eq:optimal-H:diag}
	A \, P^{-1}
	=
	\aq{U} \Lambda \, \aqsup{U}{-1}
\end{equation}
holds with a diagonal $\Lambda = \diag(\lambda_1, \ldots, \lambda_n) \in \C^{n \times n}$ and an invertible $\aq{U} \in \cL(\C^n, \antiDualSpace{X})$ whose columns are eigenvectors of $A \, P^{-1}$.
Unlike in the normal case, the columns of $\aq{U}$ can no longer be assumed to form an $M^{-1}$-orthonormal system.
Writing $\aq{r_0} = \aq{U} \, \vw_0$, we have $\pi_k(A \, P^{-1}) \, \aq{r_0} = \aq{U} \, \pi_k(\Lambda) \, \aqsup{U}{-1} \aq{r_0}$, and therefore
\begin{equation}
	\label{eq:optimal-H:representation}
	\norm{\aq{r_k}}_{M^{-1}}
	=
	\min_{\pi_k \in \Pi_k^0} \norm{\aq{U} \, \pi_k(\Lambda) \, \aqsup{U}{-1} \aq{r_0}}_{M^{-1}}
	.
\end{equation}
Bounding the operator norm and splitting it through an intermediate copy of~$\C^n$, equipped with an inner product induced by an HPD matrix $H \in \C^{n \times n}$, we obtain the residual bound
\begin{subequations}
	\label{eq:optimal-H:split-bound}
	\begin{align}
		\norm{\aq{r_k}}_{M^{-1}}
		&
		\le
		\min_{\pi_k \in \Pi_k^0}
		\EndoNorm{\aq{U} \, \pi_k(\Lambda) \, \aqsup{U}{-1}}{M^{-1}}
		\,
		\norm{\aq{r_0}}_{M^{-1}}
		\label{eq:optimal-H:split-bound:1}
		\\
		&
		\le
		\HomoNorm{\aq{U}}{M^{-1}}{H}
		\min_{\pi_k \in \Pi_k^0}
		\EndoNorm{\pi_k(\Lambda)}{H}
		\,
		\HomoNorm{\aqsup{U}{-1}}{H}{M^{-1}}
		\,
		\norm{\aq{r_0}}_{M^{-1}}
		,
		\label{eq:optimal-H:split-bound:2}
	\end{align}
\end{subequations}
where the minimizing polynomials in the two lines generally differ.

The first inequality \eqref{eq:optimal-H:split-bound:1} is the price to pay so that the estimate becomes independent of the initial residual~$\aq{r_0}$ and it is not sharp in general.
At first glance, it appears that the second inequality is not sharp either, since it is based on the submultiplicativity of the operator norm.
However, we show in \cref{proposition:optimal-H} that the inequality in \eqref{eq:optimal-H:split-bound:2} is an equality for an appropriate choice of the inner product~$H$.
An optimal~$H$ depends on $\aq{U}$ and $M$ but not on $\pi_k(\Lambda)$ and is therefore valid independently of the iteration and the initial residual.

The three operator norms in \eqref{eq:optimal-H:split-bound:2} are given by
\begin{subequations}
	\label{eq:optimal-H:factors}
	\begin{align}
		\HomoNorm{\aq{U}}{M^{-1}}{H}
		&
		=
		\max_{\vy \in \C^n \setminus \set{0}} \frac{\norm{\aq{U} \, \vy}_{M^{-1}}}{\norm{\vy}_H}
		,
		\label{eq:optimal-H:factors:1}
		\\
		\EndoNorm{\pi_k(\Lambda)}{H}
		&
		=
		\max_{\vy \in \C^n \setminus \set{0}} \frac{\norm{\pi_k(\Lambda) \, \vy}_H}{\norm{\vy}_H}
		,
		\label{eq:optimal-H:factors:2}
		\\
		\HomoNorm{\aqsup{U}{-1}}{H}{M^{-1}}
		&
		=
		\max_{\aq{r} \in \antiDualSpace{X} \setminus \set{0}} \frac{\norm{\aqsup{U}{-1} \aq{r}}_H}{\norm{\aq{r}}_{M^{-1}}}
		,
		\label{eq:optimal-H:factors:3}
	\end{align}
\end{subequations}
and each of them depends on the choice of the inner product~$H$.
For a fixed polynomial, we abbreviate $D \coloneqq \pi_k(\Lambda)$.
The product of the three factors in \eqref{eq:optimal-H:split-bound:2}, after substituting $\aq{r} = \aq{U} \, \vy$, defines
\begin{equation}
	\label{eq:optimal-H:objective}
	F(H)
	\coloneqq
	\max_{\vy \in \C^n \setminus \set{0}} \frac{\norm{\aq{U} \, \vy}_{M^{-1}}}{\norm{\vy}_H}
	\;
	\max_{\vy \in \C^n \setminus \set{0}} \frac{\norm{D \, \vy}_H}{\norm{\vy}_H}
	\;
	\max_{\vy \in \C^n \setminus \set{0}} \frac{\norm{\vy}_H}{\norm{\aq{U} \, \vy}_{M^{-1}}}
	,
\end{equation}
so that \eqref{eq:optimal-H:split-bound} reads $\norm{\aq{r_k}}_{M^{-1}} \le \min_{\pi_k \in \Pi_k^0} F(H) \, \norm{\aq{r_0}}_{M^{-1}}$.
The product of the first and third factors,
\begin{equation*}
	\max_{\vy \neq 0} \frac{\norm{\aq{U} \, \vy}_{M^{-1}}}{\norm{\vy}_H}
	\;
	\max_{\vy \neq 0} \frac{\norm{\vy}_H}{\norm{\aq{U} \, \vy}_{M^{-1}}}
	=
	\HomoNorm{\aq{U}}{M^{-1}}{H} \, \HomoNorm{\aqsup{U}{-1}}{H}{M^{-1}}
	,
\end{equation*}
is a condition number of the eigenvector matrix~$\aq{U} \in \cL(\C^n,\antiDualSpace{X})$; unlike in the standard estimate, however, it involves two \emph{different} norms.
More precisely, $\aq{U}$ admits a singular value decomposition $\aq{U} \, Z = \aq{Y} \, \Sigma$ \wrt the $H$- and $M^{-1}$-inner products, where $Z \in \C^{n \times n}$ has $H$-orthonormal columns, $\aq{Y} \in \cL(\C^n,\antiDualSpace{X})$ has $M^{-1}$-orthonormal columns spanning the range of~$\aq{U}$, and $\Sigma = \diag(\sigma_1, \ldots, \sigma_n)$ collects the singular values $\sigma_1 \ge \cdots \ge \sigma_n > 0$.
Then $\HomoNorm{\aq{U}}{M^{-1}}{H} \, \HomoNorm{\aqsup{U}{-1}}{H}{M^{-1}} = \sigma_1 / \sigma_n$ is the \emph{generalized} condition number of the eigenvector matrix, so that \eqref{eq:optimal-H:split-bound} reads
\begin{equation}
	\label{eq:optimal-H:svd}
	\norm{\aq{r_k}}_{M^{-1}}
	\le
	\frac{\sigma_1}{\sigma_n}
	\min_{\pi_k \in \Pi_k^0}
	\EndoNorm{\pi_k(\Lambda)}{H}
	\,
	\norm{\aq{r_0}}_{M^{-1}}
	,
\end{equation}
and both $\sigma_1/\sigma_n$ and the middle factor depend on the choice of~$H$.

Most authors, if not all, tacitly adopt the standard inner product $H = \idmatrix$ in \eqref{eq:optimal-H:split-bound}, in addition to the choice $M = \idmatrix$ commonly made in previous analyses of \gmres.
The condition number then reduces to the familiar $\HomoNorm{\aq{U}}{\idmatrix}{\idmatrix} \, \HomoNorm{\aqsup{U}{-1}}{\idmatrix}{\idmatrix}$ in the sense of the standard norm, while the middle factor becomes $\max_{i} \abs{\pi_k(\lambda_i)}$.
This choice, however, leads to the estimate \eqref{eq:optimal-H:split-bound:2} being indeed suboptimal, as the following example illustrates.
\begin{example}
	\label{example:optimal-H-suboptimality}
	Let $\varepsilon \in \interval(]{0}{1}$ and consider $X = \R^2$ with $M = \idmatrix$,
	\begin{math}
		\aq{U_\varepsilon}
		=
		\begin{bsmallmatrix} 1 & 1 \\ 0 & \varepsilon \end{bsmallmatrix}
	\end{math}
	and
	\begin{math}
		D_\varepsilon
		=
		\begin{bsmallmatrix} 1 & 0 \\ 0 & 1 + \varepsilon \end{bsmallmatrix}
	\end{math}%
	,
	so that
	\begin{math}
		\aqsup{U_\varepsilon}{-1}
		=
		\begin{bsmallmatrix} 1 & -1/\varepsilon \\ 0 & 1/\varepsilon \end{bsmallmatrix}
	\end{math}
	holds.
	The columns of~$\aq{U_\varepsilon}$ are the eigenvectors of
	\begin{math}
		\aq{U_\varepsilon} D_\varepsilon \, \aqsup{U_\varepsilon}{-1}
		=
		\begin{bsmallmatrix} 1 & 1 \\ 0 & 1 + \varepsilon \end{bsmallmatrix}
	\end{math}%
	, and they enclose an angle of order~$\varepsilon$, while the associated eigenvalues $1$ and $1 + \varepsilon$ coalesce at the same rate.
	In the limit $\varepsilon \to 0$, this matrix degenerates into a Jordan block.

	For the standard choice $H = \idmatrix$, a direct computation gives
	\begin{equation*}
		F(\idmatrix)
		=
		\HomoNorm{\aq{U_\varepsilon}}{\idmatrix^{-1}}{\idmatrix}
		\,
		\EndoNorm{D_\varepsilon}{\idmatrix}
		\,
		\HomoNorm{\aqsup{U_\varepsilon}{-1}}{\idmatrix}{\idmatrix^{-1}}
		=
		\frac{\paren[big](){1 + \varepsilon} \, \paren[big](){2 + \varepsilon^2 + \sqrt{4 + \varepsilon^4}}}{2 \, \varepsilon}
		,
	\end{equation*}
	whereas the exact operator norm is
	\begin{equation*}
		\EndoNorm{\aq{U_\varepsilon} D_\varepsilon \, \aqsup{U_\varepsilon}{-1}}{\idmatrix^{-1}}
		=
		\frac{1}{2} \sqrt{2} \, \paren[Big](){3 + 2 \, \varepsilon + \varepsilon^2 + \sqrt{4 + \paren[auto](){1 + \varepsilon}^4}}^{1/2}
		.
	\end{equation*}
	For $\varepsilon = 1$, these evaluate to $3 + \sqrt{5} \approx 5.24$ and $\paren[big](){3 + \sqrt{5}}^{1/2} \approx 2.29$, respectively.
	As $\varepsilon \to 0$, however, $F(\idmatrix)$ grows like $2/\varepsilon$, while the exact operator norm remains bounded and tends to $\paren[big](){1 + \sqrt{5}}/2 \approx 1.62$.
	The standard choice thus overestimates the true value by a factor which is proportional to $1/\varepsilon$ and grows without bound.
	Intuitively, the standard estimate charges the full ill-conditioning $\HomoNorm{\aq{U_\varepsilon}}{\idmatrix^{-1}}{\idmatrix} \, \HomoNorm{\aqsup{U_\varepsilon}{-1}}{\idmatrix}{\idmatrix^{-1}} \approx 2/\varepsilon$ of the eigenvector matrix, although the matrix $\aq{U_\varepsilon} D_\varepsilon \, \aqsup{U_\varepsilon}{-1}$ is perfectly benign.
	Notice that it is essential here that the eigenvalues coalesce as the eigenvectors become parallel.
	For a fixed matrix $D \coloneqq \begin{bsmallmatrix} 1 & 0 \\ 0 & 2 \end{bsmallmatrix}$, for instance, the matrix $\aq{U_\varepsilon} D \, \aqsup{U_\varepsilon}{-1}$ has norm of order $\varepsilon^{-1}$ itself, and the overestimation factor remains bounded; it tends to~$4$ as $\varepsilon \to 0$.
\end{example}

The key to an optimal choice of~$H$ that minimizes the bound in \eqref{eq:optimal-H:split-bound} and, equivalently, \eqref{eq:optimal-H:svd}, is the identity $\norm{\aq{U} \, \vy}_{M^{-1}} = \norm{\vy}_{\widetilde{M}}$ with $\widetilde{M} \coloneqq \aqsup{U}{\hermitian} M^{-1} \aq{U}$.
Since $\aq{U}$ is invertible and $M^{-1}$ is Hermitian positive definite, so is $\widetilde{M} \in \HPD{n}$, and the identity states precisely that $\aq{U}$ is an \emph{isometry} from $(\C^n, \widetilde{M})$ onto $(\antiDualSpace{X}, M^{-1})$.
\begin{proposition}
	\label{proposition:optimal-H}
	Let $A \, P^{-1} = \aq{U} \Lambda \, \aqsup{U}{-1} \in \cL(\antiDualSpace{X})$ be diagonalizable, let $M \in \cL(X,\antiDualSpace{X})$ be Hermitian positive definite, and let $D \in \C^{n \times n}$ be arbitrary (not necessarily diagonal).
	Then the objective \eqref{eq:optimal-H:objective} satisfies
	\begin{equation}
		\label{eq:optimal-H:min}
		\min_{H \in \HPD{n}} F(H)
		=
		\EndoNorm{\aq{U} D \, \aqsup{U}{-1}}{M^{-1}}
		,
	\end{equation}
	and the minimum is attained at $H = \widetilde{M} = \aqsup{U}{\hermitian} M^{-1} \aq{U}$ and positive multiples thereof.
	At this choice, all singular values of~$\aq{U} \in \cL(\C^n,\antiDualSpace{X})$ (\wrt the $\widetilde{M}$- and $M^{-1}$-inner products) equal one, so the condition number of the eigenvector matrix satisfies $\HomoNorm{\aq{U}}{M^{-1}}{\widetilde{M}} \, \HomoNorm{\aqsup{U}{-1}}{\widetilde{M}}{M^{-1}} = 1$.
\end{proposition}
\begin{proof}
	For any $H \in \HPD{n}$, submultiplicativity of the operator norms through the intermediate space $(\C^n, H)$ gives
	\begin{equation*}
		\EndoNorm{\aq{U} D \, \aqsup{U}{-1}}{M^{-1}}
		\le
		\HomoNorm{\aq{U}}{M^{-1}}{H}
		\;
		\EndoNorm{D}{H}
		\;
		\HomoNorm{\aqsup{U}{-1}}{H}{M^{-1}}
		=
		F(H)
		,
	\end{equation*}
	which is the lower bound.
	It is attained at $H = \widetilde{M}$:
	since $\aq{U}$ is an isometry from $(\C^n, \widetilde{M})$ onto $(\antiDualSpace{X}, M^{-1})$, we have $\HomoNorm{\aq{U}}{M^{-1}}{H} = \HomoNorm{\aqsup{U}{-1}}{H}{M^{-1}} = 1$, and, substituting $\aq{r} = \aq{U} \, \vy$,
	\begin{align*}
		\EndoNorm{D}{\widetilde{M}}
		&
		=
		\max_{\vy \in \C^n \setminus \set{0}} \frac{\norm{D \, \vy}_{\widetilde{M}}}{\norm{\vy}_{\widetilde{M}}}
		=
		\max_{\vy \in \C^n \setminus \set{0}} \frac{\norm{\aq{U} D \, \vy}_{M^{-1}}}{\norm{\aq{U} \, \vy}_{M^{-1}}}
		\\
		&
		=
		\max_{\aq{r} \in \antiDualSpace{X} \setminus \set{0}} \frac{\norm{\aq{U} D \, \aqsup{U}{-1} \aq{r}}_{M^{-1}}}{\norm{\aq{r}}_{M^{-1}}}
		=
		\EndoNorm{\aq{U} D \, \aqsup{U}{-1}}{M^{-1}}
		.
	\end{align*}
	Hence $F(\widetilde{M}) = 1 \cdot \EndoNorm{\aq{U} D \, \aqsup{U}{-1}}{M^{-1}} \cdot 1$ meets the lower bound.
\end{proof}

\Cref{proposition:optimal-H} shows that the eigenvector conditioning inflating the standard estimate \eqref{eq:optimal-H:split-bound} is not a property of the operator $A \, P^{-1}$ or of the residual, but an artifact of the inner product~$H$ used to split the operator norm.
With the choice $H = \widetilde{M}$ it disappears entirely, and \eqref{eq:optimal-H:split-bound:2} becomes an equality, $F(\widetilde{M}) = \EndoNorm{\pi_k(A \, P^{-1})}{M^{-1}}$.
The price is that the middle factor $\EndoNorm{D}{\widetilde{M}} = \EndoNorm{\pi_k(\Lambda)}{\aqsup{U}{\hermitian} M^{-1} \aq{U}}$ is then the full operator norm rather than the eigenvalue-based quantity $\max_i \abs{\pi_k(\lambda_i)}$, so this optimal choice does not furnish a cheaply computable a priori bound.
It does, however, make the conceptual point that the ubiquitous choices $M = \idmatrix$ and $H = \idmatrix$ are suboptimal: by departing from them, nothing is lost through the splitting in \eqref{eq:optimal-H:split-bound:2}.
Optimized over~$H$ across the polynomial minimization, \eqref{eq:optimal-H:min} shows that the bound \eqref{eq:optimal-H:split-bound:2} recovers the ideal quantity $\min_{\pi_k \in \Pi_k^0} \EndoNorm{\pi_k(A \, P^{-1})}{M^{-1}}$.
For \cref{example:optimal-H-suboptimality}, the optimal inner product is
\begin{math}
	\widetilde{M}_\varepsilon
	=
	\aqsup{U_\varepsilon}{\hermitian} \idmatrix^{-1} \aqsup{U_\varepsilon}{\vphantom{\hermitian}}
	=
	\begin{bsmallmatrix} 1 & 1 \\ 1 & 1 + \varepsilon^2 \end{bsmallmatrix}
	,
\end{math}
for which $F(\widetilde{M}_\varepsilon)$ indeed equals the exact operator norm stated there, for every $\varepsilon \in \interval(]{0}{1}$.
For $\varepsilon = 1$, this is $F(\widetilde{M}_1) = \paren[big](){3 + \sqrt{5}}^{1/2} \approx 2.29$, as against $F(\idmatrix) = 3 + \sqrt{5} \approx 5.24$ for the standard choice.

There is one situation in which the optimal choice is at the same time eigenvalue-based.
\begin{corollary}
	\label{corollary:optimal-H-normal}
	Suppose that $\widetilde{M} = \aqsup{U}{\hermitian} M^{-1} \aq{U}$ is diagonal, equivalently, that the eigenvectors $\aq{u_1}, \ldots, \aq{u_n}$ are $M^{-1}$-orthogonal, which implies that $A \, P^{-1}$ is normal \wrt the $M^{-1}$-inner product.
	Then $H = \widetilde{M}$ is diagonal and, for the diagonal $D = \pi_k(\Lambda)$,
	\begin{equation*}
		\EndoNorm{D}{\widetilde{M}}^2
		=
		\lambdamax \paren[big](){\widetilde{M}^{-1} \! D^\hermitian \widetilde{M} D}
		=
		\max_{i = 1, \ldots, n} \abs{\pi_k(\lambda_i)}^2
		,
	\end{equation*}
	since $\widetilde{M}$, $\widetilde{M}^{-1}$, $D$ and $D^\hermitian$ are diagonal and commute.
	Consequently, the optimal bound is at once exact and eigenvalue-based,
	\begin{equation*}
		\min_{H \in \HPD{n}} F(H)
		=
		F(\widetilde{M})
		=
		\max_{i = 1, \ldots, n} \abs{\pi_k(\lambda_i)}
		,
	\end{equation*}
	recovering the normal-case estimate of \cref{theorem:residual_norm_estimate_normal_case}.
\end{corollary}

We close with a caveat.
Even the optimal choice $H = \widetilde{M}$ yields an \emph{exact} bound whose middle factor is no longer eigenvalue-based, and indeed the residual convergence of \gmres for non-normal operators cannot be completely characterized by the eigenvalues of $A \, P^{-1}$ in~$\Lambda$ alone.
This has been shown in \cite{GreenbaumPtakStrakos:1996:1}; see also \cite[Section~5.7.4]{LiesenStrakos:2013:1}.
These results have recently been extended to \gmres with arbitrary inner products; see \cite{MatalonSpillane:2025:1}.
Alternatively, one can develop bounds \wrt quantities such as the pseudospectrum
\begin{equation*}
	\Lambda_\varepsilon (A \, P^{-1})
	=
	\setDef[auto]{%
		\lambda \in \C
	}{%
		\begin{aligned}
			&
			\text{there exist } \aq{r} \in \antiDualSpace{X} \setminus \set{0} \text{ and } E \in \cL(\antiDualSpace{X})
			\\[-1.5mm]
			&
			\text{ with } \EndoNorm{E}{M^{-1}} \le \varepsilon \text{ such that } (A \, P^{-1} + E) \, \aq{r} = \lambda \, \aq{r}
		\end{aligned}
	}
	,
\end{equation*}
which encodes stability properties of the operator $A \, P^{-1}$ related to its non-normality and can often deliver tighter bounds on residual convergence behavior; see \cite{TrefethenEmbree:2020:1}.

\subsection{Convergence Analysis Based on the Schur Decomposition}
\label{subsection:convergence-analysis-general-case:Schur-decomposition}

What we see from the standard spectral decomposition analysis of \gmres in the previous subsection is that the bounds we generally obtain encode the non-normality into the conditioning of the eigenvector basis (\ie, its closeness to linear dependence or distance from orthonormality).
As we demonstrated in the previous subsection, this has been one way to generalize the polynomial analysis used in the normal case to the non-normal, diagonalizable case.
However, there are alternative approaches.

Using the Schur decomposition $A \, P^{-1} \aq{F} = \aq{F} \, T$ we get a different generalization of the normal case to non-normal, with no assumption of diagonalizability.
We note that for a real matrix, we can choose to work with the real Schur factorization, which is obtained via orthogonal quasi-triangularization of a matrix such that $T$ is real and has $2\times 2$ diagonal blocks associated to each complex conjugate eigenpair; see, \eg, \cite[Section~2.3]{HornJohnson:1990:1}.
Throughout this subsection we use the complex Schur decomposition, so that $T$ is upper triangular with the eigenvalues of $A \, P^{-1}$ on its diagonal.
In the real case this requires passing to the complexification of~$\antiDualSpace{X}$, as discussed at the beginning of \cref{section:convergence-analysis}.
The real Schur form would keep all factors real at the price of $2 \times 2$ diagonal blocks for complex conjugate eigenpairs, so that $T$ is only quasi-triangular and the eigenvalues are no longer read off its diagonal; we do not pursue this.

In the diagonalizable case, the first $k$~columns of $\aq{F}$ can be chosen to successively span the same $A \, P^{-1}$-invariant subspace of~$\antiDualSpace{X}$ as the first $k$~columns of~$\aq{U}$.
What differs here from \cref{subsection:convergence-analysis-general-case:eigen-decomposition} is that $\aq{F} \in \cL(\C^n,\antiDualSpace{X})$ has $M^{-1}$-orthonormal columns, and $T$ (instead of being the diagonal matrix of eigenvalues) is an upper triangular matrix whose diagonal entries are the eigenvalues of $A \, P^{-1}$.
The nondiagonal part of $T$ contains the information about the non-normality, again encoding in a different way than in the previous subsection the closeness to linear dependence of the eigenvectors.

Because this is an $M^{-1}$-orthogonal triangular decomposition, analysis of the \gmres residual norm reduces to a polynomial analysis of a linear system involving the upper-triangular matrix with the eigenvalues on the diagonal and encoding non-normality in the off-diagonal.
Using the Schur decomposition and carrying out an analysis similar to \eqref{eq:optimal-H:split-bound}, yields
\begin{align}
	\norm{\aq{r_k}}_{M^{-1}}
	&
	=
	\min_{\pi_k \in \Pi_k^0} \norm{\aq{F} \, \pi_k(T) \, \aqsup{F}{-1} \aq{r_0}}_{M^{-1}}
	\notag
	\\
	&
	=
	\min_{\pi_k \in \Pi_k^0} \norm{\pi_k(T) \, \aqsup{F}{-1} \aq{r_0}}_{\idmatrix}
	\notag
	\\
	&
	\le
	\min_{\pi_k \in \Pi_k^0}
	\HomoNorm{\pi_k(T)}{\idmatrix}{H}
	\,
	\norm{\aqsup{F}{-1} \aq{r_0}}_H
	,
	\label{eq:schur-decomposition-bound}
\end{align}
where again $H$ is an arbitrary HPD matrix defining an inner product on $\C^n$.

Next, we revisit an example which shows how polynomial analysis of the Schur decomposition can be used to obtain a residual bound that encodes the effects of non-normality on convergence.

\begin{example}
	\label{example:simoncini}
	We consider the model problem introduced in \cite{SacchiSimoncini:2019:1} in the space $X = \R^n$ with inner product $M = \idmatrix$.
	Let $\aq{F} = \begin{bsmallmatrix} \aq{f_1} & \aq{f_2} & \cdots & \aq{f_n} \end{bsmallmatrix} \in \R^{n\times n}$ be a matrix with $M^{-1}$-orthonormal columns, in this case $\aqsup{F}{\transp} \idmatrix \, \aq{F} = \idmatrix$, and
	\begin{equation*}
		\aq{\widehat{F}}
		=
		\aq{F}
		\begin{bmatrix}
			\begin{psmallmatrix}
				1
				&
				1
				\\
				&
				\varepsilon
			\end{psmallmatrix}
			&
			\\[3ex]
			&
			\idmatrix_{n-2}
		\end{bmatrix}
		=
		\begin{bmatrix}
			\aq{f_1}
			&
			\aq{f_1} + \varepsilon \, \aq{f_2}
			&
			\aq{f_3}
			&
			\cdots
			&
			\aq{f_n}
		\end{bmatrix}
		.
	\end{equation*}
	In this context, conditioning of $\aq{\widehat{F}}$ is \wrt the two standard inner products in $X = \R^n$ and $\antiDualSpace{X} = \R^n$.
	The ill-conditioning of the $\aq{\widehat{F}}$ is localized completely in the first two columns, with the value $\varepsilon>0$ controlling the closeness to linear dependence.
	Let $\Lambda = \diag(\lambda_1, \lambda_2, \ldots, \lambda_n)$.
	We can define through its spectral decomposition the matrix $A \, P^{-1} = \aq{\widehat{F}} \Lambda \, \aqsup{\widehat{F}}{-1}$ and observe that the construction allows us to trivially express its Schur decomposition as
	\begin{equation*}
		A \, P^{-1}
		=
		\aq{F}
		\begin{bmatrix}
			\begin{psmallmatrix}
				1
				&
				1
				\\
				&
				\varepsilon
			\end{psmallmatrix}
			&
			\\[3ex]
			&
			\idmatrix_{n-2}
		\end{bmatrix}
		\Lambda
		\begin{bmatrix}
			\begin{psmallmatrix}
				1
				&
				1
				\\
				&
				\varepsilon
			\end{psmallmatrix}
			&
			\\[3ex]
			&
			\idmatrix_{n-2}
		\end{bmatrix}^{-1}
		\aqsup{F}{\transp}
		,
	\end{equation*}
	where we observe that
	\begin{equation*}
			T
			=
			\begin{bmatrix}
				\begin{psmallmatrix}
					1
					&
					1
					\\
					&
					\varepsilon
				\end{psmallmatrix}
				&
				\\[3ex]
				&
				\idmatrix_{n-2}
			\end{bmatrix}
			\Lambda
			\begin{bmatrix}
				\begin{psmallmatrix}
					1
					&
					1
					\\
					&
					\varepsilon
				\end{psmallmatrix}
				&
				\\[3ex]
				&
				\idmatrix_{n-2}
			\end{bmatrix}^{-1}
			=
			\begin{bmatrix}
				\lambda_1
				&
				\frac{\lambda_2 - \lambda_1}{\varepsilon}
				\\
				&
				\lambda_2
				\\
				&
				&
				\hspace{-1em}
				\Lambda_{3:n,3:n}
			\end{bmatrix}
	\end{equation*}
	is upper triangular and contains the eigenvalues of $A \, P^{-1}$ on the diagonal.
	Indeed, we see that in the Schur decomposition of $A \, P^{-1}$, the one strictly upper triangular entry completely encodes the conditioning of $\aq{\widehat{F}}$, \ie, the closeness to linear dependence of its columns.
	The authors in \cite{SacchiSimoncini:2019:1} use this encoding of the non-normality to demonstrate its effect on \gmres convergence for this problem.
\end{example}

In \cref{example:simoncini} from \cite{SacchiSimoncini:2019:1}, it is observed that for any polynomial $\pi(z)$
\begin{equation*}
	\pi(T)
	=
	\begin{bmatrix}
		\pi(\lambda_1)
		&
		\frac{\pi(\lambda_2) - \pi(\lambda_1)}{\varepsilon}
		\\[2ex]
		&
		\pi(\lambda_2)
		\\[2ex]
		&
		&
		\hspace{-1.5em}
		\pi(\Lambda_{3:n,3:n})
	\end{bmatrix}
	.
\end{equation*}
Let $T_1 = \begin{bsmallmatrix} \lambda_1 & \frac{\lambda_2-\lambda_1}{\varepsilon} \\ & \lambda_2 \end{bsmallmatrix}$.
Since for any polynomial $\pi(z)$
\begin{equation*}
	\EndoNorm{\pi(T_1)}{\idmatrix}
	\le
	\max
	\set[big]{%
		\abs{\pi(\lambda_1)}
		,
		\abs{\pi(\lambda_2)}
	}
	+
	\frac{\abs{\pi(\lambda_2) - \pi(\lambda_1)}}{\varepsilon}
	,
\end{equation*}
and since $T$ is block diagonal with blocks $T_1$ and $\Lambda_{3:n,3:n}$, so that $\EndoNorm{\pi(T)}{\idmatrix}$ is the larger of $\EndoNorm{\pi(T_1)}{\idmatrix}$ and $\max_{i \ge 3} \abs{\pi(\lambda_i)}$, we have the bound
\begin{align*}
	\norm{\aq{r_k}}_{M^{-1}}
	\le
	\min_{\pi \in \Pi_k^0}
	\paren[auto](){\max_i \abs{\pi(\lambda_i)} + \frac{\abs{\pi(\lambda_2) - \pi(\lambda_1)}}{\varepsilon}}
	\norm{\aqsup{F}{\transp} \aq{r_0}}_{\idmatrix}
	.
\end{align*}
Thus, due to the localized non-normality, the authors developed a bound which balances minimizing the absolute value of the polynomial at the eigenvalues with the quantity $\varepsilon^{-1} \abs{\pi(\lambda_2) - \pi(\lambda_1)}$.
Clean upper bounds based only on the eigenvalues are obtained by further constraining the residual polynomial minimization problem via assigning this quotient to have a specific value.
A few cases are discussed but bounds are developed for the case $\pi(\lambda_2) = \varepsilon^{-1} \paren[big](){\pi(\lambda_2) - \pi(\lambda_1)}$.

Though the authors in \cite{SacchiSimoncini:2019:1} do not explicitly identify this work as a Schur decomposition-based analysis, one can interpret it that way.
One can then ask if there are ways to extend or generalize this type of analysis.
Indeed, in an analysis of \gmres applied to discrete ill-posed problems, the authors of \cite{EldenSimoncini:2012:1} begin their analysis by expressing the coefficient matrix in terms of its Schur decomposition and then blocking the decomposed matrix to separate the well- and ill-posed parts of the discrete problem.
Their approach differs from that of Sacchi and Simoncini because their goals relate to characterizing \gmres's behavior when applied to certain types of ill-posed problems.

\subsection{Convergence Analysis Based on the Field of Values}
\label{subsection:convergence-analysis:field-of-values}

In the case of non-normality of $A \, P^{-1}$, one sees that looking at eigenvalues alone may not suffice to fully describe the behavior of \gmres.
Thus many authors have suggested considering supersets of eigenvalues to obtain more descriptive characterizations of convergence.
One such superset is the field of values, defined for a linear endomorphism, in our case for $A \, P^{-1} \in \cL(\antiDualSpace{X})$.
Recall that the field of values (also called the \emph{numerical range}) for $A \, P^{-1}$ \wrt the $M^{-1}$-inner product is defined as the set
\begin{align}
	\numericalrange{M^{-1}}{A \, P^{-1}}
	&
	\coloneqq
	\setDef[auto]{\inner[normal]{\aq{z}}{A \, P^{-1} \aq{z}}_{M^{-1}}}{\aq{z}\in \antiDualSpace{X}, \; \norm{\aq{z}}_{M^{-1}} = 1}
	\notag
	\\
	&
	=
	\setDef[bigg]{%
		\frac{\inner[normal]{\aq{z}}{A \, P^{-1} \aq{z}}_{M^{-1}}}{\norm{\aq{z}}_{M^{-1}}^2}
	}{%
		\aq{z}\in \antiDualSpace{X} \setminus \set{0}
	}
	.
	\label{eq:FoV-dual-ambient-IP}
\end{align}
The definition of this set does not directly involve eigenvalues of $A \, P^{-1}$, though the set certainly does contain any eigenvalues, if they exist and are in the field over which the operator is being considered.
For this reason, the numerical range is generally considered on a complex vector space.
It is thus always a convex superset of the eigenvalues.
We do so throughout this section, and we mean it literally: the analysis below requires complex scalars even when the data are real.
Formed over $\R^n$ instead, the set would be a subset of~$\R$ and would contain none of the eigenvalues lying off the real axis, so the bounds that follow would no longer say what they are meant to say.
This is one of the places announced in \cref{section:introduction} where the real case asks for more than dropping complex conjugates.

One thing to note is that $\numericalrange{M^{-1}}{A \, P^{-1}}$ is often related to the self-adjoint part of $A \, P^{-1}$ \wrt the $M^{-1}$-inner product, \ie $\selfadjointpart(A \, P^{-1}) \coloneqq \frac{1}{2} \paren[big](){ A \, P^{-1} + \adjointmap{(A \, P^{-1})}}$.
One observes that for any element in $\numericalrange{M^{-1}}{A \, P^{-1}}$, we can formulate an expression for the real part of the numerator as
\begin{align*}
	\Re \inner[normal]{\aq{z}}{A \, P^{-1} \aq{z}}_{M^{-1}}
	&
	=
	\frac{1}{2} \paren[big](){%
		\inner{\aq{z}}{A \, P^{-1} \aq{z}}_{M^{-1}}
		+
		\complexconjugate{\inner{\aq{z}}{A \, P^{-1} \aq{z}}_{M^{-1}}}
	}
	\\
	&
	=
	\frac{1}{2}\paren[auto](){%
		\inner{\aq{z}}{A \, P^{-1} \aq{z}}_{M^{-1}}
		+
		\inner{A \, P^{-1}\aq{z}}{\aq{z}}_{M^{-1}}
	}
	\\
	&
	=
	\frac{1}{2}\paren[auto](){%
		\inner{\aq{z}}{A \, P^{-1} \aq{z}}_{M^{-1}}
		+
		\inner{\aq{z}}{\adjointmap{(A \, P^{-1})} \aq{z}}_{M^{-1}}
	}
	\\
	&
	=
	\inner[normal]{\aq{z}}{\selfadjointpart(A \, P^{-1}) \, \aq{z}}_{M^{-1}}
	.
\end{align*}
Recall that self-adjoint operators in finite-dimensional real or complex inner product spaces are always diagonalizable with real eigenvalues and a complete set of eigenvectors exists that is orthonormal \wrt the $M^{-1}$-inner product defining the self-adjointness.
From this, one concludes that the real part of $\numericalrange{M^{-1}}{A \, P^{-1}}$ is bounded thusly,
\begin{equation}
	\mu
	\coloneqq
	\lambdamin \paren[big](){\selfadjointpart(A \, P^{-1})}
	\le
	\Re \paren[auto]()
	{
		\frac{%
			\inner[normal]{\aq{z}}{A \, P^{-1} \aq{z}}_{M^{-1}}
		}
		{
			\norm{\aq{z}}_{M^{-1}}^2
		}
	}
	\le
	\lambdamax\paren[big](){\selfadjointpart(A \, P^{-1})}
	,
	\label{eq:FoV-real-bound}
\end{equation}
for any $\aq{z} \in \antiDualSpace{X} \setminus \set{0}$.
We note that these bounds on the real part of the numerical range are sharp according to the variational formulation of the eigenvalues of $\selfadjointpart(A \, P^{-1})$.
These eigenvalues are not, in general, the real parts of the eigenvalues of $A \, P^{-1}$; the two coincide only when $A \, P^{-1}$ is normal \wrt the $M^{-1}$-inner product.
What does hold in general is that every eigenvalue of $A \, P^{-1}$ lies in $\numericalrange{M^{-1}}{A \, P^{-1}}$, so that \eqref{eq:FoV-real-bound} bounds the real part of every eigenvalue of $A \, P^{-1}$ from below by~$\mu$.
In particular, $\mu > 0$ places the entire spectrum of $A \, P^{-1}$ in the open right half-plane, which is the standing assumption in Elman's analysis below.

Elman proposed a residual norm bound involving the field of values in his PhD thesis \cite[Theorem~5.4]{Elman:1983:1}.
We restate this theorem in our setting, specifically over the field of complex numbers, and sketch the proof, noting that the composition $\adjointmap{(A \, P^{-1})} A \, P^{-1}$ is a self-adjoint operator \wrt the $M^{-1}$-inner product and thus it is diagonalizable with real eigenvalues.
\begin{theorem}[Elman]
	\label{theorem:Elman}
	Suppose that $\mu > 0$.
	Then the $k$-th residual of canonical \gmres (\cref{algorithm:gmres}) satisfies
	\begin{equation}
		\norm{\aq{r_k}}_{M^{-1}}^2
		\le
		\paren[auto](){%
			1 -
			\frac{\mu^2}{\lambdamax\paren[big](){\adjointmap{(A \, P^{-1})} A \, P^{-1}}}
		}^k
		\norm{\aq{r_0}}_{M^{-1}}^2
		.
		\label{eq:Elman-FoV-bound}
	\end{equation}
\end{theorem}
\begin{proof}
	Following from \eqref{eq:estimate_norm_kth_residual_normal_case}, we have that the $k$-th residual satisfies
	\begin{equation*}
		\norm{\aq{r_k}}_{M^{-1}}
		\le
		\min_{\pi_k \in \Pi_k^0} \EndoNorm{\pi_k(A \, P^{-1})}{M^{-1}} \, \norm{\aq{r_0}}_{M^{-1}}
		.
	\end{equation*}
	As this is a minimization over $\Pi_k^0$, we can bound from above by choosing a specific polynomial.
	The choice for the proof of \cite[Theorem~5.4]{Elman:1983:1} is $\pi_k = \pi_1^k$, the $k$-th power of the linear polynomial $\pi_1(z) = 1 + \alpha \, z$; this yields
	\begin{equation*}
		\norm{\aq{r_k}}_{M^{-1}}
		\le
		\EndoNorm{\pi_1(A \, P^{-1})^k}{M^{-1}} \, \norm{\aq{r_0}}_{M^{-1}}
		\le
		\EndoNorm{\pi_1(A \, P^{-1})}{M^{-1}}^k \, \norm{\aq{r_0}}_{M^{-1}}
		.
	\end{equation*}
	Choosing $\alpha$ to be real, it follows from the operator norm definition that
	\begin{align}
		\MoveEqLeft
		\EndoNorm{\pi_1(A \, P^{-1})}{M^{-1}}^2
		\notag
		\\
		&
		=
		\max_{\aq{r} \in \antiDualSpace{X} \setminus \set{0}}
		\frac{%
			\inner[big]{\paren(){\idmatrix + \alpha \, A \, P^{-1}} \, \aq{r}}
			{\paren(){\idmatrix + \alpha \, A \, P^{-1}} \, \aq{r}}_{M^{-1}}
		}
		{
			\norm{\aq{r}}_{M^{-1}}^2
		}
		\notag
		\\
		&
		=
		\max_{\aq{r} \in \antiDualSpace{X} \setminus \set{0}}
		\paren[Big][]{%
			1
			+
			2 \,\alpha
			\,
			\frac{%
				\inner[normal]{\aq{r}}{\selfadjointpart(A \, P^{-1}) \, \aq{r}}_{M^{-1}}
			}
			{
				\norm{\aq{r}}_{M^{-1}}^2
			}
			+
			\alpha^2
			\,
			\frac{%
				\norm{A \, P^{-1}\aq{r}}_{M^{-1}}^2
			}
			{
				\norm{\aq{r}}_{M^{-1}}^2
			}
		}
		.
		\label{eq:Pi1-operator-norm}
	\end{align}
	The variational characterization of the maximum eigenvalue, together with the defining property of the adjoint, yields
	\begin{align}
		\lambdamax \paren[big](){\adjointmap{(A \, P^{-1})} A \, P^{-1}}
		&
		=
		\max_{\aq{r} \in \antiDualSpace{X} \setminus \set{0}}
		\frac{%
			\inner[big]{\aq{r}}{\adjointmap{(A \, P^{-1})} A \, P^{-1}\aq{r}}_{M^{-1}}
		}
		{
			\norm{\aq{r}}_{M^{-1}}^2
		}
		\notag
		\\
		&
		=
		\max_{\aq{r}\in \antiDualSpace{X} \setminus \set{0}}
		\frac{%
			\norm{A \, P^{-1}\aq{r}}_{M^{-1}}^2
		}
		{
			\norm{\aq{r}}_{M^{-1}}^2
		}
		.
		\label{eq:max-eigenvalue-NE-identity}
	\end{align}
	We note that \eqref{eq:max-eigenvalue-NE-identity} confirms that the maximal eigenvalue (and indeed, all eigenvalues) of $\adjointmap{(A \, P^{-1})} A \, P^{-1}$ is real and positive.

	If we consider the case when $\alpha < 0$ and bound \eqref{eq:Pi1-operator-norm} from above by taking the maximum individually for each term, then using \eqref{eq:max-eigenvalue-NE-identity} and \eqref{eq:FoV-real-bound} imply that
	\begin{equation*}
		\EndoNorm{\pi_1(A \, P^{-1})}{M^{-1}}^2
		\le
		1
		+
		2 \, \mu \, \alpha
		+
		\alpha^2 \lambdamax\paren[big](){\adjointmap{(A \, P^{-1})} A \, P^{-1}}
		.
	\end{equation*}
	This upper bound is minimized by $\alpha = -\mu/\lambdamax \paren[big](){\adjointmap{(A \, P^{-1})} A \, P^{-1}} < 0$.
	The result follows from observing that inserting this minimum upper bound for $\alpha$ into the objective in \eqref{eq:Pi1-operator-norm} implies that
	\begin{equation*}
		\EndoNorm{\pi_1(A \, P^{-1})}{M^{-1}}^2
		\le
		1
		-
		\frac{%
			\mu^2
		}
		{
			\lambdamax\paren[big](){\adjointmap{(A \, P^{-1})} A \, P^{-1}}
		}
		,
	\end{equation*}
	and this yields the result of Elman.
\end{proof}
Notice that Elman's assumption $\mu > 0$ implies that all eigenvalues of $A \, P^{-1}$ have positive real part, since each such eigenvalue lies in $\numericalrange{M^{-1}}{A \, P^{-1}}$ and \eqref{eq:FoV-real-bound} then bounds its real part below by~$\mu$.
We wish to point out that the assumption $\mu > 0$ has different meaning depending on the choice of~$M$, as it is an assumption of the $M$-dependent self-adjoint part of $A \, P^{-1}$.
By contrast, the eigenvalues of $A \, P^{-1}$ do not depend on~$M$.

The field of values has subsequently been used in a number of papers to characterize convergence, \eg, \cite{Eiermann:1993:1,Starke:1997:1}, as it is useful due to it encoding the effects of non-normality of $A \, P^{-1}$ in the structure of the set itself.
Thus, the analysis of \gmres convergence using the field of values does not involve the eigenvectors or their condition.

In \cite{Starke:1997:1}, the author considers a \gmres iteration for the case $P=M$.
In the proof of Theorem~3.2, the desired \gmres upper bound is obtained by observing that the \gmres residual~$\aq{r_k}$ is bounded above in the $M^{-1}$-norm by the residual of any other Krylov method which builds the same Krylov subspace.
Indeed, one can show that Starke compares $\norm[auto]{\aq{r_k}}_{M^{-1}}$ to the residual from the MR-method (see, \eg, \cite[Section~5.3.2]{Saad:2003:1}).
In each step, this method minimizes the $M^{-1}$-norm of the residual along the direction $P^{-1} \aq{r}$, where $\aq{r}$ denotes the current residual.

We note in passing that the results of \cite[Theorem~3.2]{Starke:1997:1} can be generalized to canonical \gmres, \ie, $P$ not necessarily equal to~$M$.
We provide a statement of the result and a proof below.
\begin{theorem}[Starke]
	\label{theorem:starke}
	Suppose that $A, P \in \cL(X,\antiDualSpace{X})$ are invertible, and $M \in \cL(X,\antiDualSpace{X})$ is HPD.
	Then the $k$-th residual of canonical \gmres (\cref{algorithm:gmres}) satisfies
	\begin{align}
		\norm{\aq{r_k}}_{M^{-1}}^2
		&
		\le
		\paren[Bigg][]{%
			1
			-
			\inf_{\substack{\aq{r} \in \antiDualSpace{X} \setminus \set{0} \\ \aq{s} = A \, P^{-1} \aq{r}}}
			\frac{\inner{\aq{r}}{A \, P^{-1} \aq{r}}_{M^{-1}}}{\norm{\aq{r}}_{M^{-1}}^2}
			\cdot
			\frac{\inner{\aq{s}}{P A^{-1} \aq{s}}_{M^{-1}}}{\norm{\aq{s}}_{M^{-1}}^2}
		}^k
		\norm{\aq{r_0}}_{M^{-1}}^2
		\notag
		\\
		&
		\le
		\paren[Bigg][]{%
			1
			-
			\inf_{\mrep{\aq{r} \in \antiDualSpace{X} \setminus \set{0}}{}}
			\frac{\abs[big]{\inner{\aq{r}}{A \, P^{-1} \aq{r}}_{M^{-1}}}}{\norm{\aq{r}}_{M^{-1}}^2}
			\cdot
			\inf_{\mrep{\aq{s} \in \antiDualSpace{X} \setminus \set{0}}{}}
			\frac{\abs[big]{\inner{\aq{s}}{P A^{-1} \aq{s}}_{M^{-1}}}}{\norm{\aq{s}}_{M^{-1}}^2}
		}^k
		\norm{\aq{r_0}}_{M^{-1}}^2
		.
		\label{eq:Starke-bound}
	\end{align}
\end{theorem}
The product of the two Rayleigh quotients in the first inequality of \eqref{eq:Starke-bound} is real and lies in $\interval[][]{0}{1}$; see the proof below.
Notice that the first infimum in the final inequality of \eqref{eq:Starke-bound} equals the distance from the origin of the field of values $\numericalrange{M^{-1}}{A \, P^{-1}}$ of $A \, P^{-1} \in \cL(\antiDualSpace{X})$ \wrt the $M^{-1}$-inner product, while the second infimum equals the distance from the origin of the field of values $\numericalrange{M^{-1}}{P \, A^{-1}}$ of its inverse $P \, A^{-1} \in \cL(\antiDualSpace{X})$ \wrt the $M^{-1}$-inner product.
\begin{proof}
	Consider the sequence of dual Krylov subspaces $\krylov{k}{A \, P^{-1}}{\aq{r_0}}$, over which the $k$-th \gmres residual~$\aq{r_k}$ is defined as the element minimizing $\norm{\,\cdot\,}_{M^{-1}}$.
	For comparison, consider the sequence of residual vectors $\aqsup{r_k}{\mr}$ coming from the MR-method.
	These residuals are defined by the recursion $\aqsup{r_{k+1}}{\mr} = \aqsup{r_k}{\mr} - \alpha_k A \, P^{-1} \aqsup{r_k}{\mr}$, where
	\begin{equation*}
		\alpha_k
		=
		\frac{%
			\inner[normal]{A \, P^{-1} \aqsup{r_k}{\mr}}{\aqsup{r_k}{\mr}}_{M^{-1}}
		}
		{%
			\norm{A \, P^{-1} \aqsup{r_k}{\mr}}_{M^{-1}}^2
		}
		.
	\end{equation*}
	Straightforward algebraic manipulations show
	\begin{equation*}
		\norm{\aqsup{r_{k+1}}{\mr}}_{M^{-1}}^2
		=
		\norm{\aqsup{r_k}{\mr}}_{M^{-1}}^2
		-
		\frac{%
			\abs[big]{\inner[normal]{\aqsup{r_k}{\mr}}{A \, P^{-1} \aqsup{r_k}{\mr}}_{M^{-1}}}^2
		}
		{%
			\norm{A \, P^{-1} \aqsup{r_k}{\mr}}_{M^{-1}}^2
		}
		.
	\end{equation*}
	Introducing the auxiliary quantity $\aqsup{s_k}{\mr} \coloneqq A \, P^{-1} \aqsup{r_k}{\mr}$, we can rewrite this as
	\begin{equation*}
		\norm{\aqsup{r_{k+1}}{\mr}}_{M^{-1}}^2
		=
		\paren[auto][]{%
			1
			-
			\frac{\inner{\aqsup{r_k}{\mr}}{A \, P^{-1} \aqsup{r_k}{\mr}}_{M^{-1}}}{\norm{\aqsup{r_k}{\mr}}_{M^{-1}}^2}
			\cdot
			\frac{\inner{\aqsup{s_k}{\mr}}{P A^{-1} \aqsup{s_k}{\mr}}_{M^{-1}}}{\norm{\aqsup{s_k}{\mr}}_{M^{-1}}^2}
		}
		\norm{\aqsup{r_k}{\mr}}_{M^{-1}}^2
		,
	\end{equation*}
	where the term in square brackets is always real and in the interval $\interval[][]{0}{1}$.
	Indeed, since $\aqsup{s_k}{\mr} = A \, P^{-1} \aqsup{r_k}{\mr}$, the numerator of the second factor satisfies
	\begin{equation*}
		\inner{\aqsup{s_k}{\mr}}{P A^{-1} \aqsup{s_k}{\mr}}_{M^{-1}}
		=
		\inner{A \, P^{-1} \aqsup{r_k}{\mr}}{\aqsup{r_k}{\mr}}_{M^{-1}}
		=
		\complexconjugate{\inner{\aqsup{r_k}{\mr}}{A \, P^{-1} \aqsup{r_k}{\mr}}_{M^{-1}}}
		,
	\end{equation*}
	so that the product of the two factors reduces to
	\begin{equation*}
		\frac{\abs[big]{\inner{\aqsup{r_k}{\mr}}{A \, P^{-1} \aqsup{r_k}{\mr}}_{M^{-1}}}^2}{\norm{\aqsup{r_k}{\mr}}_{M^{-1}}^2 \, \norm{A \, P^{-1} \aqsup{r_k}{\mr}}_{M^{-1}}^2}
		,
	\end{equation*}
	which lies in $\interval[][]{0}{1}$ by the Cauchy--Schwarz inequality.
	Now by the norm-minimizing property of the \gmres residual~$\aq{r_k}$ and the fact that $\aq{r_0} = \aqsup{r_0}{\mr}$ holds, we obtain the result.
\end{proof}

\begin{remark}[Starke's bound and the total antieigenvalue]
	\label{remark:antieigenvalue}
	In the proof, the constraint $\aq{s} = A \, P^{-1} \aq{r}$ collapses the two factors in the first inequality of \eqref{eq:Starke-bound} into a single quotient.
	This inequality can therefore be written as
	\begin{equation}
		\label{eq:antieigenvalue-bound}
		\norm{\aq{r_k}}_{M^{-1}}^2
		\le
		\paren[Bigg][]{%
			1
			-
			\inf_{\aq{r} \in \antiDualSpace{X} \setminus \set{0}}
			\frac{%
				\abs[big]{\inner{\aq{r}}{A \, P^{-1} \aq{r}}_{M^{-1}}}^2
			}
			{
				\norm{\aq{r}}_{M^{-1}}^2 \, \norm{A \, P^{-1} \aq{r}}_{M^{-1}}^2
			}
		}^k
		\norm{\aq{r_0}}_{M^{-1}}^2
		.
	\end{equation}
	The quotient under the infimum is the squared cosine of the angle between $\aq{r}$ and $A \, P^{-1} \aq{r}$ in the $M^{-1}$-inner product.
	Following \cite{GustafsonRao:1997:1}, its infimum over all $\aq{r} \neq 0$ is called the squared first total antieigenvalue of $A \, P^{-1}$ \wrt the $M^{-1}$-inner product.
	The name is motivated as follows.
	Eigenvectors are not turned at all by $A \, P^{-1}$, while the vectors attaining the infimum are turned the most.
	Denoting by $\varphi$ the largest angle by which $A \, P^{-1}$ turns a vector, \eqref{eq:antieigenvalue-bound} reads $\norm{\aq{r_k}}_{M^{-1}} \le \sin(\varphi)^k \, \norm{\aq{r_0}}_{M^{-1}}$.
	Elman's bound \eqref{eq:Elman-FoV-bound} follows from \eqref{eq:antieigenvalue-bound}.
	Indeed, the estimates
	\begin{align*}
		\abs[big]{\inner{\aq{r}}{A \, P^{-1} \aq{r}}_{M^{-1}}}
		&
		\ge
		\mu \, \norm{\aq{r}}_{M^{-1}}^2
		,
		\\
		\norm{A \, P^{-1} \aq{r}}_{M^{-1}}^2
		&
		\le
		\lambdamax\paren[big](){\adjointmap{(A \, P^{-1})} A \, P^{-1}} \, \norm{\aq{r}}_{M^{-1}}^2
	\end{align*}
	hold, the first one by \eqref{eq:FoV-real-bound}, so that the quotient is bounded below by the quantity subtracted in \eqref{eq:Elman-FoV-bound}.
	When $A \, P^{-1}$ is self-adjoint \wrt the $M^{-1}$-inner product with positive eigenvalues, the Kantorovich inequality identifies the infimum as $4 \, \lambdamin \lambdamax / (\lambdamin + \lambdamax)^2$, where $\lambdamin$ and $\lambdamax$ denote the extreme eigenvalues of $A \, P^{-1}$.
	In this case, \eqref{eq:antieigenvalue-bound} becomes
	\begin{equation*}
		\norm{\aq{r_k}}_{M^{-1}}
		\le
		\paren[auto](){\frac{\lambdamax - \lambdamin}{\lambdamax + \lambdamin}}^k
		\norm{\aq{r_0}}_{M^{-1}}
		.
	\end{equation*}
	For the standard inner product, this reading of Starke's bound is due to \cite[Section~3]{LiesenTichy:2012:1}.
\end{remark}

Recently, the bounds of \cite[Theorem~5.4]{Elman:1983:1} (\cref{theorem:Elman} above) have been extended to describe convergence in cases not previously applicable.
One drawback of classical field of values analysis is that it requires that $\numericalrange{M^{-1}}{A \, P^{-1}}$ be contained in the right half-plane; \ie, $\mu > 0$.
If $\numericalrange{M^{-1}}{A \, P^{-1}}$ contains the origin, then the bound pessimistically predicts stagnation at every step.
This leads to the statement that \gmres is guaranteed not to stagnate if $\numericalrange{M^{-1}}{A \, P^{-1}}$ is contained in the right half-plane.
Recent work addresses this situation in two ways.
\cite{ChoiGreenbaum:2015:1} observe that the field of values of a root $(A \, P^{-1})^{1/d}$ excludes the origin for $d$ large enough, and combine this with Crouzeix's theorem.
\cite{Embree:2025:1} instead considers the field of values with respect to a different inner product, since although the spectrum of $A \, P^{-1}$ is independent of the choice of inner product, the field of values is not.
Thus, if there exists an inner product for~$\antiDualSpace{X}$ for which the field of values does not contain the origin, then \eqref{eq:Elman-FoV-bound} can be applied effectively with respect to that inner product at the cost of a scaling by a constant multiplicative factor.

In particular, \cite{Embree:2025:1} proves how one can generate such inner products constructively.
The author shows that appropriate inner products can be found by solving a Lyapunov equation involving $A \, P^{-1}$.
Namely, in order to conform to mapping properties and to obtain the correct results for our setting, we suppose that the data $C \in \cL(\antiDualSpace{X})$ is self-adjoint \wrt the $M^{-1}$-inner product, \ie,
\begin{equation*}
	C
	=
	\adjointmap{C}
	\coloneqq
	M \, C^\hermitian M^{-1}
	,
\end{equation*}
and thus $C$ has real eigenvalues.
We also assume that all eigenvalues of $C$ are positive, which is equivalent to
\begin{subequations}
	\label{eq:positive-eigenvalues-and-positive-definiteness}
	\begin{equation}
		\label{eq:positive-eigenvalues-and-positive-definiteness:dual}
		\aqsup{r}{\hermitian} M^{-1} C \, \aq{r}
		>
		0
		\quad
		\text{for all }
		\aq{r}
		\in
		\antiDualSpace{X} \setminus \set{0}
	\end{equation}
	and to
	\begin{equation}
		\label{eq:positive-eigenvalues-and-positive-definiteness:primal}
		\pqsup{x}{\hermitian} C \, M \, \pq{x}
		>
		0
		\quad
		\text{for all }
		\pq{x}
		\in
		X \setminus \set{0}
		.
	\end{equation}
\end{subequations}
We solve the Lyapunov equation
\begin{equation}
	\adjointmap{(A \, P^{-1})} G
	+
	G \, (A \, P^{-1})
	=
	C
	\label{eq:adj-lyapunov}
\end{equation}
for the endomorphism $G \in \cL(\antiDualSpace{X})$.
Notice that \eqref{eq:adj-lyapunov} is equivalent to
\begin{equation}
	\label{eq:Lyapunov-equation-standard-inner-product}
	\paren[big][]{M (A \, P^{-1})^\hermitian M^{-1}}
	\,
	G \, M
	+
	G \, M
	\,
	\paren[big][]{M^{-1} (A \, P^{-1}) \, M}
	=
	C \, M
	,
\end{equation}
where the right-hand side $C \, M \in \cL(X,\antiDualSpace{X})$ is Hermitian, the matrices in square brackets are Hermitians of each other, and the unknown is $G M \in \cL(X,\antiDualSpace{X})$.
We can thus invoke results for Lyapunov equations \wrt the standard inner product to infer that \eqref{eq:Lyapunov-equation-standard-inner-product}, and thus \eqref{eq:adj-lyapunov}, has a unique solution~$G$, provided that the eigenvalues of $A \, P^{-1}$ have strictly positive real parts, which we assume for the remainder of our discussion of \cite{Embree:2025:1}; see for instance \cite[Theorems~2.2.1 and 2.2.3]{HornJohnson:1991:1}.
From \eqref{eq:adj-lyapunov}, it follows immediately that $G$ is self-adjoint \wrt $M^{-1}$, \ie, $G = \adjointmap{G} \coloneqq M \, G^\hermitian M^{-1}$, and thus $G M$ is Hermitian.

We re-iterate that diagonalizability of $A \, P^{-1}$ is not assumed in this subsection.
\begin{lemma}
	\label{lemma:lyapunov-solution}
	Suppose that the eigenvalues of $A \, P^{-1}$ have strictly positive real parts.
	Then the unique solution of the Lyapunov equation \eqref{eq:adj-lyapunov} can be expressed as
	\begin{equation*}
		G
		=
		\int_{-\infty}^0
		\e^{
			\adjointmap{(A \, P^{-1})} t
		}
		\,
		C
		\,
		\e^{
			(A \, P^{-1}) \, t
		}
		\d t
		.
	\end{equation*}
\end{lemma}
\begin{proof}
	We prove by directly substituting,
	\begin{multline*}
		\adjointmap{(A \, P^{-1})} G
		+
		G \, (A \, P^{-1})
		=
		\adjointmap{(A \, P^{-1})}
		\int_{-\infty}^0
		\e^{\adjointmap{(A \, P^{-1})} t}
		C
		\,
		\e^{(A \, P^{-1}) \, t}
		\d t
		\\
		+
		\int_{-\infty}^0
		\e^{\adjointmap{(A \, P^{-1})} t}
		C
		\,
		\e^{
			(A \, P^{-1}) \, t
		}
		\d t
		\,
		(A \, P^{-1})
		=
		\int_{-\infty}^0
		\frac{\d}{\d t}
		\paren[Big](){%
			\e^{\adjointmap{(A \, P^{-1})} t}
			C
			\,
			\e^{(A \, P^{-1}) \, t}
		}
		\d t
		,
	\end{multline*}
	and the proof is completed by applying the Fundamental Theorem of Calculus and computing the limit $t\rightarrow-\infty$, with the convergence being assured because we assumed that the eigenvalues of $A \, P^{-1}$ are in the right half-plane.
\end{proof}

Additional properties of $G$ can be proven, given~$C$.
\begin{lemma}
	\label{lemma:positive-eigenvalues-of-G}
	Suppose that the eigenvalues of $A \, P^{-1}$ have strictly positive real parts.
	If the eigenvalues of $C$ are all positive, the same holds for the solution~$G$ of \eqref{eq:adj-lyapunov}.
\end{lemma}
\begin{proof}
	The proof follows from \cite[Theorem~2.2.1]{HornJohnson:1991:1}, which is formulated for Lyapunov equations \wrt the standard inner product.
	We apply it to \eqref{eq:Lyapunov-equation-standard-inner-product}, observing that the self-adjointness of~$C$ means that $C \, M$ is Hermitian.
	Moreover, $C \, M$ is positive definite due to \eqref{eq:positive-eigenvalues-and-positive-definiteness:primal}.
	Since the eigenvalues of $A \, P^{-1}$ are in the right half-plane, the theorem implies that the Hermitian matrix $G M$ is positive definite.
	Invoking \eqref{eq:positive-eigenvalues-and-positive-definiteness:primal} again for~$G$ in place of~$C$, we conclude that the eigenvalues of~$G$ are positive as well.
\end{proof}

Under the assumptions of \cref{lemma:positive-eigenvalues-of-G}, from which Embree proceeds, $M^{-1} G \in \cL(\antiDualSpace{X},X)$ can be shown to be Hermitian and positive definite, and it induces the inner product on~$\antiDualSpace{X}$ in which we generate the field of values.
Hermitianness follows from the string of equalities
\begin{equation*}
	\dual{\aq{r}}{M^{-1} G \, \aq{s}}
	=
	\inner{G \, \aq{s}}{\aq{r}}_{M^{-1}}
	=
	\inner{\aq{s}}{G \, \aq{r}}_{M^{-1}}
	=
	\dual{G \, \aq{r}}{M^{-1} \aq{s}}
	=
	\complexconjugate{\dual{\aq{s}}{M^{-1} G \, \aq{r}}}
\end{equation*}
for all $\aq{r}, \aq{s} \in \antiDualSpace{X}$; positive definiteness can be shown by taking $\aq{s} = \aq{r}$.
The generalization of Embree's results to this setting makes use of the Cholesky factorization (of a sesquilinear form \wrt the $M^{-1}$-inner product)
\begin{equation*}
	M^{-1} G
	=
	R^\hermitian M^{-1} \! R
	.
\end{equation*}
It is proven by manipulating the definition of operator norms that for any $B \in \cL(\antiDualSpace{X})$ that
\begin{equation*}
	\EndoNorm{R \, B \, R^{-1}}{M^{-1}}
	=
	\EndoNorm{B}{M^{-1} G}
	.
\end{equation*}
We insert the Cholesky factor~$R$ and its inverse as an identity product into the residual norm upper bound yielding,
\begin{align*}
	\norm{\aq{r_k}}_{M^{-1}}^2
	&
	=
	\min_{\pi_k \in \Pi_k^0}
	\norm{\pi_k(A \, P^{-1}) \, \aq{r_0}}_{M^{-1}}^2
	\\
	&
	=
	\min_{\pi_k \in \Pi_k^0}
	\norm{R^{-1} R \, \pi_k(A \, P^{-1}) \, R^{-1} R \, \aq{r_0}}_{M^{-1}}^2
	\\
	&
	\le
	\EndoNorm{R}{M^{-1}}^2
	\,
	\min_{\pi_k \in \Pi_k^0}
	\EndoNorm{R \, \pi_k(A \, P^{-1}) \, R^{-1}}{M^{-1}}^2
	\,
	\EndoNorm{R^{-1}}{M^{-1}}^2
	\,
	\norm{\aq{r_0}}_{M^{-1}}^2
	\\
	&
	=
	\EndoNorm{R}{M^{-1}}^2
	\,
	\EndoNorm{R^{-1}}{M^{-1}}^2
	\,
	\min_{\pi_k \in \Pi_k^0}
	\EndoNorm{\pi_k(A \, P^{-1})}{M^{-1}G}^2
	\,
	\norm{\aq{r_0}}_{M^{-1}}^2
	.
\end{align*}
We note that the norms of the Cholesky factors and its inverse can be rewritten, as in \cite{Embree:2025:1}, via
\begin{align*}
	\EndoNorm{R}{M^{-1}}^2
	&
	=
	\max_{\aq{r} \neq 0}
	\frac{%
		\norm{R \, \aq{r}}_{M^{-1}}^2
	}
	{
		\norm{\aq{r}}_{M^{-1}}^2
	}
	=
	\max_{\aq{r}\neq 0}
	\frac{%
		\aqsup{r}{\hermitian}
		R^\hermitian M^{-1} \! R
		\,
		\aq{r}
	}
	{
		\norm{\aq{r}}_{M^{-1}}^2
	}
	=
	\max_{\aq{r} \neq 0}
	\frac{%
		\aqsup{r}{\hermitian} M^{-1}
		G
		\,
		\aq{r}
	}
	{
		\norm{\aq{r}}_{M^{-1}}^2
	}
	\\
	&
	=
	\lambdamax(M^{-1} G;M^{-1})
	=
	\lambdamax(G)
	,
	\quad
	\text{and}
	\\
	\EndoNorm{R^{-1}}{M^{-1}}^2
	&
	=
	\max_{\aq{r} \neq 0}
	\frac{%
		\norm{R^{-1}\aq{r}}_{M^{-1}}^2
	}
	{
		\norm{\aq{r}}_{M^{-1}}^2
	}
	=
	\max_{\aq{s}\neq 0}
	\frac{%
		\norm{\aq{s}}_{M^{-1}}^2
	}
	{
		\norm{R \, \aq{s}}_{M^{-1}}^2
	}
	\\
	&
	=
	\frac{%
		1
	}
	{
		\lambdamin(M^{-1} G;M^{-1})
	}
	=
	\frac{%
		1
	}
	{
		\lambdamin(G)
	}
	.
\end{align*}

In \cite{Embree:2025:1}, it is proven that $\numericalrange{M^{-1} G}{A \, P^{-1}}$ is contained in the right half-plane, and in this setting, we have generalized Embree's derivation leading to the residual bound
\begin{equation}
	\label{eq:Embrees-bound}
	\norm{\aq{r_k}}_{M^{-1}}^2
	\le
	\kappa(G)
	\min_{\pi_k \in \Pi_k^0} \norm{\pi_k(A \, P^{-1})}_{M^{-1} G}^2  \, \norm{\aq{r_0}}_{M^{-1}}^2
	,
\end{equation}
where $\kappa(G)$ denotes the condition number (of an $M^{-1}$-self-adjoint endomorphism with positive eigenvalues) of$~G$, \ie,
\begin{equation*}
	\kappa(G)
	=
	\lambdamax(G) / \lambdamin(G)
	,
\end{equation*}
the ratio of the extreme eigenvalues of~$G$.
We observe that from the derivation, it is clear that this is equivalent to the $M^{-1}$-condition number of the sesquilinear form $M^{-1} G$ inducing the modified inner product, which is defined by the ratio of generalized eigenvalues; \ie,
\begin{equation*}
	\kappa(G)
	=
	\kappa_{M^{-1}}(M^{-1}G)
	\coloneqq
	\frac{%
		\lambdamax(M^{-1}G;M^{-1})
	}{%
		\lambdamin(M^{-1}G;M^{-1})
	}
	.
\end{equation*}
This follows from the particular form of $M^{-1}G$.

This result corresponds to \cite[eq.(6)]{Embree:2025:1}, and it is then amenable to further bounding using Elman's approach (\cref{theorem:Elman}) but for $\numericalrange{M^{-1} G}{A \, P^{-1}}$.
Concretely, since this field of values lies in the right half-plane, bounding the polynomial factor in \eqref{eq:Embrees-bound} as in \cref{theorem:Elman}, but now in the $M^{-1} G$-inner product, yields
\begin{equation}
	\label{eq:Embree-Elman-bound}
	\norm{\aq{r_k}}_{M^{-1}}^2
	\le
	\kappa(G)
	\paren[Big](){%
		1 -
		\frac{\mu_G^2}{\EndoNorm{A \, P^{-1}}{M^{-1} G}^2}
	}^k
	\norm{\aq{r_0}}_{M^{-1}}^2
	,
\end{equation}
where $\mu_G > 0$ denotes the minimal real part of the points in $\numericalrange{M^{-1} G}{A \, P^{-1}}$.
Compared with \eqref{eq:Elman-FoV-bound}, the improvement is the larger value~$\mu_G$ --- the modified field of values is pushed into the right half-plane even when $\numericalrange{M^{-1}}{A \, P^{-1}}$ is not --- at the cost of the multiplicative factor~$\kappa(G)$.

This idea is much further elaborated in \cite{Embree:2025:1} with further results and a comparison with, \eg, \cite{CrouzeixGreenbaum:2019:1}, which is beyond our scope.
We do highlight, however, two special cases discussed therein.
If $\numericalrange{M^{-1}}{A \, P^{-1}}$ lies in the open right half-plane, then $C = \adjointmap{(A \, P^{-1})} + A \, P^{-1}$ is admissible, since $\aqsup{r}{\hermitian} M^{-1} C \, \aq{r} = 2 \Re \inner{A \, P^{-1} \aq{r}}{\aq{r}}_{M^{-1}} > 0$.
By uniqueness, the solution of \eqref{eq:adj-lyapunov} is $G = \idmatrix$, so that $\kappa(G) = 1$ and \eqref{eq:Embrees-bound} reduces to the inequality in \eqref{eq:estimate_norm_kth_residual_normal_case}.
If $A \, P^{-1} = \aq{U} \, \Lambda \, \aqsup{U}{-1}$ is diagonalizable as in \cref{subsection:convergence-analysis-general-case:eigen-decomposition}, the choice $C = M \, \aqsup{U}{-\hermitian} (\Lambda^\hermitian + \Lambda) \, \aqsup{U}{-1}$ is admissible and yields $G = M \, \aqsup{U}{-\hermitian} \aqsup{U}{-1}$.
Then $\EndoNorm{\pi_k(A \, P^{-1})}{M^{-1} G} = \EndoNorm{\pi_k(\Lambda)}{\idmatrix}$ and $\kappa(G)^{1/2} = \HomoNorm{\aq{U}}{M^{-1}}{\idmatrix} \, \HomoNorm{\aqsup{U}{-1}}{\idmatrix}{M^{-1}}$, so that \eqref{eq:Embrees-bound} recovers \eqref{eq:optimal-H:split-bound:2} with $H = \idmatrix$.

In \cite{Blechta:2021:1}, it is demonstrated that the field of values can be used to extend some \gmres convergence results to the method being applied to a class of infinite-dimensional operator equations.
The author considers a linear operator equation posed over a (possibly complex), separable Hilbert space~$\antiDualSpace{X}$.
In our setting, we understand the work in \cite{Blechta:2021:1} to apply to composed operator and preconditioner $A \, P^{-1}\in\cL(\antiDualSpace{X})$ and consider the results for the Hilbert space~$\antiDualSpace{X}$.
The operator is assumed to have the form $A \, P^{-1} = S + C$ with $S$ being a bounded and boundedly invertible linear operator on~$\antiDualSpace{X}$, and $C$ being a compact operator on~$\antiDualSpace{X}$.
The author characterizes the uniform reduction factor $0\le M_S \le 1$ for \gmres applied to operator equations involving $S$ defined such that consecutive residuals of \gmres applied to such equations satisfy $\norm{\aq{r_0} - S \, \pq{x_k}}_{M^{-1}} \le M_S \, \norm{\aq{r_0} - S \, \pq{x_{k-1}}}_{M^{-1}}$ for any initial residual~$\aq{r_0}$.
This reduction factor is shown to depend on the magnitude of the smallest (in the infimum sense) element in the numerical range of~$S$.
This demonstrates that numerical range-based bounds offer an attractive approach to analyzing \gmres for certain infinite-dimensional operators, where an approach involving diagonalization is complicated or might fail.

\section{Monitoring Residual Subvector Norms}
\label{section:subgmres}

An important class of linear systems that \gmres can be applied to is that of saddle-point problems, such as the Oseen saddle-point system considered as an example in \cref{subsection:dimensional-consistency}.
For such problems, the solution and the residual each have several components, which we call subvectors.
Although the subvectors of the solution are often interpreted individually, the residual subvectors most often are not.
As the residual subvectors belong to different equations and have their own intrinsic meanings, the question arises whether it is possible to monitor the norms of the individual subvectors during the \gmres iteration.

For the purpose of exposition, we are solving a linear system of the form
\begin{equation}\label{eq:ABupf}
	A
	\begin{pmatrix}
		\pq{x_1}
		\\
		\pq{x_2}
	\end{pmatrix}
	\coloneqq
	\begin{bmatrix}
		A_{11} & A_{12}
		\\
		A_{21} & A_{22}
	\end{bmatrix}
	\begin{pmatrix}
		\pq{x_1}
		\\
		\pq{x_2}
	\end{pmatrix}
	=
	\begin{pmatrix}
		\aq{b_1}
		\\
		\aq{b_2}
	\end{pmatrix}
\end{equation}
by applying the canonical \gmres iteration.
The blocks of the matrix have the mapping properties $A_{11} \in \cL(X_1,\antiDualSpace{X_1})$, $A_{12} \in \cL(X_2,\antiDualSpace{X_1})$, $A_{21} \in \cL(X_1,\antiDualSpace{X_2})$ and $A_{22} \in \cL(X_2,\antiDualSpace{X_2})$.
After $k$~iterations, we have an approximation $(\pq{x_{1,k}},\pq{x_{2,k}})$ and residual
\begin{equation*}
	\aq{r_k}
	=
	\begin{pmatrix}
		\aq{r_{1,k}}
		\\
		\aq{r_{2,k}}
	\end{pmatrix}
	=
	\begin{pmatrix}
		\aq{b_1}
		\\
		\aq{b_2}
	\end{pmatrix}
	-
	\begin{bmatrix}
		A_{11} & A_{12}
		\\
		A_{21} & A_{22}
	\end{bmatrix}
	\begin{pmatrix}
		\pq{x_{1,k}}
		\\
		\pq{x_{2,k}}
	\end{pmatrix}
	.
\end{equation*}
As laid out in \cref{subsection:dimensional-consistency}, since the first and second residual subvectors have different physical significance, it is natural to choose $M = \blkdiag(M_1, M_2)$ block-diagonal.
The quantities we seek to monitor in addition to the full residual norm $\norm{\aq{r_k}}_{M^{-1}}$ are the individual norms of the residual subvectors, \ie, $\norm{\aq{r_{1,k}}}_{M_1^{-1}}$ and $\norm{\aq{r_{2,k}}}_{M_2^{-1}}$.
Throughout, a subvector carries the index $i \in \set{1, 2}$, while a specific iteration is indicated by $0$, $k$, or~$\ell$.
The iteration index is displayed where it aids the derivation and omitted where the current iteration is understood, as in the pseudo-code and the stopping criteria below; thus $\aq{r_{i,k}}$ and $\aq{r_i}$ both denote the $i$-th residual subvector, whereas $\aq{r_k}$ denotes the full residual, and $\eta_k$ or~$\eta$ its norm.

Subvector monitoring was shown to be possible for self-dual problems (on real vector spaces) solved with \minres in \cite[Section~2.3]{HerzogSoodhalter:2017:1}.
The condition the authors identified was that the norm on~$\antiDualSpace{X}$ being used for minimization had to be block-diagonal, \ie, $M = \diag(M_1,M_2)$.
Since for self-dual problems treated by \minres, the preconditioner~$P$ and the inner product~$M$ coincide, this block diagonality is connected to the notion of \enquote{natural} preconditioning; see, \eg, \cite{PestanaWathen:2015:1,Zulehner:2011:1} and references contained therein.

The transition to subvector monitoring in canonical \gmres (which we call \subgmres) is non-trivial.
Therefore, we build on the derivation of \subminres in \cite{HerzogSoodhalter:2017:1}, taking into account that we no longer have short recurrences, and that the preconditioner~$P$ can now be freely chosen, different from block-diagonal~$M$.

From the Arnoldi process, we obtain the Hessenberg matrix $H_{k+1,k} \in \C^{(k+1) \times k}$; see \eqref{eq:Arnoldi-relation}.
The QR factorization of this matrix, $H_{k+1,k} = Q_{k+1}^\hermitian R_{k+1,k}^{\vphantom{\hermitian}}$, can be progressively constructed via Givens rotations.
Here $Q_{k+1} \in \C^{(k+1) \times (k+1)}$ has orthonormal columns \wrt the standard inner product, and $R_{k+1,k} \in \C^{(k+1) \times k}$ is upper triangular.

To understand how we can derive expressions for subvector norms, we take advantage of the fact that the full residual can be written as $\aq{r_k} = g_{k+1} \, \aq{\widehat{m}_{k+1}}$, where $\aq{\widehat{m}_{k+1}}$ is the $(k+1)$-st column of $\aq{M_{k+1}} = \aqsup{V_{k+1}}{\vphantom{\hermitian}} \, Q_{k+1}^\hermitian$, and $g_{k+1}$ is the last entry of the right-hand side~$\vg$ in \cref{algorithm:gmres}, with $\abs{g_{k+1}} = \eta_k = \norm{\aq{r_k}}_{M^{-1}}$.
The matrix $Q_{k+1}$ is the product of elementary Givens rotations, which are applied to annihilate the lower sub-diagonal entries of $H_{k+1,k}$ to produce $R_{k+1,k}$.
 As we are considering the complex-valued case here, we remind the reader that this product of complex Givens rotations is as follows,
\begin{equation*}
	Q_{k+1}^\hermitian
	=
	G_k^{(k+1)} \, G_{k-1}^{(k+1)} \cdots G_1^{(k+1)}
	\quad
	\text{with}
	\quad
	G_i^{(k+1)}
	=
	\begin{bmatrix}
		\idmatrix_{i-1}
		&
		&
		\\
		&
		\begin{bmatrix}
			c_i
			&
			s_i
			\\
			-\complexconjugate{s_i}
			&
			\complexconjugate{c_i}
		\end{bmatrix}
		&
		\\
		&
		&
		\idmatrix_{k-i}
	\end{bmatrix}
	.
\end{equation*}
The Givens rotation matrix $G_i^{(k+1)} \in \C^{(k+1) \times (k+1)}$, and the sub-index~$i$ indicates which Givens rotation is embedded in the matrix, and where.
We remind the reader that we can construct Givens sines and cosines such that
\begin{equation*}
	\begin{bmatrix}
		c
		&
		s
		\\
		-\complexconjugate{s}
		&
		\complexconjugate{c}
	\end{bmatrix}
	\begin{pmatrix}
		\omega
		\\
		\zeta
	\end{pmatrix}
	=
	\begin{pmatrix}
		\paren[big](){\abs{\omega}^2 + \abs{\zeta}^2}^{1/2} \\
		0
	\end{pmatrix}
\end{equation*}
with
\begin{equation*}
	c
	=
	\frac{\complexconjugate{\omega}}{\paren[big](){\abs{\omega}^2 + \abs{\zeta}^2}^{1/2}}
	\quad
	\text{and}
	\quad
	s
	=
	\frac{\complexconjugate{\zeta}}{\paren[big](){\abs{\omega}^2 + \abs{\zeta}^2}^{1/2}}
	.
\end{equation*}
The progressive nature in which we build the product of Givens rotations means that $\aq{M_k}$ and $\aq{M_{k+1}}$ share the same first $k-1$~columns; \ie
\begin{align*}
	\aq{M_k}
	&
	=
	\begin{bmatrix}
		\aq{m_1}
		&
		\aq{m_2}
		&
		\ldots
		&
		\aq{m_{k-1}}
		&
		\aq{\widehat{m}_k}
	\end{bmatrix}
	\\
	\text{and}
	\quad
	\aq{M_{k+1}}
	&
	=
	\begin{bmatrix}
		\aq{m_1}
		&
		\aq{m_2}
		&
		\ldots
		&
		\aq{m_{k-1}}
		&
		\aq{m_k}
		&
		\aq{\widehat{m}_{k+1}}
	\end{bmatrix}
	.
\end{align*}
Thus it follows
\begin{equation}
	\label{eq:m-recurrence}
	\aq{\widehat{m}_{k+1}}
	=
	- s_k \, \aq{\widehat{m}_k}
	+
	c_k \, \aq{v_{k+1}}
	,
\end{equation}
just as in \cite[Page~A2649]{HerzogSoodhalter:2017:1}.

The derivation of \subgmres differs from \subminres in how we compute some of the intermediate quantities needed to calculate residual subvector norms.
This arises from the fact that the preconditioner~$P$ is not identical to the operator~$M$ inducing the inner product.
This affects how we compute the decomposition of the Arnoldi vector norm
\begin{equation*}
	1
	=
	\norm{\aq{v_{k+1}}}_{M^{-1}}^2
	=
	\norm{\aq{v_{1,k+1}}}_{M_1^{-1}}^2
	+
	\norm{\aq{v_{2,k+1}}}_{M_2^{-1}}^2
	\eqqcolon
	\psi_{1,k+1}
	+
	\psi_{2,k+1}
	.
\end{equation*}
In \cite{HerzogSoodhalter:2017:1}, these were available as duality pairings of existing quantities, due to $P = M$.
We show that absent this fact, the quantities are still available if we slightly re-arrange the steps of the Arnoldi iteration \cref{algorithm:Arnoldi-dual-Krylov-subspaces}; see \crefrange{step:subgmres:evaluate-psi:1}{step:subgmres:evaluate-psi:2} in \cref{algorithm:subgmres}.
\begin{lemma}\label{lemma:psi-comp}
	Consider $\aq{\widehat{v}_{k+1}} = A \, P^{-1} \aq{v_k} - \sum_{i=1}^k h_{i,k} \, \aq{v_i}$, the vector produced by the Arnoldi procedure prior to normalization.
	Then we can calculate
	\begin{align*}
		h_{k+1,k}
		&
		=
		\paren[big](){%
			\norm{\aq{\widehat{v}_{1,k+1}}}_{M_1^{-1}}^2
			+
			\norm{\aq{\widehat{v}_{2,k+1}}}_{M_2^{-1}}^2
		}^{1/2}
		\\
		\psi_{1,k+1}
		&
		=
		\frac{\norm{\aq{\widehat{v}_{1,k+1}}}_{M_1^{-1}}^2}{h_{k+1,k}^2}
		\quad
		\text{and}
		\quad
		\psi_{2,k+1}
		=
		\frac{\norm{\aq{\widehat{v}_{2,k+1}}}_{M_2^{-1}}^2}{h_{k+1,k}^2}
		.
	\end{align*}
\end{lemma}
\begin{proof}
	We know that $\aq{\widehat{v}_{k+1}} = h_{k+1,k}\aq{v_{k+1}}$, which means that
	\begin{equation*}
		h_{k+1,k}
		=
		\paren[big](){%
			\norm{\aq{\widehat{v}_{1,k+1}}}_{M_1^{-1}}^2
			+
			\norm{\aq{\widehat{v}_{2,k+1}}}_{M_2^{-1}}^2
		}^{1/2}
		,
	\end{equation*}
	due to the block-diagonal structure of $M^{-1}$.
	It also follows that
	\begin{align*}
		\norm{\aq{\widehat{v}_{k+1}}}_{M^{-1}}^2
		&
		=
		\norm{\aq{\widehat{v}_{1,k+1}}}_{M_1^{-1}}^2
		+
		\norm{\aq{\widehat{v}_{2,k+1}}}_{M_2^{-1}}^2
		\\
		&
		=
		h_{k+1,k}^2 \, \norm{\aq{v_{1,k+1}}}_{M_1^{-1}}^2
		+
		h_{k+1,k}^2 \, \norm{\aq{v_{2,k+1}}}_{M_2^{-1}}^2
		\\
		&
		=
		h_{k+1,k}^2 \, \psi_{1,k+1}
		+
		h_{k+1,k}^2 \, \psi_{2,k+1}
		.
	\end{align*}
	This completes the proof.
\end{proof}

Thus, we can evaluate $\psi_{1,k+1}$ and $\psi_{2,k+1}$ by first computing the subvector norms of the unnormalized Arnoldi vector.
From these, we obtain $h_{k+1,k}$ and, in turn, the normalized $\aq{v_{k+1}}$.
The subvector norms of $\aq{v_{k+1}}$ then follow from quantities that are already available.
In \cite[Theorem~2.1]{HerzogSoodhalter:2017:1}, expressions involving the subvector norms are derived, namely recurrences for the ratios
\begin{equation*}
	\frac{\eta^2_{1,k}}{\eta^2_k}
	\coloneqq
	\frac{\norm{\aq{r_{1,k}}}_{M_1^{-1}}^2}{\norm{\aq{r_k}}_{M^{-1}}^2}
	\quad
	\text{and}
	\quad
	\frac{\eta^2_{2,k}}{\eta^2_k}
	\coloneqq
	\frac{\norm{\aq{r_{2,k}}}_{M_2^{-1}}^2}{\norm{\aq{r_k}}_{M^{-1}}^2}
\end{equation*}
As we consider problems over a complex field, these recurrences differ slightly in this case.
\begin{theorem}
	\label{theorem:norm-ratio-recurrences}
	The squared ratios between the residual subvector norms and the full residual norm can be written progressively as follows:
	\begin{subequations}
		\label{eq:norm-ration-recur}
		\begin{align}
			\frac{\eta^2_{1,k}}{\eta^2_k}
			&
			=
			\abs{s_k}^2 \, \frac{\eta^2_{1,k-1}}{\eta^2_{k-1}}
			+
			\abs{c_k}^2 \, \psi_{1,k+1}
			-
			2 \Re(s_k \, \complexconjugate{c_k} \, \theta_{1,k})
			\label{eq:norm-ration-recur:1}
			\\
			\frac{\eta^2_{2,k}}{\eta^2_k}
			&
			=
			\abs{s_k}^2 \, \frac{\eta^2_{2,k-1}}{\eta^2_{k-1}}
			+
			\abs{c_k}^2 \, \psi_{2,k+1}
			-
			2 \Re(s_k \, \complexconjugate{c_k} \, \theta_{2,k})
			\label{eq:norm-ration-recur:2}
		\end{align}
	\end{subequations}
	where $\theta_{1,k} = \inner{\aq{v_{1,k+1}}}{\aq{\widehat{m}_{1,k}}}_{M_1^{-1}}$ and $\theta_{2,k} = \inner{\aq{v_{2,k+1}}}{\aq{\widehat{m}_{2,k}}}_{M_2^{-1}}$.
\end{theorem}
\begin{proof}
	This proof follows from direct computation.
	As the proof is the same for both subvector residual norms, we prove it only for $\eta_{1,k}$.
	The recurrence \eqref{eq:m-recurrence} holds also for the respective subvectors, and we use it to complete the proof by inserting it into an expression for $\eta_{1,k}^2$ and expanding using the sesquilinearity of the inner product, whose Hermitian symmetry renders the two cross terms complex conjugates of one another,
	\begin{align*}
		\frac{\eta_{1,k}^2}{\eta_k^2}
		&
		=
		\norm{\aq{\widehat{m}_{1,k+1}}}_{M_1^{-1}}^2
		\\
		&
		=
		\inner[normal]{-s_k \, \aq{\widehat{m}_{1,k}} + c_k \,\aq{v_{1,k+1}}}
		{-s_k \, \aq{\widehat{m}_{1,k}} + c_k \,\aq{v_{1,k+1}}}_{M_1^{-1}}
		\\
		&
		=
		\abs{s_k}^2 \, \norm{\aq{\widehat{m}_{1,k}}}_{M_1^{-1}}^2
		+
		\abs{c_k}^2 \, \norm{\aq{v_{1,k+1}}}_{M_1^{-1}}^2
		\\
		&
		\quad
		- s_k \,\complexconjugate{c_k} \, \inner{\aq{v_{1,k+1}}}{\aq{\widehat{m}_{1,k}}}_{M_1^{-1}}
		-
		c_k \,\complexconjugate{s_k} \, \inner{\aq{\widehat{m}_{1,k}}}{\aq{v_{1,k+1}}}_{M_1^{-1}}
		\\
		&
		=
		\abs{s_k}^2 \, \norm{\aq{\widehat{m}_{1,k}}}_{M_1^{-1}}^2
		+
		\abs{c_k}^2 \, \norm{\aq{v_{1,k+1}}}_{M_1^{-1}}^2
		\\
		&
		\quad
		- 2 \Re \paren[big][]{s_k \,\complexconjugate{c_k} \, \inner{\aq{v_{1,k+1}}}{\aq{\widehat{m}_{1,k}}}_{M_1^{-1}}}
		.
	\end{align*}
	This completes the proof.
\end{proof}

Observe that directly computing $\theta_{1,k}$ and $\theta_{2,k}$ would require an additional application of $M^{-1}$.
However, as in \cref{lemma:psi-comp}, we can avoid this by storing an intermediate quantity arising from the normalization of the newest Arnoldi vector.
\begin{lemma}
	\label{lemma:theta-comp}
	Let $\aq{\widehat{v}_{k+1}}$ be defined as in \cref{lemma:psi-comp}.
	Let $\pq{\widehat{w}_{k+1}} = M^{-1} \aq{\widehat{v}_{k+1}}$.
	Since $M = \blkdiag(M_1, M_2)$ is block diagonal, the subvectors of~$\pq{\widehat{w}_{k+1}}$ are $\pq{\widehat{w}_{i,k+1}} = M_i^{-1} \aq{\widehat{v}_{i,k+1}}$ for $i = 1, 2$.
	Then we can compute
	\begin{equation*}
		\theta_{1,k}
		=
		\frac{\dual{\aq{\widehat{m}_{1,k}}}{\pq{\widehat{w}_{1,k+1}}}}{h_{k+1,k}}
		\quad
		\text{and}
		\quad
		\theta_{2,k}
		=
		\frac{\dual{\aq{\widehat{m}_{2,k}}}{\pq{\widehat{w}_{2,k+1}}}}{h_{k+1,k}}
		.
	\end{equation*}
	Moreover, $\theta_{2,k} = -\theta_{1,k}$.
\end{lemma}
\begin{proof}
	The identity for $\theta_{1,k}$ can be obtained via direct computation, with
	\begin{align*}
		\theta_{1,k}
		&
		=
		\inner{\aq{v_{1,k+1}}}{\aq{\widehat{m}_{1,k}}}_{M_1^{-1}}
		\\
		&
		=
		\frac{1}{h_{k+1,k}} \, \inner{\aq{\widehat{v}_{1,k+1}}}{\aq{\widehat{m}_{1,k}}}_{M_1^{-1}}
		\\
		&
		=
		\frac{1}{h_{k+1,k}} \, \dual{\aq{\widehat{m}_{1,k}}}{\pq{\widehat{w}_{1,k+1}}}
		.
	\end{align*}
	This proves the first identity, and the identity for $\theta_{2,k}$ follows analogously.
	To prove $\theta_{2,k} = -\theta_{1,k}$, we must show that $\dual{\aq{\widehat{m}_k}}{\pq{\widehat{w}_{k+1}}}=0$ for all~$k$.
	One sees this noting that by definition, $\aq{\widehat{m}_k}\in\krylov{{k}}{A \, P^{-1}}{\aq{r_0}}$.
	This means that
	\begin{equation*}
		\inner{\aq{v_{k+1}}}{\aq{\widehat{m}_k}}_{M^{-1}}
		=
		0
	\end{equation*}
	by construction, since $\aq{v_{k+1}} \perp_{M^{-1}} \krylov{{k}}{A \, P^{-1}}{\aq{r_0}}$.
	This completes the proof.
\end{proof}
This means we can simply store $\pq{w_{k+1}}$ when normalizing $\aq{v_{k+1}}$ for use in computing $\theta_1$ and $\theta_2$.

In \cref{algorithm:subgmres}, we show a sketch of the \subgmres algorithm, a refinement of \cref{algorithm:gmres}.
\Crefrange{step:subgmres:evaluate-mu:1}{step:subgmres:evaluate-eta:1} therein implement the subvector-norm computations derived above.
In contrast to \cref{algorithm:gmres}, the extended \subgmres algorithm is capable of monitoring the contributions
\begin{equation*}
	\eta_{1,k}
	=
	\norm{\aq{r_{1,k}}}_{M_1^{-1}}
	\quad
	\text{and}
	\quad
	\eta_{2,k}
	=
	\norm{\aq{r_{2,k}}}_{M_2^{-1}}
\end{equation*}
of both parts of the residual separately, rather than just their joint value satisfying
\begin{equation*}
	\eta_k^2
	=
	\eta_{1,k}^2
	+
	\eta_{2,k}^2
	.
\end{equation*}

\begin{algorithm}[The \protect{canonical} \gmres method \protect{for solving $A \, \pq{x} = \aq{b}$} with subvector monitoring] \hfill
	\label{algorithm:subgmres}
	\begin{algorithmic}[1]
		\Require $A \in \cL(X, \antiDualSpace{X})$ invertible
		\Require right-hand side $\aq{b} \in \antiDualSpace{X}$
		\Require initial guess $\pq{x_0} \in X$
		\Require $M = \blkdiag(M_1, M_2) \in \cL(X_1,\antiDualSpace{X_1}) \times \cL(X_2,\antiDualSpace{X_2})$ with $M_1, M_2$ both HPD
		\Comment{$M^{-1}$ represents a user-defined inner product in the space~$\antiDualSpace{X}$ and may be provided in the form of matrix-vector products $M^{-1} \aq{v}$}
		\Require $P \in \cL(X, \antiDualSpace{X})$ invertible
		\Comment{$P$ is a general \enquote{preconditioner} and may be provided in the form of matrix-vector products $P^{-1} \aq{v}$}
		\Ensure $\pq{x} \in X$ such that $\norm{\aq{r}}_{M^{-1}} = \norm{\aq{b} - A \, \pq{x}}_{M^{-1}}$ satisfies some convergence criteria
		\State Set $\aq{v_1} \coloneqq \aq{b} - A \, \pq{x_0}$
		\State Set $\pq{w_1} \coloneqq M^{-1} \aq{v_1}$
		\State Set $\mu_1 \coloneqq \dual{\aq{v_{1,1}}}{\pq{w_{1,1}}} = \aqsup{v_{1,1}}{\transp} \complexconjugate{\pq{w_{1,1}}}$ and $\mu_2 \coloneqq \dual{\aq{v_{2,1}}}{\pq{w_{2,1}}} = \aqsup{v_{2,1}}{\transp} \complexconjugate{\pq{w_{2,1}}}$
		\State Set $\gamma \coloneqq \paren[big](){\mu_1 + \mu_2}^{1/2}$
		\Comment{$\gamma = \norm{\aq{r_0}}_{M^{-1}}$}
		\State Set $\vg \coloneqq \gamma$
		\Comment{initially, $\vg = \norm{\aq{r_0}}_{M^{-1}}$}
		\State Set $\aq{v_1} \coloneqq \aq{v_1}/\gamma$ and $\pq{w_1} \coloneqq \pq{w_1}/\gamma$
		\State Set $\mu_1 \coloneqq \mu_1/\gamma^2$ and $\mu_2 \coloneqq \mu_2/\gamma^2$
		\Comment{$\mu_1 + \mu_2 = 1$}
		\State Set $\aq{m} \coloneqq \aq{v_1}$
		\Comment{$\aq{m} = \begin{psmallmatrix} \aq{m_1} \\ \aq{m_2} \end{psmallmatrix}$}
		\State Set $\eta_0 \coloneqq \gamma$
		\Comment{$\eta_0 = \norm{\aq{r_0}}_{M^{-1}}$}
		\State Set $\eta_{1,0} \coloneqq \gamma \, \sqrt{\mu_1}$ and $\eta_{2,0} \coloneqq \gamma \, \sqrt{\mu_2}$
		\Comment{$\eta_{1,0} = \norm{\aq{r_{1,0}}}_{M_1^{-1}}$ and $\eta_{2,0} = \norm{\aq{r_{2,0}}}_{M_2^{-1}}$}
		\For{$\ell = 1, 2, \ldots$}
		\Comment{preconditioned Arnoldi loop}
		\State{Test for convergence}
		\label{step:subgmres:test_for_convergence}
		\State Set $\pq{z_\ell} \coloneqq P^{-1} \aq{v_\ell}$
		\Comment{new primal basis vector}
		\State Set $\aq{v_{\ell+1}} \coloneqq A \, \pq{z_\ell}$
		\Comment{new Krylov vector}
		\For{$j = 1, 2, \ldots, \ell$}
		\State Set $h_{j,\ell} \coloneqq \dual{\aq{v_{\ell+1}}}{\pq{w_j}} = \aqsup{v_{\ell+1}}{\transp} \complexconjugate{\pq{w_j}}$
		\Comment{orthogonalization coefficients}
		\State Set $\aq{v_{\ell+1}} \coloneqq \aq{v_{\ell+1}} - h_{j,\ell} \, \aq{v_j}$
		\Comment{$\aq{v_{\ell+1}} \perp_{M^{-1}} \aq{v_j}$}
		\EndFor
		\State Set $\pq{w_{\ell+1}} \coloneqq M^{-1} \aq{v_{\ell+1}}$
		\State Set $\psi_1 \coloneqq \dual{\aq{v_{1,\ell+1}}}{\pq{w_{1,\ell+1}}} = \aqsup{v_{1,\ell+1}}{\transp} \complexconjugate{\pq{w_{1,\ell+1}}}$
		\label{step:subgmres:evaluate-psi:1}
		\Statex \hspace*{\algorithmicindent}\hspace*{\algorithmicindent}and $\psi_2 \coloneqq \dual{\aq{v_{2,\ell+1}}}{\pq{w_{2,\ell+1}}} = \aqsup{v_{2,\ell+1}}{\transp} \complexconjugate{\pq{w_{2,\ell+1}}}$
		\State Set $h_{\ell+1,\ell} \coloneqq \paren[big](){\psi_1 + \psi_2}^{1/2}$
		\Comment{$h_{\ell+1,\ell} = \norm{\aq{v_{\ell+1}}}_{M^{-1}} = \norm{\pq{w_{\ell+1}}}_M$}
		\If{$h_{\ell+1,\ell} \neq 0$}
		\State Set $\psi_1 \coloneqq \psi_1/h_{\ell+1,\ell}^2$ and $\psi_2 \coloneqq \psi_2/h_{\ell+1,\ell}^2$
		\label{step:subgmres:evaluate-psi:2}
		\Comment{$\psi_1 + \psi_2 = 1$}
		\State Set $\aq{v_{\ell+1}} \coloneqq \aq{v_{\ell+1}}/h_{\ell+1,\ell}$
		\Comment{$\norm{\aq{v_{\ell+1}}}_{M^{-1}} = 1$}
		\State Set $\pq{w_{\ell+1}} \coloneqq \pq{w_{\ell+1}}/h_{\ell+1,\ell}$
		\Comment{$\norm{\pq{w_{\ell+1}}}_M = 1$}
		\EndIf
		\State Set $\theta_1 \coloneqq \dual{\aq{m_1}}{\pq{w_{1,\ell+1}}} = \aqsup{m_1}{\transp} \complexconjugate{\pq{w_{1,\ell+1}}}$ and $\theta_2 \coloneqq \dual{\aq{m_2}}{\pq{w_{2,\ell+1}}} = \aqsup{m_2}{\transp} \complexconjugate{\pq{w_{2,\ell+1}}}$
		\For{$j = 1, 2, \ldots, \ell-1$}
		\Comment{apply previous Givens rotations}
		\State Set $\xi_1 \coloneqq h_{j,\ell}$ and $\xi_2 \coloneqq h_{j+1,\ell}$
		\State Set $h_{j,\ell} \coloneqq c_j \, \xi_1 + s_j \, \xi_2$
		\State Set $h_{j+1,\ell} \coloneqq -\complexconjugate{s_j} \, \xi_1 + \complexconjugate{c_j} \, \xi_2$
		\EndFor
		\State Set $\alpha \coloneqq \paren[big](){\abs{h_{\ell,\ell}}^2 + \abs{h_{\ell+1,\ell}}^2}^{1/2}$
		\State Set $c_\ell \coloneqq \abs{h_{\ell,\ell}} / \alpha$ and $s_\ell \coloneqq \sgn(h_{\ell,\ell}) \, \complexconjugate{h_{\ell+1,\ell}} / \alpha$
		\Comment{new Givens rotation}
		\State Set $h_{\ell,\ell} \coloneqq \sgn(h_{\ell,\ell}) \, \alpha$
		\State Set $h_{\ell+1,\ell}\coloneqq 0$
		\State Set $\vg \coloneqq \begin{psmallmatrix}\vg \\ - \complexconjugate{s_\ell} \, g_\ell \end{psmallmatrix} \in \C^{\ell+1}$
		\Comment{extend least-squares right-hand side}
		\State Set $g_\ell \coloneqq c_\ell \, g_\ell$
		\Comment{apply Givens rotation}
		\State Set $\eta \coloneqq \abs{g_{\ell+1}}$
		\Comment{$\eta = \norm{\aq{r_\ell}}_{M^{-1}}$}
		\State Set $\aq{m} \coloneqq - s_\ell \, \aq{m} + c_\ell \, \aq{v_{\ell+1}}$
		\Comment{$\aq{m} = \begin{psmallmatrix} \aq{m_1} \\ \aq{m_2} \end{psmallmatrix}$}
		\State Set $\mu_1 \coloneqq \abs{s_\ell}^2 \, \mu_1 + \abs{c_\ell}^2 \, \psi_1 - 2 \Re \paren[big](){s_\ell \, \complexconjugate{c_\ell} \, \theta_1}$
		\label{step:subgmres:evaluate-mu:1}
		\State Set $\mu_2 \coloneqq \abs{s_\ell}^2 \, \mu_2 + \abs{c_\ell}^2 \, \psi_2 - 2 \Re \paren[big](){s_\ell \, \complexconjugate{c_\ell} \, \theta_2}$
		\label{step:subgmres:evaluate-mu:2}
		\State Set $\eta_1 \coloneqq \eta \, \sqrt{\mu_1}$ and $\eta_2 \coloneqq \eta \, \sqrt{\mu_2}$
		\label{step:subgmres:evaluate-eta:1}
		\Comment{$\eta_1 = \norm{\aq{r_1}}_{M_1^{-1}}$ and $\eta_2 = \norm{\aq{r_2}}_{M_2^{-1}}$}
		\State Set $\vy_\ell \coloneqq \paren[normal][]{H}_{1:\ell,1:\ell}^{-1}\paren[big][]{\vg}_{1:\ell}$
		\Comment{$\paren[normal][]{H}_{1:\ell,1:\ell}$ is upper triangular}
		\State Set $\pq{x_\ell} \coloneqq \pq{x_0} + P^{-1} ([\aq{V}]_{:,1:\ell} \, \vy_\ell)$
		\Comment{$[\aq{V}]_{:,1:\ell} = \begin{bsmallmatrix} \aq{v_1} & \cdots & \aq{v_\ell} \end{bsmallmatrix}$}
		\EndFor
	\end{algorithmic}
\end{algorithm}

We use a stopping criterion for \cref{algorithm:subgmres} in \cref{step:subgmres:test_for_convergence} which, in addition to \eqref{eq:stopping_criterion_gmres}, also allows us to specify relative and absolute tolerances for each of the subvectors.
In our implementation, we stop the iteration as soon as all of the following conditions are met:
\begin{subequations}
	\label{eq:stopping_criterion_subgmres:eta}
	\begin{align}
		\label{eq:stopping_criterion_subgmres:eta:1}
		\eta_1
		&
		\le
		\min \set[big]{\RTOL_1 \, \eta_{1,0}, \; \ATOL_1}
		,
		\\
		\label{eq:stopping_criterion_subgmres:eta:2}
		\eta_2
		&
		\le
		\min \set[big]{\RTOL_2 \, \eta_{2,0}, \; \ATOL_2}
		,
		\\
		\label{eq:stopping_criterion_subgmres:eta:3}
		\eta
		&
		\le
		\min \set[big]{\RTOL \, \eta_0, \; \ATOL}
		.
	\end{align}
\end{subequations}
When expressed in terms of the norms of the residual (sub)vectors, these conditions equivalently read
\begin{subequations}
	\label{eq:stopping_criterion_subgmres:residual}
	\begin{align}
		\label{eq:stopping_criterion_subgmres:residual:1}
		\norm{\aq{r_1}}_{M_1^{-1}}
		&
		\le
		\min \set[big]{\RTOL_1 \, \norm{\aq{r}_{\aq{1,0}}}_{M_1^{-1}}, \; \ATOL_1}
		,
		\\
		\label{eq:stopping_criterion_subgmres:residual:2}
		\norm{\aq{r_2}}_{M_2^{-1}}
		&
		\le
		\min \set[big]{\RTOL_2 \, \norm{\aq{r}_{\aq{2,0}}}_{M_2^{-1}}, \; \ATOL_2}
		,
		\\
		\label{eq:stopping_criterion_subgmres:residual:3}
		\norm{\aq{r}}_{M^{-1}}
		&
		\le
		\min \set[big]{\RTOL \, \norm{\aq{r_0}}_{M^{-1}}, \; \ATOL}
		.
	\end{align}
\end{subequations}
These implementable rules allow for a great degree of flexibility in specifying customized convergence criteria.

\begin{remark}
	\label{remark:more-than-two-subvectors}
	We have presented \cref{algorithm:subgmres} for the case where we monitor two subvector norms.
	The underlying strategy, however, can easily accommodate any number of subvectors, and the implementation we provide in \cite{HerzogSoodhalter:2026:2} allows that.
\end{remark}

\section{Numerical Experiments}
\label{section:numerical-experiments}

In this section we present numerical experiments demonstrating the use of both user-defined ingredients to canonical \gmres, the preconditioner~$P$ as well as the inner product~$M$.
We recall from \cref{remark:roles-of-preconditioner-and-inner-product} their distinct roles: the preconditioner~$P$ governs the Krylov subspaces $\krylov{k}{A \, P^{-1}}{\aq{r_0}}$ being built, while $M^{-1}$ describes the metric in which the magnitude of the residual is minimized and measured.
Specifically we demonstrate that for problems governed by partial differential equations, the use of the standard $\ell_2$-inner product for residual norm minimization and stopping may lead to a loss of accuracy (in a sense meaningful to the problem) when the discretization is refined.
The same occurs when the physical parameters of the problem are varied at a fixed discretization.
There the standard inner product moreover loses a robustness with respect to these parameters which a dimensionally consistent choice of $P$ and $M$ is able to retain.

We present two numerical experiments.
The Oseen problem (\cref{subsection:numerical-experiments:Oseen}), in addition to the above claims, serves to demonstrate the subvector monitoring capabilities of canonical \gmres.
Subsequently, a Helmholtz problem (\cref{subsection:numerical-experiments:Helmholtz}) is considered to demonstrate the method in complex arithmetic.
We implemented \subgmres (\cref{algorithm:subgmres}), the subvector-monitoring refinement of canonical \gmres (\cref{algorithm:gmres}), in \matlab as well as in \python.
For our experiments, we generate all matrices and vectors using \firedrake version~2026.4.1 \cite{HamKellyMitchellCotterKirbySagiyamaBouzianiVorderwuelbeckeGregoryBetteridgeShaperoNixonHillWardFarrellBrubeckMarsdenGibsonHomolyaSunMcRaeLuporiniGregoryLangeFunkeRathgeberBerceaMarkall:2023:1}.
For reproducibility, we provide the source code for our experiments in the repository \cite{HerzogSoodhalter:2026:2}.
The implementations and the experiment pipeline were developed with the assistance of the large language model Claude (Anthropic), which also helped analyze the results, \eg, in identifying the effect of the Dirichlet degrees of freedom on the residual norms discussed in \cref{subsection:numerical-experiments:Oseen}; see the acknowledgments.

\subsection{Oseen Problem}
\label{subsection:numerical-experiments:Oseen}

\subsubsection{Problem Setting}
\label{subsubsection:numerical-experiments:Oseen:problem-setting}

\begin{figure}[htb]
	\centering
	\includegraphics[width = 0.32\linewidth]{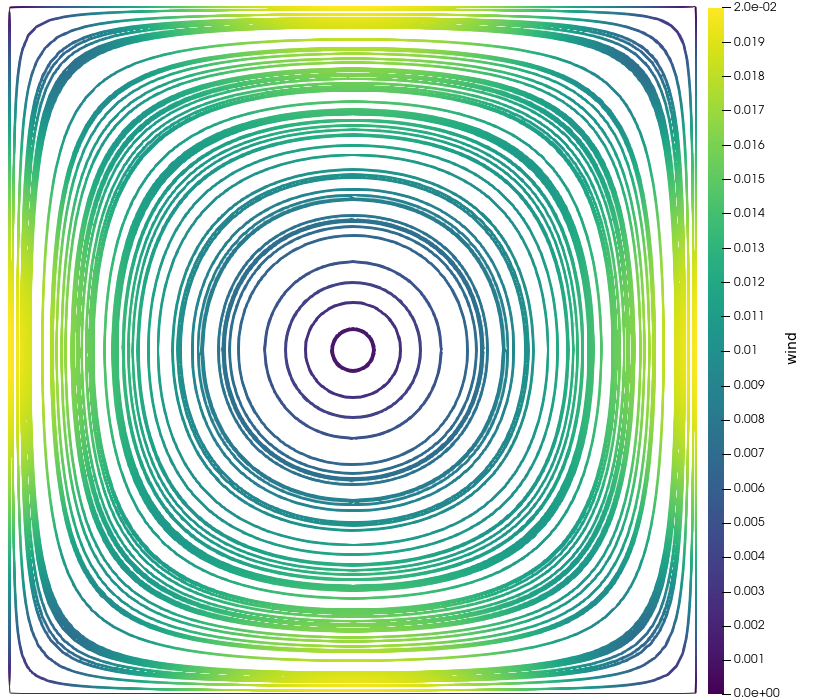}
	\hfill
	\includegraphics[width = 0.32\linewidth]{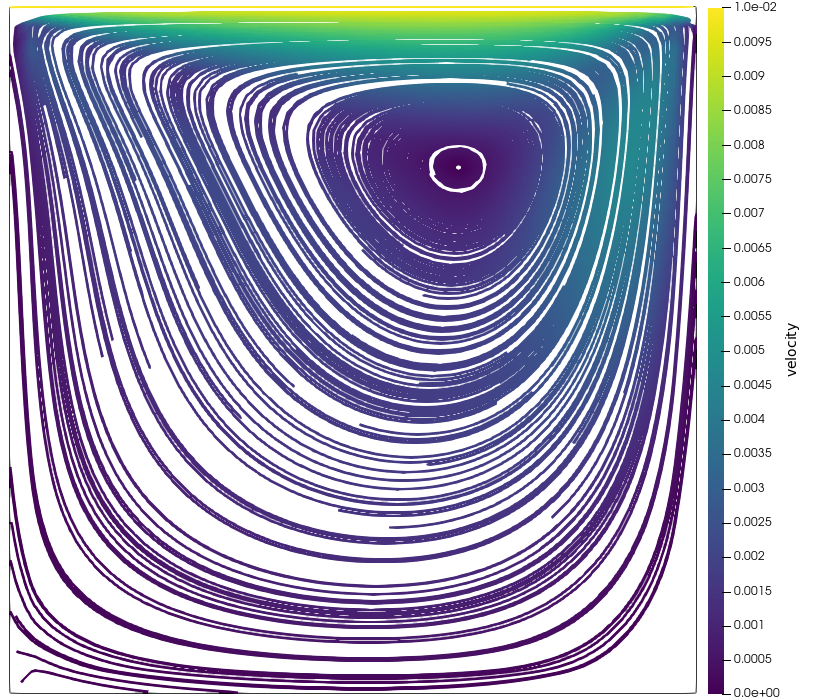}
	\hfill
	\includegraphics[width = 0.32\linewidth]{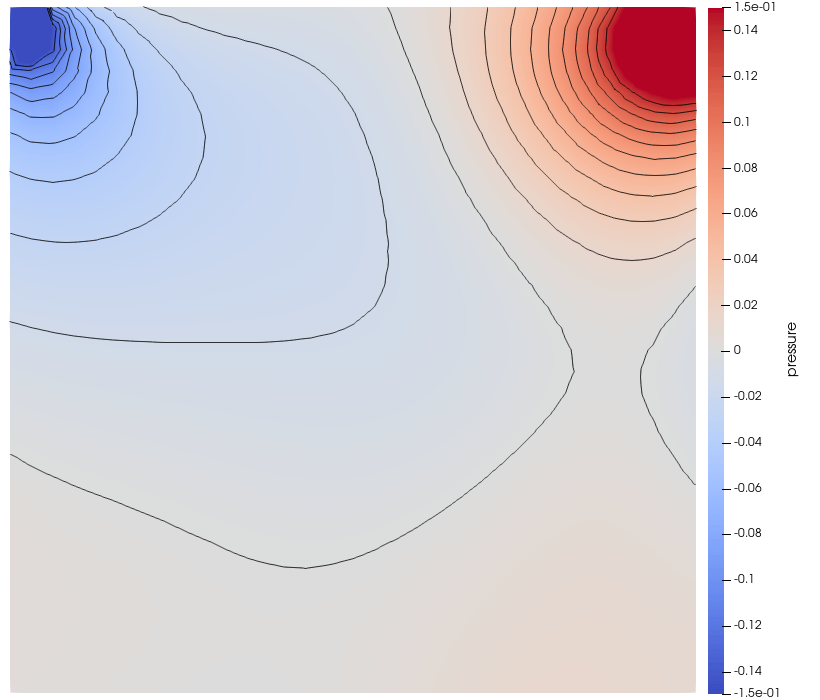}
	\caption{%
		The 3D Oseen cavity problem \eqref{eq:Oseen} on mesh level~4 (see \cref{table:Oseen3DCavity:discretization-levels}), shown on the mid-plane $z = 0$.
		Left and middle: streamlines of the convective field~$U$ and of the velocity~$\pq{u}$ at the solution, colored by magnitude; the lid at $y = 1$ drives the flow in the positive $x$-direction, and the primary vortex it induces sits above and to the right of the center.
		Right: the pressure~$\pq{p}$.
		The color scale of the pressure is clipped to \qtyinterval{-0.15}{0.15}{\pascal}: the two upper corners, where the moving lid meets the stationary walls, carry singularities whose discrete values grow under refinement and reach \qtyinterval{-1.17}{1.25}{\pascal} at this mesh level.
	}
	\label{figure:Oseen3DCavity:solution}
\end{figure}

As our first model problem, we consider a 3D extension of the 2D stationary Oseen cavity problem described in \cite[Section~3]{ElmanSilvester:1996:1}, with the material parameters of a real fluid and a realistic driving speed.
As seen in \cref{subsection:dimensional-consistency}, this problem is governed by the non-symmetric saddle-point system
\begin{subequations}
	\label{eq:Oseen}
	\begin{alignat}{2}
		\mu \int_\Omega D \pq{u} \dprod D \pq{v} \dx
		+
		\rho \int_\Omega \pqsup{v}{\transp} (D \pq{u}) \, U \dx
		-
		\int_\Omega (\div \pq{v}) \, \pq{p} \dx
		&
		=
		0
		&
		&
		\quad
		\text{for all }
		\pq{v}
		\in
		V
		,
		\label{eq:Oseen:1}
		\\
		- \int_\Omega (\div \pq{u}) \, \pq{q} \dx
		&
		=
		0
		&
		&
		\quad
		\text{for all }
		\pq{q}
		\in
		Q
		,
		\label{eq:Oseen:2}
	\end{alignat}
\end{subequations}
where $V = H^1_0(\Omega)^3$ is the velocity space and $Q = L^2_0(\Omega)$ is the pressure space on the domain $\Omega = (-1,1)^3$, with lengths in~\si{\meter}.
The solution $(\pq{u},\pq{p})$ is sought in $V_0 \times Q$, where $V_0$ is the affine subspace of $H^1(\Omega)^3$ consisting of functions satisfying the Dirichlet boundary condition $\pq{u} = (u_{\mathrm{lid}},0,0)^\transp$, with the lid speed $u_{\mathrm{lid}} = \SI{0.01}{\meter\per\second}$, on the boundary described by $y = 1$ and zero (no-slip) Dirichlet conditions elsewhere on the boundary.
The convective field $U$ is given by the expression $U = u_{\mathrm{lid}} \, (2 \, y \, (1 - x^2), - 2 \, x \, (1 - y^2), 0)^\transp$, whose magnitude does not exceed $2 \, u_{\mathrm{lid}}$.
The fluid is glycerol at \SI{20}{\celsius}, with dynamic viscosity $\mu = \SI{1.41}{\newton\second\per\meter\squared}$ and density $\rho = \SI{1260}{\kilogram\per\meter\cubed}$.
With the edge length $L = \SI{2}{\meter}$ of the cavity as the characteristic length, the Reynolds number is $\mathrm{Re} = \rho \, u_{\mathrm{lid}} \, L / \mu \approx 18$, well within the laminar regime.
The solution can be seen in \cref{figure:Oseen3DCavity:solution}.

\subsubsection{Dimensionally Consistent Operator Preconditioner and Residual Norm}
\label{subsubsection:numerical-experiments:Oseen:dimensionally-consistent-operator-preconditioner-and-residual-norm}

We employ the block-triangular preconditioner analyzed in \cite{ElmanSilvester:1996:1,KlawonnStarke:1999:1} $P = \begin{bsmallmatrix} A_0 & \smash{B^\transp} \\ 0 & -S \end{bsmallmatrix}$ with $A_0$ and $B$ as in \eqref{eq:building_blocks_Oseen} and $\dual{S \pq{p}}{\pq{q}} = \mu^{-1} \int_\Omega \pq{p} \, \pq{q} \dx$.
Notice that $S$ replaces the negative Schur complement $B A_0^{-1} \dualmap{B}$.
In the Stokes limit $\rho = 0$, this is justified in \cite[Example~3.1]{MardalWinther:2011:1}.
For $\rho > 0$ the Schur complement of~$A_0$ is no longer that of the Stokes operator, and the quality of~$S$ deteriorates as convection begins to dominate; we return to this in \cref{subsection:numerical-experiments:Oseen:parameter-robustness}.
The inner product~$M$, whose inverse serves to measure the residual norm (and to orthonormalize the basis of the dual Krylov subspaces $\krylov{k}{A \, P^{-1}}{\aq{r_0}}$), is given by $M = \begin{bsmallmatrix} M_1 & 0 \\ 0 & M_2 \end{bsmallmatrix}$, where
\begin{equation*}
	\dual{M_1 \pq{u}}{\pq{v}}
	=
	\mu \int_\Omega D \pq{u} \dprod D \pq{v} \dx
	\quad
	\text{and}
	\quad
	\dual{M_2 \pq{p}}{\pq{q}}
	=
	\frac{1}{\mu} \int_\Omega \pq{p} \, \pq{q} \dx
	.
\end{equation*}
As explained in \cref{subsection:dimensional-consistency}, this choice of $P$ and $M$ is dimensionally consistent.
It is also natural from a functional-analytic point of view.
The Oseen problem is posed on $X = V \times Q$, and $M$ represents an inner product of~$X$, with its two blocks weighted by $\mu$ and~$\mu^{-1}$, so that $\norm{\aq{r}}_{M^{-1}}$ is the norm of the residual in $\antiDualSpace{X}$.
Likewise, $P$ maps $X$ into~$\antiDualSpace{X}$, as $A$ does; this is in the spirit of preconditioning by mapping properties \cite{Hiptmair:2006:1,MardalWinther:2011:1}.
The fact that $M$ is block-diagonal aligns with the observation that both components of the residual have different physical meaning and should be measured separately.
The above choice of $M$ leads to the squared norms $\norm{\aq{r_1}}_{M_1^{-1}}^2$ and $\norm{\aq{r_2}}_{M_2^{-1}}^2$ of the residual subvectors being interpretable as a power, measured in $\si{\watt}$ (Watt).
It also opens the possibility of monitoring both residual subvector norms individually, as discussed in \cref{section:subgmres}.

\subsubsection{Discretization}
\label{subsubsection:numerical-experiments:Oseen:discretization}

We used Taylor--Hood finite element spaces, \ie, $P_2$ elements for the velocity and $P_1$ elements for the pressure spaces, on simplicial (tetrahedral) meshes of the domain~$\Omega$.
The coarsest mesh is obtained by dividing~$\Omega$ into $4^3$ congruent cubes and each of these into six tetrahedra, and the finer levels arise from it by uniform refinement.
Dirichlet boundary conditions enter the problem in the following way, typical for finite element discretizations.
In \eqref{eq:Oseen}, the rows and columns pertaining to Dirichlet degrees of freedom in the velocity space are overwritten by unit vectors, leading to a system of the form $\begin{bsmallmatrix} A_0 & \smash{B^\transp} \\ B & 0 \end{bsmallmatrix} \begin{psmallmatrix} \pq{u} \\ \pq{p} \end{psmallmatrix} = \begin{psmallmatrix} \aq{b_1} \\ \vnull \end{psmallmatrix}$, where $\aq{b_1}$ contains the contributions coming from the Dirichlet condition $\pq{u} = (u_{\mathrm{lid}},0,0)^\transp$ on part of the boundary.
Specifically, $A_0$ contains some rows and columns from an identity matrix, $B$ contains some zero columns, and $B^\transp$ contains some zero rows.
The same row and column modifications apply to the preconditioner matrix~$P$ as well as the inner product matrix~$M$.
For details, we refer the interested reader to our code repository \cite{HerzogSoodhalter:2026:2}, from where the experiments can be reproduced.

\subsubsection{Initial Guess}
\label{subsubsection:numerical-experiments:Oseen:initial-guess}

These modifications leave the Dirichlet degrees of freedom decoupled from the remaining ones, in $A$, $P$ and~$M$ alike, and they carry trivial equations whose diagonal entry is~one.
In order for the numerical experiments to align with the continuous setting and the dimensional consistency arguments presented in \cref{subsection:dimensional-consistency}, we need to effectively remove the Dirichlet degrees of freedom and their trivial equations from the residual norm computation and the stopping criterion.
This is easily achieved by starting the iteration from an initial guess $\pq{x_0} = (\pq{u_0},\pq{p_0})$ that satisfies the Dirichlet boundary conditions for~$\pq{u_0}$, \ie, whose Dirichlet degrees of freedom carry the prescribed boundary values while all other unknowns are initially set to zero.
The residual entries belonging to the Dirichlet degrees of freedom are then zero at~$\pq{x_0}$ and, by the decoupling, remain zero throughout the iteration, so that the residual norms reported below measure the genuine residual in $\antiDualSpace{V} \times \antiDualSpace{Q}$ alone.

This is not a matter of convenience.
The trivial equations enter $\norm{\,\cdot\,}_{M^{-1}}$ through the unit diagonal in~$M$, so their contribution is not commensurable with those of the two volume residuals, whose common physical unit is what makes the sum of the squared residual norms meaningful in the first place; see \cref{subsection:dimensional-consistency}.
Including it would mean adding incommensurable quantities, and starting from~$\pq{x_0}$ removes the question, that contribution being identically zero.

Since the velocity is prescribed on all of~$\partial\Omega$, the pressure is determined only up to a constant, which is the reason for the choice $Q = L^2_0(\Omega)$ above.
The discrete system inherits this: it is singular, with the constant pressure vector spanning its kernel, but the right-hand side is consistent and the iteration is unaffected.
Due to $\pq{p_0} = 0$, the computed pressure satisfies the normalization $\int_\Omega \pq{p} \dx = 0$ of~$Q$ of its own accord: the columns of the discrete divergence matrix~$B$ belonging to constrained velocity degrees of freedom are zeroed by the modifications above, and the remaining ones integrate the divergence of a velocity basis function that vanishes on~$\partial\Omega$, so that $\vone^\transp B = 0$ and every Krylov correction carries a zero-mean pressure block.

\begin{table}
	\centering
	\begin{tabular}{lrr}
		\toprule
		mesh level & $\dim V$ & $\dim Q$
		\\
		\midrule
		1 & \num{2187} & \num{125}
		\\
		2 & \num{14739} & \num{729}
		\\
		3 & \num{107811} & \num{4913}
		\\
		4 & \num{823875} & \num{35937}
		\\
		5 & \num{6440067} & \num{274625}
		\\
		\bottomrule
	\end{tabular}
	\caption{%
		Discretization levels and number of unknowns for the 3D Oseen cavity problem (\cref{subsection:numerical-experiments:Oseen}).
		Each level is obtained by a uniform refinement of the previous level.
	}
	\label{table:Oseen3DCavity:discretization-levels}
\end{table}

\subsubsection{Experiment with Dimensionally Consistent Preconditioner and Residual Norm}
\label{subsubsection:numerical-experiments:Oseen:proper}

\begin{figure}[htb]
	\centering
	\begin{tikzpicture}
		\begin{semilogyaxis}[
			width = 0.48\linewidth,
			xlabel = {iteration},
			xmin = 0, xmax = 45,
			ymin = 1e-12, ymax = 1e2,
		]
			\addplot[matlabblue, mark = o]
				table[x = iter, y = trueNormR1, col sep = comma]
				{src/results/Oseen3DCavity_02_history.csv};
			\addlegendentry{$\norm{r_1}_{M_1^{-1}}$}
			\addplot[matlaborange, mark = square]
				table[x = iter, y = trueNormR2, col sep = comma]
				{src/results/Oseen3DCavity_02_history.csv};
			\addlegendentry{$\norm{r_2}_{M_2^{-1}}$}
			\addplot[black, only marks, mark = *, mark size = 1pt]
				table[x = iter, y = normR1, col sep = comma]
				{src/results/Oseen3DCavity_02_history.csv};
			\addlegendentry{predicted}
			\addplot[black, only marks, mark = *, mark size = 1pt, forget plot]
				table[x = iter, y = normR2, col sep = comma]
				{src/results/Oseen3DCavity_02_history.csv};
		\end{semilogyaxis}
	\end{tikzpicture}
	\hfill
	\begin{tikzpicture}
		\begin{semilogyaxis}[
			width = 0.48\linewidth,
			xlabel = {iteration},
			xmin = 0, xmax = 45,
			ymin = 1e-12, ymax = 1e2,
		]
			\addplot[matlabblue, mark = o]
				table[x = iter, y = trueNormR1, col sep = comma]
				{src/results/Oseen3DCavity_03_history.csv};
			\addlegendentry{$\norm{r_1}_{M_1^{-1}}$}
			\addplot[matlaborange, mark = square]
				table[x = iter, y = trueNormR2, col sep = comma]
				{src/results/Oseen3DCavity_03_history.csv};
			\addlegendentry{$\norm{r_2}_{M_2^{-1}}$}
			\addplot[black, only marks, mark = *, mark size = 1pt]
				table[x = iter, y = normR1, col sep = comma]
				{src/results/Oseen3DCavity_03_history.csv};
			\addlegendentry{predicted}
			\addplot[black, only marks, mark = *, mark size = 1pt, forget plot]
				table[x = iter, y = normR2, col sep = comma]
				{src/results/Oseen3DCavity_03_history.csv};
		\end{semilogyaxis}
	\end{tikzpicture}
	\\
	\begin{tikzpicture}
		\begin{semilogyaxis}[
			width = 0.48\linewidth,
			xlabel = {iteration},
			xmin = 0, xmax = 45,
			ymin = 1e-12, ymax = 1e2,
		]
			\addplot[matlabblue, mark = o]
				table[x = iter, y = trueNormR1, col sep = comma]
				{src/results/Oseen3DCavity_04_history.csv};
			\addlegendentry{$\norm{r_1}_{M_1^{-1}}$}
			\addplot[matlaborange, mark = square]
				table[x = iter, y = trueNormR2, col sep = comma]
				{src/results/Oseen3DCavity_04_history.csv};
			\addlegendentry{$\norm{r_2}_{M_2^{-1}}$}
			\addplot[black, only marks, mark = *, mark size = 1pt]
				table[x = iter, y = normR1, col sep = comma]
				{src/results/Oseen3DCavity_04_history.csv};
			\addlegendentry{predicted}
			\addplot[black, only marks, mark = *, mark size = 1pt, forget plot]
				table[x = iter, y = normR2, col sep = comma]
				{src/results/Oseen3DCavity_04_history.csv};
		\end{semilogyaxis}
	\end{tikzpicture}
	\hfill
	\begin{tikzpicture}
		\begin{semilogyaxis}[
			width = 0.48\linewidth,
			xlabel = {iteration},
			xmin = 0, xmax = 45,
			ymin = 1e-12, ymax = 1e2,
		]
			\addplot[matlabblue, mark = o]
				table[x = iter, y = trueNormR1, col sep = comma]
				{src/results/Oseen3DCavity_05_history.csv};
			\addlegendentry{$\norm{r_1}_{M_1^{-1}}$}
			\addplot[matlaborange, mark = square]
				table[x = iter, y = trueNormR2, col sep = comma]
				{src/results/Oseen3DCavity_05_history.csv};
			\addlegendentry{$\norm{r_2}_{M_2^{-1}}$}
			\addplot[black, only marks, mark = *, mark size = 1pt]
				table[x = iter, y = normR1, col sep = comma]
				{src/results/Oseen3DCavity_05_history.csv};
			\addlegendentry{predicted}
			\addplot[black, only marks, mark = *, mark size = 1pt, forget plot]
				table[x = iter, y = normR2, col sep = comma]
				{src/results/Oseen3DCavity_05_history.csv};
		\end{semilogyaxis}
	\end{tikzpicture}
	\caption{%
		$\norm{\,\cdot\,}_{M_1^{-1}}$- and $\norm{\,\cdot\,}_{M_2^{-1}}$-norms of the residual subvectors for $\GMRES{A}{P^{-1}}{M^{-1}}{\aq{b}}{\pq{x_0}}$ running on the 3D Oseen cavity problem (\cref{subsection:numerical-experiments:Oseen}) on discretization levels~$2$ to~$5$ (top row: levels~$2$ and $3$, bottom row: levels~$4$ and $5$) shown in \cref{table:Oseen3DCavity:discretization-levels} with the initial guess~$\pq{x_0}$ satisfying the Dirichlet boundary conditions.
		For verification purposes, our implementation allows the actual residual subvectors to be stored throughout the iterations, so that their $\norm{\,\cdot\,}_{M_1^{-1}}$- and $\norm{\,\cdot\,}_{M_2^{-1}}$-norms can be computed a~posteriori and compared to the predicted values $\eta_1$ and $\eta_2$ (shown as black dots).
	}
	\label{figure:Oseen3DCavity:residual-norms}
\end{figure}
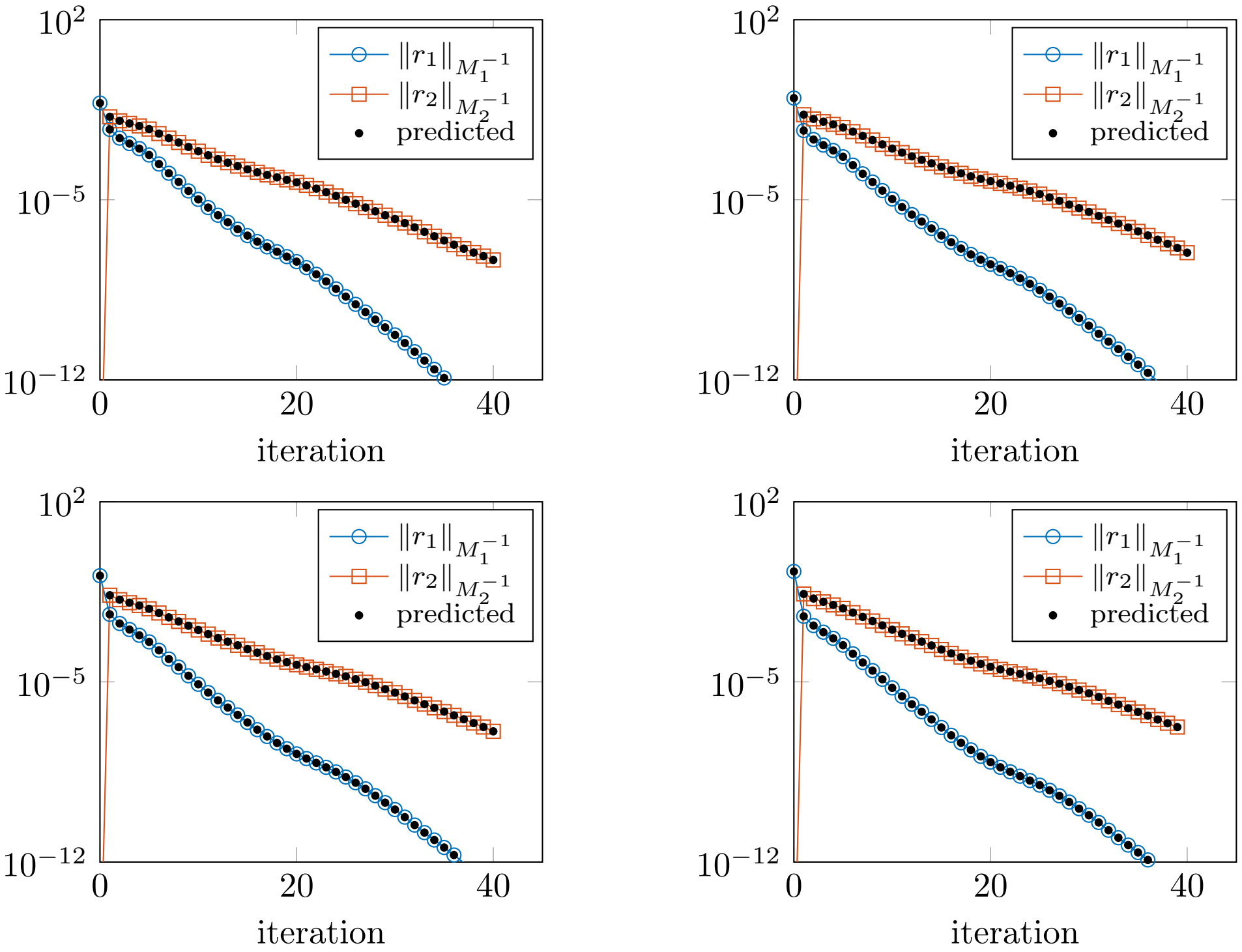

We invoke canonical \gmres (\cref{algorithm:subgmres}) as $\GMRES{A}{P^{-1}}{M^{-1}}{\aq{b}}{\pq{x_0}}$ with the dimensionally consistent $P$ and $M$ as well as the initial guess~$\pq{x_0}$ introduced above.
\Cref{figure:Oseen3DCavity:residual-norms} shows the evolution of the $\norm{\,\cdot\,}_{M_1^{-1}}$-norm of the first residual subvector representing the balance of force density \eqref{eq:Oseen:1}, as well as the $\norm{\,\cdot\,}_{M_2^{-1}}$-norm of the second residual subvector representing the incompressibility condition \eqref{eq:Oseen:2}.
We show results on five mesh levels obtained by uniform refinement of the initial mesh, with the number of unknowns listed in \cref{table:Oseen3DCavity:discretization-levels}.
The tables report all five, while the figures show the four finest, so as to keep the $2 \times 2$ layout: the level omitted there is the coarsest, the only one whose mesh P\'eclet number \eqref{eq:mesh-Peclet} below reaches $2.5$ and thus the only one in the oscillatory regime; on the second level it is already down to $1.3$.
We employ \eqref{eq:stopping_criterion_subgmres:residual:3} as stopping criterion with $\RTOL = 10^{-6}$ and $\ATOL = \infty$ and observe the expected mesh-independent convergence to this tolerance in a maximum of $40$~iterations.
Since run-times are not our primary concern here, the preconditioner~$P$ is applied using a direct solver.
In practice, effective approximations of the action of $P^{-1}$ are available, such as domain decomposition or multigrid methods for the $A_0$ block, and diagonal mass lumping for the $S$ block.
The same holds for the linear system solves with~$M_1$ and $M_2$ required throughout the Arnoldi process.

\subsubsection{Comparison with Standard Residual Norm}
\label{subsubsection:numerical-experiments:Oseen:standard}

For comparison, we also invoke canonical \gmres as $\GMRES{A}{P^{-1}}{\idmatrix}{\aq{b}}{\pq{x_0}}$ with $P$ as above but $M = \idmatrix$ so that it emulates a standard implementation of right-preconditioned \gmres, where users do not get to choose the norm for residual measurements.
We therefore build the Arnoldi basis of the dual Krylov subspaces $\krylov{k}{A \, P^{-1}}{\aq{r_0}}$ to be orthonormal with respect to the standard inner product, and also measure the residual vector norms in the sense of the standard inner product.
Again, we start from the same initial guess~$\pq{x_0}$.
While the same Krylov subspaces are being generated as in the previous experiment, the minimizing iterates within that subspace are different.

\begin{figure}[htb]
	\centering
	\begin{tikzpicture}
		\begin{semilogyaxis}[
			width = 0.48\linewidth,
			xlabel = {iteration},
			xmin = 0, xmax = 45,
			ymin = 1e-12, ymax = 1e2,
		]
			\addplot[matlabblue, mark = o]
				table[x = iter, y = trueNormR1, col sep = comma]
				{src/results/Oseen3DCavity_02_history_standard.csv};
			\addlegendentry{$\norm{r_1}_{\idmatrix}$}
			\addplot[matlaborange, mark = square]
				table[x = iter, y = trueNormR2, col sep = comma]
				{src/results/Oseen3DCavity_02_history_standard.csv};
			\addlegendentry{$\norm{r_2}_{\idmatrix}$}
			\addplot[black, only marks, mark = *, mark size = 1pt]
				table[x = iter, y = normR1, col sep = comma]
				{src/results/Oseen3DCavity_02_history_standard.csv};
			\addlegendentry{predicted}
			\addplot[black, only marks, mark = *, mark size = 1pt, forget plot]
				table[x = iter, y = normR2, col sep = comma]
				{src/results/Oseen3DCavity_02_history_standard.csv};
		\end{semilogyaxis}
	\end{tikzpicture}
	\hfill
	\begin{tikzpicture}
		\begin{semilogyaxis}[
			width = 0.48\linewidth,
			xlabel = {iteration},
			xmin = 0, xmax = 45,
			ymin = 1e-12, ymax = 1e2,
		]
			\addplot[matlabblue, mark = o]
				table[x = iter, y = trueNormR1, col sep = comma]
				{src/results/Oseen3DCavity_03_history_standard.csv};
			\addlegendentry{$\norm{r_1}_{\idmatrix}$}
			\addplot[matlaborange, mark = square]
				table[x = iter, y = trueNormR2, col sep = comma]
				{src/results/Oseen3DCavity_03_history_standard.csv};
			\addlegendentry{$\norm{r_2}_{\idmatrix}$}
			\addplot[black, only marks, mark = *, mark size = 1pt]
				table[x = iter, y = normR1, col sep = comma]
				{src/results/Oseen3DCavity_03_history_standard.csv};
			\addlegendentry{predicted}
			\addplot[black, only marks, mark = *, mark size = 1pt, forget plot]
				table[x = iter, y = normR2, col sep = comma]
				{src/results/Oseen3DCavity_03_history_standard.csv};
		\end{semilogyaxis}
	\end{tikzpicture}
	\\
	\begin{tikzpicture}
		\begin{semilogyaxis}[
			width = 0.48\linewidth,
			xlabel = {iteration},
			xmin = 0, xmax = 45,
			ymin = 1e-12, ymax = 1e2,
		]
			\addplot[matlabblue, mark = o]
				table[x = iter, y = trueNormR1, col sep = comma]
				{src/results/Oseen3DCavity_04_history_standard.csv};
			\addlegendentry{$\norm{r_1}_{\idmatrix}$}
			\addplot[matlaborange, mark = square]
				table[x = iter, y = trueNormR2, col sep = comma]
				{src/results/Oseen3DCavity_04_history_standard.csv};
			\addlegendentry{$\norm{r_2}_{\idmatrix}$}
			\addplot[black, only marks, mark = *, mark size = 1pt]
				table[x = iter, y = normR1, col sep = comma]
				{src/results/Oseen3DCavity_04_history_standard.csv};
			\addlegendentry{predicted}
			\addplot[black, only marks, mark = *, mark size = 1pt, forget plot]
				table[x = iter, y = normR2, col sep = comma]
				{src/results/Oseen3DCavity_04_history_standard.csv};
		\end{semilogyaxis}
	\end{tikzpicture}
	\hfill
	\begin{tikzpicture}
		\begin{semilogyaxis}[
			width = 0.48\linewidth,
			xlabel = {iteration},
			xmin = 0, xmax = 45,
			ymin = 1e-12, ymax = 1e2,
		]
			\addplot[matlabblue, mark = o]
				table[x = iter, y = trueNormR1, col sep = comma]
				{src/results/Oseen3DCavity_05_history_standard.csv};
			\addlegendentry{$\norm{r_1}_{\idmatrix}$}
			\addplot[matlaborange, mark = square]
				table[x = iter, y = trueNormR2, col sep = comma]
				{src/results/Oseen3DCavity_05_history_standard.csv};
			\addlegendentry{$\norm{r_2}_{\idmatrix}$}
			\addplot[black, only marks, mark = *, mark size = 1pt]
				table[x = iter, y = normR1, col sep = comma]
				{src/results/Oseen3DCavity_05_history_standard.csv};
			\addlegendentry{predicted}
			\addplot[black, only marks, mark = *, mark size = 1pt, forget plot]
				table[x = iter, y = normR2, col sep = comma]
				{src/results/Oseen3DCavity_05_history_standard.csv};
		\end{semilogyaxis}
	\end{tikzpicture}
	\caption{%
		Standard norms of the residual subvectors for $\GMRES{A}{P^{-1}}{\idmatrix}{\aq{b}}{\pq{x_0}}$ running on the 3D Oseen cavity problem (\cref{subsection:numerical-experiments:Oseen}) on discretization levels~$2$ to~$5$ shown in \cref{table:Oseen3DCavity:discretization-levels}; compare \cref{figure:Oseen3DCavity:residual-norms}.
	}
	\label{figure:Oseen3DCavity:residual-norms:standard}
\end{figure}
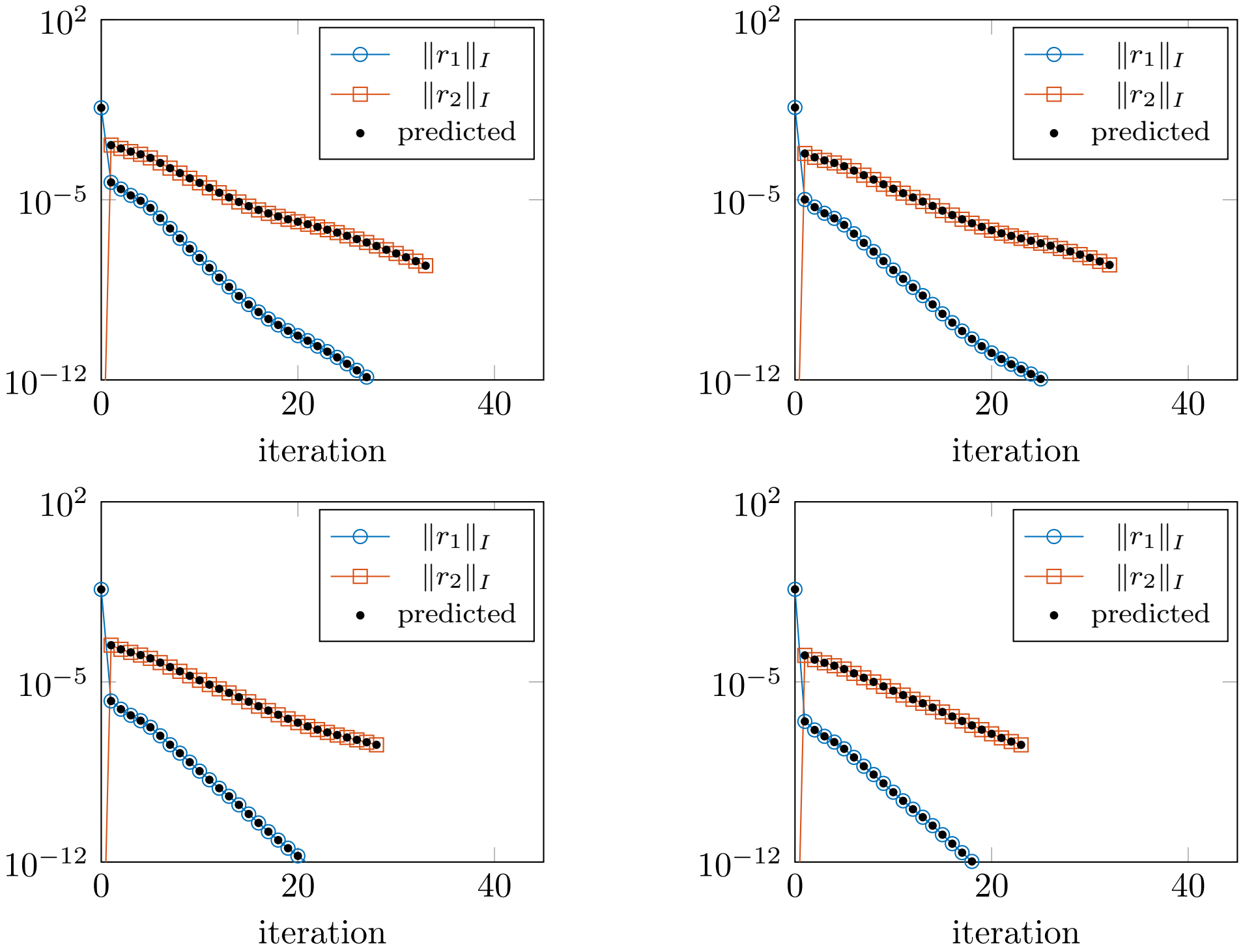

Employing again the stopping criterion \eqref{eq:stopping_criterion_subgmres:residual:3} with $\RTOL = 10^{-6}$ and $\ATOL = \infty$, this time with $M_1 = M_2 = \idmatrix$, we expect the non-physical measurement of the residual norms might lead to mesh-dependent iteration counts.
As \cref{figure:Oseen3DCavity:residual-norms:standard} shows, this is indeed the case.
For the problem at hand, stopping on the standard norm of the residual vectors leads to a systematic undersolving of the problem compared to the physically meaningful $M^{-1}$-norm.
This is due to the quotient $\overline{C} / \underline{C}$ of the constants in the norm equivalence relation
\begin{equation*}
	\underline{C} \, \norm{\aq{r}}_{M^{-1}}
	\le
	\norm{\aq{r}}_{\idmatrix}
	\le
	\overline{C} \, \norm{\aq{r}}_{M^{-1}}
\end{equation*}
growing unboundedly with refined discretizations of the $V \times Q$ space and its dual.
These equivalence constants can likewise be obtained as $\underline{C}^2 = \lambdamin(M)$ and $\overline{C}^2 = \lambdamax(M)$.
Since $M$ is block-diagonal, we can address the two blocks separately.
We know from standard condition number estimates for finite element discretizations that $\underline{C}^2 \sim h^3$ and $\overline{C}^2 \sim h$ hold for the $P_2$-vector Laplacian block $M_1$ on quasi-uniform mesh families in 3D with mesh size~$h$; see for instance \cite[Remark~1.35]{ElmanSilvesterWathen:2014:1}.
For the $P_1$-pressure mass matrix block $M_2$, we have $\underline{C}^2 \sim \overline{C}^2 \sim h^3$; see \cite{Wathen:1987:1}.
Consequently, $\overline{C}/\underline{C}$ grows as $h^{1/2-3/2} = h^{-1}$ asymptotically with decreasing mesh size~$h$.

Notice that the constants $\overline{C}$ and $\underline{C}$ can be obtained as the extremal values of the generalized Rayleigh quotient
\begin{equation}
	\label{eq:equivalence-constants}
	\underline{C}^{2}
	\le
	\frac{\norm{\aq{r}}_{\idmatrix}^2}{\norm{\aq{r}}_{M^{-1}}^2}
	\le
	\overline{C}^{2}
	.
\end{equation}
For our present discussion, we are interested in the equivalence constants $\overline{c}_k$ and $\underline{c}_k$ when $\aq{r} \in \antiDualSpace{X}$ in \eqref{eq:equivalence-constants} is restricted to the dual Krylov subspaces $\krylov{k}{A \, P^{-1}}{\aq{r_0}}$ occurring throughout the \gmres iterations before the stopping criterion is satisfied.
As extremal values of the same quotient over a subspace, they satisfy $\underline{C} \le \underline{c}_k \le \overline{c}_k \le \overline{C}$.
These constants can be expressed through the Rayleigh quotient
\begin{equation}
	\label{eq:equivalence-constants:on-krylov-subspace}
	\underline{c}_k^{2}
	\le
	\frac{\norm{\aq{V_k} \, \vy}_{\idmatrix}^2}{\norm{\aq{V_k} \, \vy}_{M^{-1}}^2}
	=
	\frac{\vy^{\,\transp} \aqsup{V_k}{\transp} \aqsup{V_k}{\vphantom{\transp}} \, \vy}{\vy^{\,\transp} \aqsup{V_k}{\transp} M^{-1} \aqsup{V_k}{\vphantom{-1}} \, \vy}
	=
	\frac{\vy^{\,\transp} \aqsup{V_k}{\transp} \aqsup{V_k}{\vphantom{\transp}} \, \vy}{\vy^{\,\transp} \vy}
	\le
	\overline{c}_k^{2}
	,
\end{equation}
where we took into account that in the present problem, the spaces and matrices are real.
Since the columns of $\aq{V_k}$ are $M^{-1}$-orthonormal, this quotient's extremal values are given by the smallest and largest eigenvalues of $\aqsup{V_k}{\transp} \aqsup{V_k}{\vphantom{\transp}} \in \R^{k \times k}$.

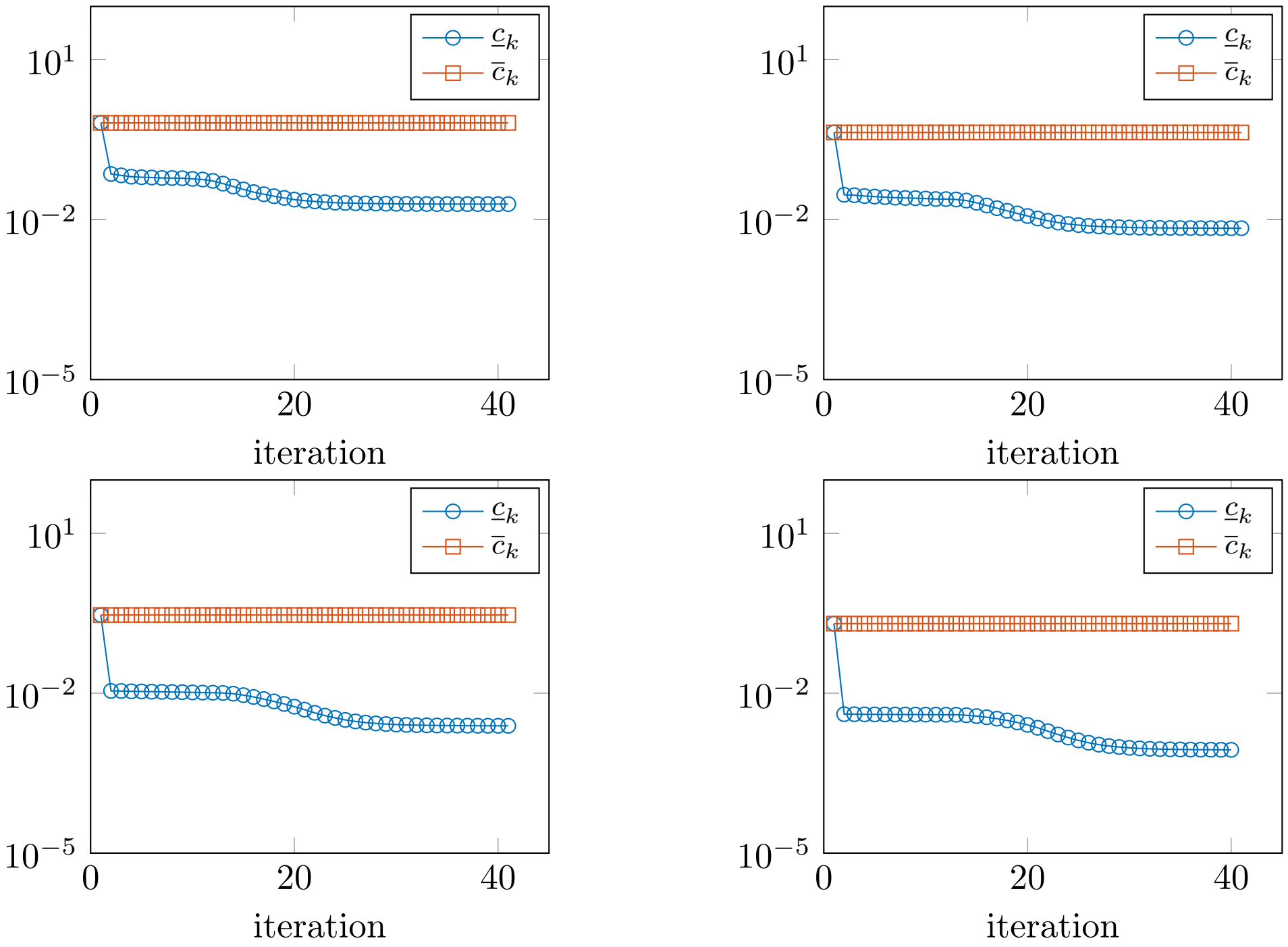
\begin{figure}[htb]
	\centering
	\begin{tikzpicture}
		\begin{semilogyaxis}[
			width = 0.48\linewidth,
			xlabel = {iteration},
			xmin = 0, xmax = 45,
			ymin = 1e-5, ymax = 100,
		]
			\addplot[matlabblue, mark = o]
				table[x = iter, y = c, col sep = comma]
				{src/results/Oseen3DCavity_02_equivalence.csv};
			\addlegendentry{$\underline{c}_k$}
			\addplot[matlaborange, mark = square]
				table[x = iter, y = C, col sep = comma]
				{src/results/Oseen3DCavity_02_equivalence.csv};
			\addlegendentry{$\overline{c}_k$}
		\end{semilogyaxis}
	\end{tikzpicture}
	\hfill
	\begin{tikzpicture}
		\begin{semilogyaxis}[
			width = 0.48\linewidth,
			xlabel = {iteration},
			xmin = 0, xmax = 45,
			ymin = 1e-5, ymax = 100,
		]
			\addplot[matlabblue, mark = o]
				table[x = iter, y = c, col sep = comma]
				{src/results/Oseen3DCavity_03_equivalence.csv};
			\addlegendentry{$\underline{c}_k$}
			\addplot[matlaborange, mark = square]
				table[x = iter, y = C, col sep = comma]
				{src/results/Oseen3DCavity_03_equivalence.csv};
			\addlegendentry{$\overline{c}_k$}
		\end{semilogyaxis}
	\end{tikzpicture}
	\\
	\begin{tikzpicture}
		\begin{semilogyaxis}[
			width = 0.48\linewidth,
			xlabel = {iteration},
			xmin = 0, xmax = 45,
			ymin = 1e-5, ymax = 100,
		]
			\addplot[matlabblue, mark = o]
				table[x = iter, y = c, col sep = comma]
				{src/results/Oseen3DCavity_04_equivalence.csv};
			\addlegendentry{$\underline{c}_k$}
			\addplot[matlaborange, mark = square]
				table[x = iter, y = C, col sep = comma]
				{src/results/Oseen3DCavity_04_equivalence.csv};
			\addlegendentry{$\overline{c}_k$}
		\end{semilogyaxis}
	\end{tikzpicture}
	\hfill
	\begin{tikzpicture}
		\begin{semilogyaxis}[
			width = 0.48\linewidth,
			xlabel = {iteration},
			xmin = 0, xmax = 45,
			ymin = 1e-5, ymax = 100,
		]
			\addplot[matlabblue, mark = o]
				table[x = iter, y = c, col sep = comma]
				{src/results/Oseen3DCavity_05_equivalence.csv};
			\addlegendentry{$\underline{c}_k$}
			\addplot[matlaborange, mark = square]
				table[x = iter, y = C, col sep = comma]
				{src/results/Oseen3DCavity_05_equivalence.csv};
			\addlegendentry{$\overline{c}_k$}
		\end{semilogyaxis}
	\end{tikzpicture}
	\caption{%
		Equivalence constants $\overline{c}_k$ and $\underline{c}_k$ observed on the dual Krylov subspaces $\krylov{k}{A \, P^{-1}}{\aq{r_0}}$, see \eqref{eq:equivalence-constants:on-krylov-subspace}, over the course of \gmres iterations for the 3D Oseen cavity problem across discretization levels~$2$ to~$5$ shown in \cref{table:Oseen3DCavity:discretization-levels}.
	}
	\label{figure:Oseen3DCavity:equivalence-constants}
\end{figure}

\Cref{figure:Oseen3DCavity:equivalence-constants} shows the evolution of the equivalence constants $\underline{c}_k$ and $\overline{c}_k$ over the course of \gmres iterations.
As predicted by the interlacing theorem \cite[Theorem~8.1.7]{GolubVanLoan:1993:1}, these values grow apart monotonically with increasing~$k$.
The values $\underline{c}$ and $\overline{c}$ at the final iterate are summarized in \cref{table:Oseen3DCavity:equivalence-constants}.
They clearly show the growth of the quotient $\overline{c}/\underline{c}$ with refined discretizations, which explains the premature stopping behavior observed in \cref{figure:Oseen3DCavity:residual-norms:standard} when the standard norm is used to measure the residual, as is the case for most implementations of \gmres.

The two blocks of~$M$ explain how this growth comes about.
The lower constant $\underline{c}$ is governed by the pressure mass matrix~$M_2$ on every level and shrinks by a factor of $2^{-3/2} \approx 0.35$ per refinement, in agreement with $\underline{C} \sim h^{3/2}$ as predicted above.
The upper constant $\overline{c}$ decays by factors approaching $0.71 \approx 2^{-1/2}$, governed by the vector Laplacian block~$M_1$.
The quotient $\overline{c}/\underline{c}$ therefore grows by factors approaching~$2$ from one level to the next, as implied by the rate $h^{-1}$ predicted above.
Since $M_1$ scales with~$\mu$ and $M_2$ with~$\mu^{-1}$, this division of roles depends on the viscosity: for smaller viscosities, the pressure block governs $\overline{c}$ as well on the coarse levels, and the quotient grows more slowly there; see \cref{table:Oseen3DCavity:parameter-robustness:equivalence}.

The implications of measuring in the wrong norm are visible in the iteration counts of \cref{figure:Oseen3DCavity:residual-norms,figure:Oseen3DCavity:residual-norms:standard} and in the accuracy attained.
Both \gmres runs use the same preconditioner and initial guess, so their iterates are drawn from the same Krylov subspaces, but they differ in whether the $M^{-1}$-norm or the standard norm of the residual are minimized.
Minimizing and measuring the residual in the $M^{-1}$-norm, which is natural for the problem, \gmres consistently takes between $37$ and $40$ iterations on every level.
In the standard norm, however, it stops increasingly earlier as the mesh is refined, after only $28$ and $23$ iterations on levels~$4$ and~$5$.
As the growth of $\overline{c}/\underline{c}$ shows, the standard norm of the residual vector becomes increasingly meaningless as the mesh is refined, and stopping on it is premature.
On levels~$4$ and~$5$, it leaves $\norm{\aq{r_k}}_{M^{-1}}$ at least $50$ and $100$ times larger than the residual accepted when stopping on the $M^{-1}$-norm.

\begin{table}[htb]
	\centering
	\begin{tabular}{c
			S[scientific-notation=true, retain-zero-exponent=true,
			round-mode=places, round-precision=2, table-format=1.2e-1]
			S[scientific-notation=true, retain-zero-exponent=true,
			round-mode=places, round-precision=2, table-format=1.2e-1]
			S[round-mode=places, round-precision=1,
			group-digits=none, table-format=2.1]
		}
		\toprule
		{Level}
		& {$\overline{c}$}
		& {$\underline{c}$}
		& {$\overline{c}/\underline{c}$}
		\\
		\midrule
		1 & \OseenUpperI   & \OseenLowerI   & \OseenRatioI
		\\
		2 & \OseenUpperII  & \OseenLowerII  & \OseenRatioII
		\\
		3 & \OseenUpperIII & \OseenLowerIII & \OseenRatioIII
		\\
		4 & \OseenUpperIV  & \OseenLowerIV  & \OseenRatioIV
		\\
		5 & \OseenUpperV   & \OseenLowerV   & \OseenRatioV
		\\
		\bottomrule
	\end{tabular}
	\caption{%
		Equivalence constants $\overline{c}$ and $\underline{c}$ observed on the dual Krylov subspace spanned by the columns of~$\aq{V_k}$ at the final \gmres iteration, see \eqref{eq:equivalence-constants:on-krylov-subspace}, and their ratio, for $\GMRES{A}{P^{-1}}{M^{-1}}{\aq{b}}{\pq{x_0}}$ on the 3D Oseen cavity problem across the five discretization levels shown in \cref{table:Oseen3DCavity:discretization-levels}.
	}%
	\label{table:Oseen3DCavity:equivalence-constants}
\end{table}

\subsubsection{Parameter Robustness}
\label{subsection:numerical-experiments:Oseen:parameter-robustness}

The Oseen problem \eqref{eq:Oseen} carries two physical constants, the dynamic viscosity~$\mu$ and the density~$\rho$, and \cref{subsection:dimensional-consistency} conjectures that a dimensionally consistent choice of~$P$ and~$M$ renders the iteration insensitive to them.
We test this by repeating the experiment of \cref{subsection:numerical-experiments:Oseen} over a grid of values, four values spanning three decades in each constant, the nominal values among them, on the three coarsest mesh levels of \cref{table:Oseen3DCavity:discretization-levels}.
Everything else is as in \cref{subsubsection:numerical-experiments:Oseen:proper} or \cref{subsubsection:numerical-experiments:Oseen:standard}, respectively.

Before turning to the results, one caveat about the range.
The relative strength of convection is measured on a given mesh by the mesh P\'eclet number
\begin{equation}
	\label{eq:mesh-Peclet}
	\Pe_h
	=
	\frac{\rho \, \abs{U} \, h}{2 \, \mu}
	,
\end{equation}
where $h$ denotes the mesh size.
For the quadratic velocity elements used here, the Galerkin discretization of \eqref{eq:Oseen} resolves the flow as long as $\Pe_h$ does not exceed about~$2$.
With the mean magnitude $\abs{U} \approx \SI{0.011}{\meter\per\second}$ of the convective field, this holds on levels~1 to~3 for all pairs $(\rho, \mu)$ in \crefrange{table:Oseen3DCavity:parameter-robustness:proper}{table:Oseen3DCavity:parameter-robustness:equivalence} except on level~1 for $\rho/\mu \approx \SI{890}{\second\per\meter\squared}$, which includes the values of \cref{subsubsection:numerical-experiments:Oseen:problem-setting}, and on all three levels in the convection-dominated corner $\rho/\mu \approx \SI{8900}{\second\per\meter\squared}$.
We nevertheless report those cells: the linear systems exist and are solved, and the question at issue --- whether the \emph{measurement} of the residual is robust --- is one of linear algebra, which does not require the discretization to be physically faithful.
Where the flow is no longer resolved, the counts should be read as statements about the linear systems and not about the fluid.

\begin{table}[htb]
	\centering
	\begin{tabular}{lcccc}
		\toprule
		& \multicolumn{4}{c}{$\mu$ in $\si{\newton\second\per\meter\squared}$}
		\\
		\cmidrule(lr){2-5}
		$\rho$ in $\si{\kilogram\per\meter\cubed}$ & $\num{141}$ & $\num{14.1}$ & $\num{1.41}$ & $\num{0.141}$
		\\
		\midrule
		$\num{1.26}$ & $(25, 23, 23)$ & $(25, 23, 23)$ & $(25, 23, 23)$ & $(25, 23, 23)$
		\\
		$\num{12.6}$ & $(25, 23, 23)$ & $(25, 23, 23)$ & $(25, 23, 23)$ & $(26, 24, 24)$
		\\
		$\num{126}$ & $(25, 23, 23)$ & $(25, 23, 23)$ & $(26, 24, 24)$ & $(37, 40, 40)$
		\\
		$\num{1260}$ & $(25, 23, 23)$ & $(26, 24, 24)$ & $(37, 40, 40)$ & $(80, 180, 271)$
		\\
		\bottomrule
	\end{tabular}
	\caption{%
		Iteration counts of $\GMRES{A}{P^{-1}}{M^{-1}}{\aq{b}}{\pq{x_0}}$ on the 3D Oseen cavity problem (\cref{subsection:numerical-experiments:Oseen}) over the viscosity~$\mu$ and the density~$\rho$.
		Each cell holds the counts on mesh levels~1, 2 and~3 of \cref{table:Oseen3DCavity:discretization-levels}.
		The nominal values of \cref{subsubsection:numerical-experiments:Oseen:problem-setting} are those of the bottom row and third column.
	}
	\label{table:Oseen3DCavity:parameter-robustness:proper}
\end{table}

\begin{table}[htb]
	\centering
	\begin{tabular}{lcccc}
		\toprule
		& \multicolumn{4}{c}{$\mu$ in $\si{\newton\second\per\meter\squared}$}
		\\
		\cmidrule(lr){2-5}
		$\rho$ in $\si{\kilogram\per\meter\cubed}$ & $\num{141}$ & $\num{14.1}$ & $\num{1.41}$ & $\num{0.141}$
		\\
		\midrule
		$\num{1.26}$ & $(12, 10, 8)$ & $(16, 15, 13)$ & $(20, 19, 18)$ & $(25, 23, 21)$
		\\
		$\num{12.6}$ & $(12, 10, 8)$ & $(16, 15, 13)$ & $(20, 19, 18)$ & $(26, 24, 22)$
		\\
		$\num{126}$ & $(12, 10, 8)$ & $(16, 15, 13)$ & $(21, 20, 19)$ & $(37, 38, 39)$
		\\
		$\num{1260}$ & $(12, 10, 8)$ & $(17, 16, 14)$ & $(31, 33, 32)$ & $(79, 176, 265)$
		\\
		\bottomrule
	\end{tabular}
	\caption{%
		Iteration counts of the standard variant $\GMRES{A}{P^{-1}}{\idmatrix}{\aq{b}}{\pq{x_0}}$ on the same grid as \cref{table:Oseen3DCavity:parameter-robustness:proper}, differing from it only in the inner product $M = \idmatrix$.
	}
	\label{table:Oseen3DCavity:parameter-robustness:standard}
\end{table}

We observe from \cref{table:Oseen3DCavity:parameter-robustness:proper} that iteration counts are constant along each anti-diagonal, \ie, for a fixed quotient
\begin{equation}
	\label{eq:Oseen-gamma}
	\gamma
	=
	\frac{\rho}{\mu}
	,
\end{equation}
at every mesh level.
Let us argue why this is the case.
The velocity block~$A_0$ of \eqref{eq:building_blocks_Oseen_1} carries $\mu$ on its diffusive term and $\rho$ on its convective one, the remaining blocks $B$ and $B^\transp$ carry neither, and the Schur complement approximation~$S$ of \cref{subsection:numerical-experiments:Oseen} --- which there coincides with~$M_2$ --- together with $M_1$ carries~$\mu$ alone.
Consequently the whole triple $(A, P, M)$ depends on the two constants only through~$\gamma = \rho/\mu$, up to a diagonal scaling of the velocity and pressure components which multiplies $\norm{\aq{r_k}}_{M^{-1}}$ by one and the same factor~$\sqrt{\mu}$ for every~$k$.
A relative stopping criterion divides that factor out, and the iteration count can therefore depend on $\gamma$ alone.

\Cref{table:Oseen3DCavity:parameter-robustness:standard} shows that this is a property of the inner product rather than of the preconditioner.
The two tables come from the same matrices $A$ and the same preconditioner~$P$, and hence from the same Krylov subspaces; they differ only in the norm in which the residual is minimized and measured.
With $M = \idmatrix$, the robustness is lost.
Under the standard norm the counts are not constant along the anti-diagonals, although the systems on each anti-diagonal differ only by the diagonal scaling described above.
The reason is that $\norm{\aq{r_k}}^2$ weights the two residual subvectors differently under the diagonal scaling above, so that no relative criterion can remove the dependence on~$\mu$.
Only the dimensionally consistent norm turns the parameter change into an overall factor.

We stress that \cref{table:Oseen3DCavity:parameter-robustness:proper,table:Oseen3DCavity:parameter-robustness:standard} are not to be compared entry by entry.
Each solve reduces the norm \emph{it} minimizes by the factor $\RTOL$, and reducing $\norm{\aq{r_k}}_{M^{-1}}$ by $10^{-6}$ is a different requirement from reducing $\norm{\aq{r_k}}_\idmatrix$ by the same factor --- the first is meaningful for the problem at hand, in the sense of \cref{subsection:dimensional-consistency}, while the second is not.
What the tables support is the comparison \emph{within} each of them, across the grid.

Finally, the counts are mesh independent only for moderate~$\gamma$; in the convection-dominated corner they grow with refinement.
This is a property of the preconditioner and not of the inner product: the Schur complement approximation $S$ of \cref{subsection:numerical-experiments:Oseen}, the pressure mass matrix scaled by~$\mu^{-1}$, is the one appropriate to the Stokes limit $\gamma \to 0$, and it degrades as convection takes over.
Improving on it is a separate question, addressed by the pressure convection--diffusion and least-squares commutator preconditioners of \cite[Section~9.2]{ElmanSilvesterWathen:2014:1}, and orthogonal to the choice of inner product studied here.

\begin{table}[htb]
	\centering
	{%
		\setlength{\tabcolsep}{4pt}
		\begin{tabular}{lcccc}
			\toprule
			& \multicolumn{4}{c}{$\mu$ in $\si{\newton\second\per\meter\squared}$}
			\\
			\cmidrule(lr){2-5}
			$\rho$ in $\si{\kilogram\per\meter\cubed}$ & $\num{141}$ & $\num{14.1}$ & $\num{1.41}$ & $\num{0.141}$
			\\
			\midrule
			$\num{1.26}$ & \OseenRobRatioCell{1}{1} & \OseenRobRatioCell{1}{2} & \OseenRobRatioCell{1}{3} & \OseenRobRatioCell{1}{4}
			\\
			$\num{12.6}$ & \OseenRobRatioCell{2}{1} & \OseenRobRatioCell{2}{2} & \OseenRobRatioCell{2}{3} & \OseenRobRatioCell{2}{4}
			\\
			$\num{126}$ & \OseenRobRatioCell{3}{1} & \OseenRobRatioCell{3}{2} & \OseenRobRatioCell{3}{3} & \OseenRobRatioCell{3}{4}
			\\
			$\num{1260}$ & \OseenRobRatioCell{4}{1} & \OseenRobRatioCell{4}{2} & \OseenRobRatioCell{4}{3} & \OseenRobRatioCell{4}{4}
			\\
			\bottomrule
		\end{tabular}%
	}
	\caption{%
		Ratio $\overline{c}/\underline{c}$ of the equivalence constants \eqref{eq:equivalence-constants:on-krylov-subspace} on the final dual Krylov subspace, for the same runs as \cref{table:Oseen3DCavity:parameter-robustness:proper}.
		Each cell holds the ratios on mesh levels~1, 2 and~3.
	}
	\label{table:Oseen3DCavity:parameter-robustness:equivalence}
\end{table}

The equivalence constants tell a complementary story.
\Cref{table:Oseen3DCavity:parameter-robustness:equivalence} reports their ratio $\overline{c}/\underline{c}$, the factor by which the standard norm can misjudge the $M^{-1}$-norm on the dual Krylov subspace.
This ratio is governed by the inner product~$M$, which depends on~$\mu$ but not on~$\rho$; accordingly, it changes little with~$\rho$ at fixed~$\mu$, but strongly with~$\mu$.
The reason is that the two diagonal blocks of~$M$ scale as~$\mu$ and~$\mu^{-1}$, so that their magnitudes coincide at one value of the viscosity, on these meshes at about $\mu = \SI{0.1}{\newton\second\per\meter\squared}$.
The ratio $\overline{c}/\underline{c}$ is therefore smallest in the final column of \cref{table:Oseen3DCavity:parameter-robustness:equivalence}.

This adds a second axis to an observation the manuscript has so far made only under mesh refinement.
The standard norm becomes an unreliable proxy for the norm that is meaningful for the problem not merely as the discretization is refined, as \cref{figure:Oseen3DCavity:equivalence-constants} shows, but also as the viscosity departs from the value which balances the two blocks of~$M$.
At the largest viscosity considered the quotient reaches about~$6300$ on level~3, so that a stopping criterion phrased in the standard norm carries correspondingly little information about the quantity one actually cares about.

\subsection{Helmholtz Problem (Complex Arithmetic)}
\label{subsection:numerical-experiments:Helmholtz}

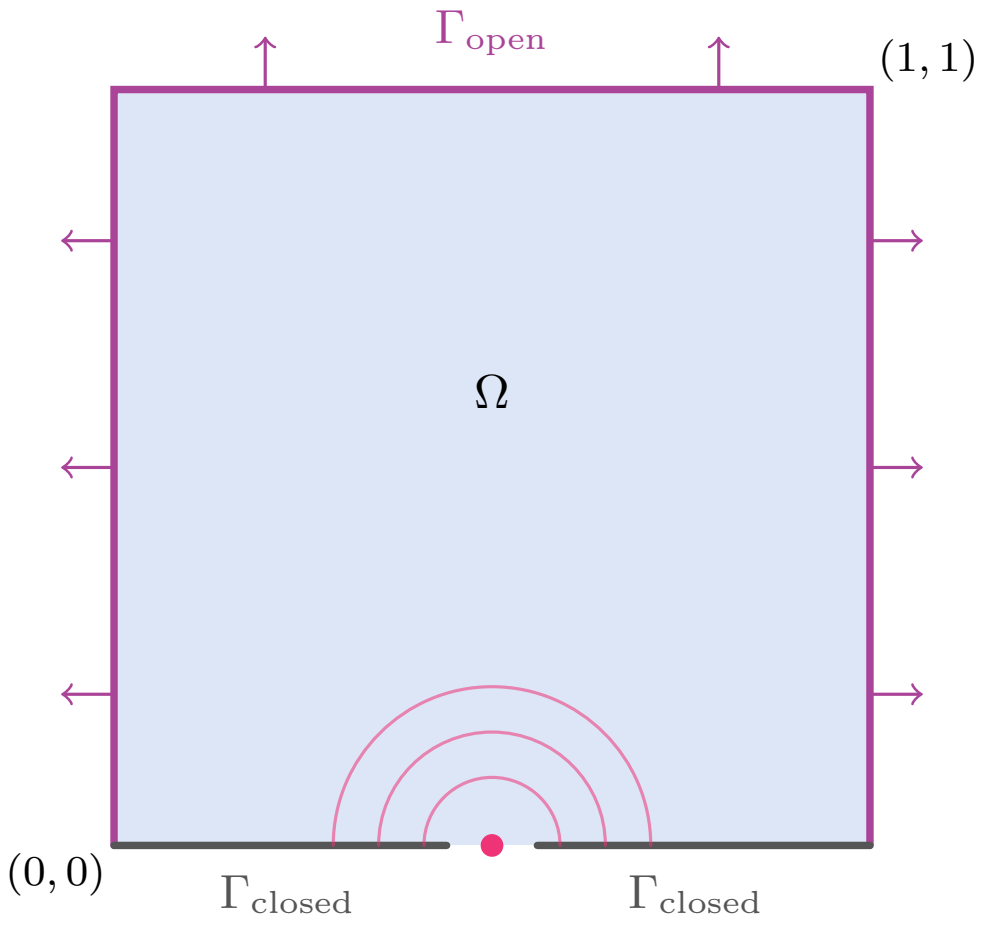
\begin{figure}[htb]
	\centering
	\begin{tikzpicture}[scale = 5, line cap = round, font = \small]
		% Draw the domain.
		\fill[TolPaleBlue!50] (0,0) rectangle (1,1);
		\node at (0.5,0.6) {$\Omega$};

		% Draw the open part of the boundary, which carries the Sommerfeld
		% condition, along with arrows indicating the outgoing waves.
		\draw[TolMutedPurple, line width = 1.4pt] (0,0) -- (0,1) -- (1,1) -- (1,0);
		\foreach \y in {0.2,0.5,0.8}{
			\draw[TolMutedPurple, ->, semithick] (0,\y) -- ++(-0.07,0);
			\draw[TolMutedPurple, ->, semithick] (1,\y) -- ++(0.07,0);
		}
		\foreach \x in {0.2,0.8}{
			\draw[TolMutedPurple, ->, semithick] (\x,1) -- ++(0,0.07);
		}
		\node[TolMutedPurple, above = 3pt] at (0.5,1) {$\Gammaopen$};

		% Draw the closed part of the boundary, which carries the essential
		% condition, as the southern side minus its midpoint.
		\draw[TolDarkGray, line width = 1.4pt] (0,0) -- (0.44,0);
		\draw[TolDarkGray, line width = 1.4pt] (0.56,0) -- (1,0);
		\node[TolDarkGray, below = 2pt] at (0.23,0) {$\Gammaclosed$};
		\node[TolDarkGray, below = 2pt] at (0.77,0) {$\Gammaclosed$};

		% Draw the point source at the midpoint of the southern boundary.
		\foreach \r in {0.09,0.15,0.21}{
			\draw[TolVibrantMagenta, semithick, opacity = 0.55] (0.5,0) ++(0:\r) arc (0:180:\r);
		}
		\fill[TolVibrantMagenta] (0.5,0) circle (0.015);

		% Label the corners of the domain.
		\node[below left = -2pt] at (0,0) {\footnotesize$(0,0)$};
		\node[above right = -2pt] at (1,1) {\footnotesize$(1,1)$};
	\end{tikzpicture}
	\caption{%
		The domain $\Omega = (0,1)^2$ of the 2D Helmholtz problem \eqref{eq:Helmholtz} and the two parts of its boundary.
		Sommerfeld boundary conditions are imposed on the open boundary $\Gammaopen$ (purple), the union of the western, northern and eastern sides, through which waves leave the domain.
		The essential condition $\pq{u} = 0$ is imposed on the closed boundary $\Gammaclosed$ (gray), the southern side minus its midpoint $(0.5,0)$.
		The point source of unit magnitude is located at that midpoint (magenta).
		The gap drawn around it serves only to make it visible.
	}
	\label{figure:Helmholtz2D:domain}
\end{figure}

Our second example serves to demonstrate the correctness of canonical \gmres for complex-valued problems.
We consider the 2D open domain problem for the Helmholtz equation as described in \cite[Section~6.2]{ErlanggaVuikOosterlee:2004:1}, an equation that also governs time-harmonic electromagnetic waves in two dimensions, for either polarization \cite[p.~666]{ColtonKress:2015:1}.
Its weak formulation can be described as
\begin{equation}
	\label{eq:Helmholtz}
	\int_\Omega \nabla \pq{u} \cdot \nabla \complexconjugate{\pq{v}} \dx
	-
	k^2 \int_\Omega \pq{u} \, \complexconjugate{\pq{v}} \dx
	-
	\iu \, k \, \int_{\mrep{\Gammaopen}{\Omega}} \pq{u} \, \complexconjugate{\pq{v}} \ds
	=
	\complexconjugate{\pq{v}}(0.5, 0)
	\quad
	\text{for all }
	\pq{v}
	\in
	V
	,
\end{equation}
on the domain $\Omega = (0,1)^2$.
The test function is conjugated, so that the left-hand side is a sesquilinear form and the operator~$\cA$ it represents maps into the antidual space, in keeping with \cref{subsection:primal-and-antidual-spaces}.
Since the finite element basis functions are real valued, omitting the conjugation would yield the very same matrix, although the left-hand side would then be a bilinear form and $\cA$ a map into the dual space instead.
The assembled matrix thus does not by itself record which of the two spaces is meant; that is settled by the form it came from, and not by the array of numbers.
The open boundary $\Gammaopen$, on which Sommerfeld boundary conditions are imposed through \eqref{eq:Helmholtz}, is given by the union of the western, eastern and northern boundaries of the square domain.
In strong form, the Sommerfeld radiation condition reads
\begin{math}
	\frac{\partial \pq{u}}{\partial \nu}
	=
	\iu \, k \, \pq{u}
\end{math}
on $\Gammaopen$, where $\nu$ denotes the outward unit normal vector on~$\partial\Omega$.
As a natural boundary condition, it enters the weak form \eqref{eq:Helmholtz} through the boundary integral on the left-hand side of \eqref{eq:Helmholtz}.
Essential boundary conditions $\pq{u} = 0$ are imposed on $\Gammaclosed$, consisting of the southern boundary of the domain minus its midpoint $(0.5, 0)$.
The right-hand side in \eqref{eq:Helmholtz} represents a point source of unit magnitude at that point.
\Cref{figure:Helmholtz2D:domain} illustrates the domain and the two parts of its boundary.

The solution $\pq{u}$ is sought in the space of complex-valued functions
\begin{equation*}
	V
	\coloneqq
	\setDef{\pq{u} \in H^1(\Omega;\C)}{\pq{u} = 0 \text{ on } \Gammaclosed}
	,
\end{equation*}
or rather its discretization by $P_1$ finite element functions on a triangulation of the domain~$\Omega$.
The coarsest triangulation divides~$\Omega$ into $4 \times 4$ congruent squares and each of these into two triangles, and the finer levels arise from it by uniform refinement.
The discretization of \eqref{eq:Helmholtz} gives rise to a system matrix of the form
\begin{equation*}
	A
	=
	K - k^2 M_\Omega - \iu \, k \, M_{\textup{open}}
	\in
	\C^{n \times n}
\end{equation*}
with real matrices $K$, $M_\Omega$ and $M_{\textup{open}}$ corresponding to the three bilinear forms on the left-hand side of \eqref{eq:Helmholtz}.
Notice that we assemble these matrices independently and apply symmetric modifications due to the essential boundary conditions on~$\Gammaclosed$ to $K$, $M_\Omega$ and $M_{\textup{open}}$.
After these boundary conditions are applied, $K$ contains some rows and columns from an identity matrix, while in $M_\Omega$ and $M_{\textup{open}}$ the same rows and columns are set to zero.

As preconditioner, we follow \cite{ErlanggaVuikOosterlee:2004:1} and use a complex-shifted Laplacian preconditioner of the form
\begin{equation*}
	P
	=
	K + (\alpha + \iu \, \beta) \, k^2 M_\Omega - \iu \, k \, M_{\textup{open}}
	.
\end{equation*}
Finally, we employ the inner product $M$ given by
\begin{equation*}
	M
	=
	K + k^2 M_\Omega
\end{equation*}
as in \cite{GrahamSpenceVainikko:2017:1}, whose inverse serves to measure the residual norm and to orthonormalize the basis of the dual Krylov subspaces $\krylov{k}{A \, P^{-1}}{\aq{r_0}}$.

\begin{figure}[htb]
	\centering
	\begin{tikzpicture}
		\begin{semilogyaxis}[
			width = 0.48\linewidth,
			xlabel = {iteration},
			xmin = 0, xmax = 85,
			ymin = 1e-7, ymax = 1e1,
			legend style = {font = \tiny, at = {(0.98,0.98)}, anchor = north east, legend columns = 2, draw = none, fill = none},
		]
			\addplot[TolBrightBlue]
				table[x = iter, y = trueNorm, col sep = comma]
				{src/results/Helmholtz2D_01_history.csv};
			\addlegendentry{level~1}
			\addplot[TolBrightCyan]
				table[x = iter, y = trueNorm, col sep = comma]
				{src/results/Helmholtz2D_02_history.csv};
			\addlegendentry{level~2}
			\addplot[TolBrightGreen]
				table[x = iter, y = trueNorm, col sep = comma]
				{src/results/Helmholtz2D_03_history.csv};
			\addlegendentry{level~3}
			\addplot[TolBrightYellow]
				table[x = iter, y = trueNorm, col sep = comma]
				{src/results/Helmholtz2D_04_history.csv};
			\addlegendentry{level~4}
			\addplot[TolBrightRed]
				table[x = iter, y = trueNorm, col sep = comma]
				{src/results/Helmholtz2D_05_history.csv};
			\addlegendentry{level~5}
			\addplot[TolBrightPurple]
				table[x = iter, y = trueNorm, col sep = comma]
				{src/results/Helmholtz2D_06_history.csv};
			\addlegendentry{level~6}
			\addplot[black]
				table[x = iter, y = trueNorm, col sep = comma]
				{src/results/Helmholtz2D_07_history.csv};
			\addlegendentry{level~7}
		\end{semilogyaxis}
	\end{tikzpicture}
	\hfill
	\begin{tikzpicture}
		\begin{semilogyaxis}[
			width = 0.48\linewidth,
			xlabel = {iteration},
			xmin = 0, xmax = 85,
			ymin = 1e-7, ymax = 1e1,
		]
			\addplot[TolBrightBlue]
				table[x = iter, y = trueNorm, col sep = comma]
				{src/results/Helmholtz2D_01_history_standard.csv};
			\addplot[TolBrightCyan]
				table[x = iter, y = trueNorm, col sep = comma]
				{src/results/Helmholtz2D_02_history_standard.csv};
			\addplot[TolBrightGreen]
				table[x = iter, y = trueNorm, col sep = comma]
				{src/results/Helmholtz2D_03_history_standard.csv};
			\addplot[TolBrightYellow]
				table[x = iter, y = trueNorm, col sep = comma]
				{src/results/Helmholtz2D_04_history_standard.csv};
			\addplot[TolBrightRed]
				table[x = iter, y = trueNorm, col sep = comma]
				{src/results/Helmholtz2D_05_history_standard.csv};
			\addplot[TolBrightPurple]
				table[x = iter, y = trueNorm, col sep = comma]
				{src/results/Helmholtz2D_06_history_standard.csv};
			\addplot[black]
				table[x = iter, y = trueNorm, col sep = comma]
				{src/results/Helmholtz2D_07_history_standard.csv};
		\end{semilogyaxis}
	\end{tikzpicture}
	\caption{%
		Convergence of $\GMRES{A}{P^{-1}}{M^{-1}}{\aq{b}}{\pq{x_0}}$ (left) and of the standard variant $\GMRES{A}{P^{-1}}{\idmatrix}{\aq{b}}{\pq{x_0}}$ (right) on the 2D Helmholtz problem (\cref{subsection:numerical-experiments:Helmholtz}), for the seven discretization levels of \cref{table:Helmholtz2D:discretization-levels}.
		Shown is the residual norm each variant minimizes, \ie, $\norm{\aq{r_k}}_{M^{-1}}$ on the left and $\norm{\aq{r_k}}_\idmatrix$ on the right; the two are therefore not directly comparable, and it is the behavior across levels within each panel that matters.
		The iteration count levels off under refinement in both cases.
		The curve for level~1 leaves the axis at its last point: with only $25$ unknowns the Krylov subspace has by then almost exhausted the space, so the iteration terminates essentially exactly and the residual falls to the level of roundoff.
		On the remaining levels the curves end at the stopping tolerance.
	}
	\label{figure:Helmholtz2D:residual-norms}
\end{figure}
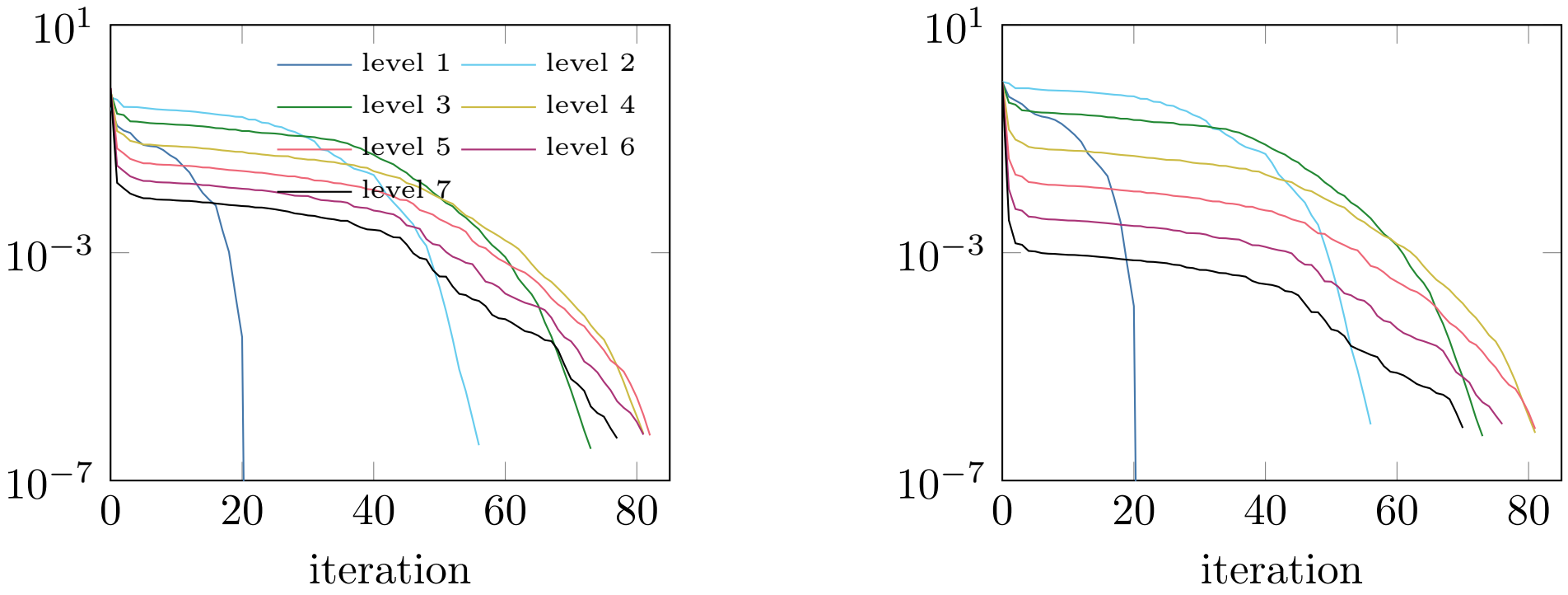

\begin{figure}[htb]
	\centering
	\includegraphics[width = 0.48\linewidth]{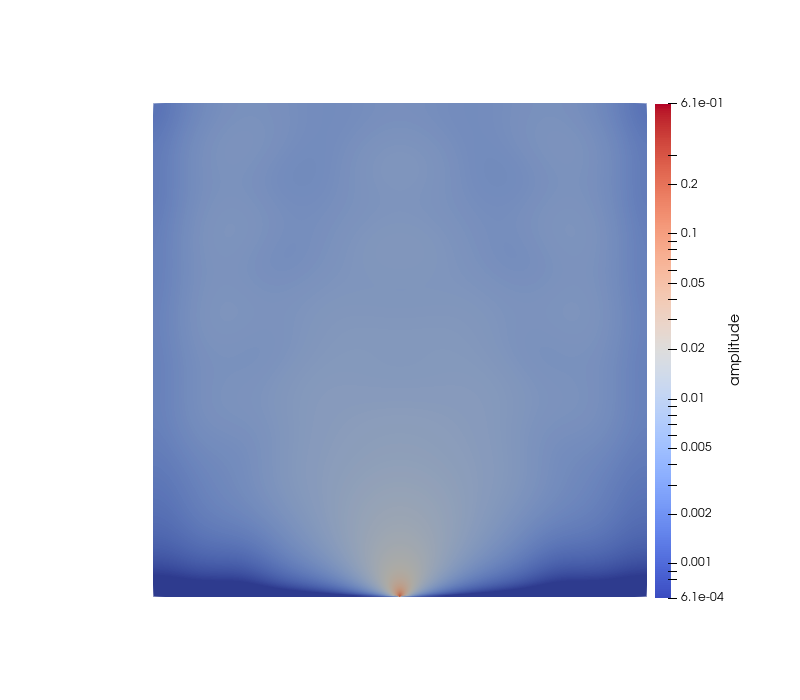}
	\hfill
	\includegraphics[width = 0.48\linewidth]{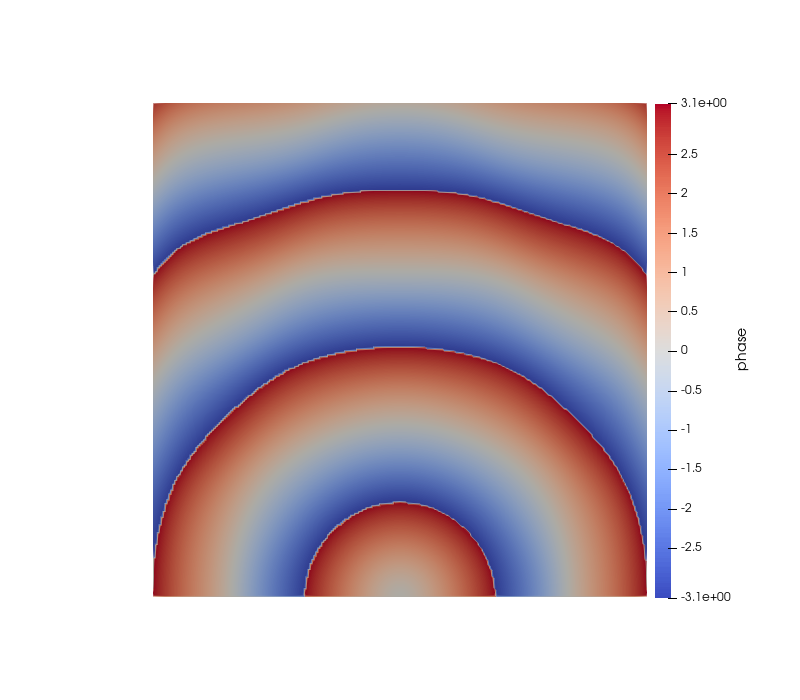}
	\caption{%
		Amplitude (left, logarithmic color scale) and phase (right) of the solution $\pq{u}$ to the 2D Helmholtz problem \eqref{eq:Helmholtz} on the finest mesh (level~7).
		The point source is located at the midpoint $(0.5, 0)$ of the southern boundary.
	}
	\label{figure:Helmholtz2D:solution}
\end{figure}

We use $k = 20$ for the wave number and $(\alpha,\beta) = (0,1)$ as parameters for the preconditioner.
The essential boundary condition on~$\Gammaclosed$ being homogeneous here, the initial guess of \cref{subsubsection:numerical-experiments:Oseen:initial-guess} reduces to $\pq{x_0} = 0$, which is what we use.
As for the previous problem, we employ the stopping criterion \eqref{eq:stopping_criterion_subgmres:residual:3} with $\RTOL = 10^{-6}$ and $\ATOL = \infty$ and observe convergence to this tolerance within at most $82$~iterations, with the count leveling off under refinement; see \cref{figure:Helmholtz2D:residual-norms}.
As a reference, \cref{figure:Helmholtz2D:solution} shows the amplitude and phase of the solution $\pq{u}$ on the finest mesh level considered.

We report in \cref{table:Helmholtz2D:discretization-levels} the equivalence constants $\overline{c}$ and $\underline{c}$ observed on the dual Krylov subspace spanned by the columns of~$\aq{V_k}$ at the final \gmres iteration, in this complex setting satisfying
\begin{equation}
	\label{eq:equivalence-constants:on-krylov-subspace:Helmholtz}
	\underline{c}^{2}
	\le
	\frac{\norm{\aq{V_k} \, \vy}_{\idmatrix}^2}{\norm{\aq{V_k} \, \vy}_{M^{-1}}^2}
	=
	\frac{\vy^{\,\hermitian} \aqsup{V_k}{\hermitian} \aqsup{V_k}{\vphantom{\hermitian}} \, \vy}{\vy^{\,\hermitian} \vy}
	\le
	\overline{c}^{2}
	.
\end{equation}
The values of $\underline{c}$ and $\overline{c}$ are thus obtained as the square roots of the smallest and largest eigenvalues of $\aqsup{V_k}{\hermitian} \aqsup{V_k}{\vphantom{\hermitian}} \in \C^{k \times k}$.
We also report their ratio across seven discretization levels.
Similarly as in the previous example, the quotient $\overline{c}/\underline{c}$ eventually grows like $h^{-1}$, rendering the standard norm of the residual vectors an increasingly poor choice for the stopping criterion under refinements of the discretizations.
As there, the growth sets in only beyond the coarsest levels: the quotient stays between $2$ and $3$ on the first three of them, and only from level~4 onwards does it settle into a factor of about two per refinement.
Level~4 is also the first on which the mesh resolves the wave, carrying about ten points per wavelength at $k = 20$, against fewer than three on the two coarsest.

\begin{table}[htb]
	\centering
	\begin{tabular}{lr
		S[scientific-notation=true, retain-zero-exponent=true,
		  round-mode=places, round-precision=2, table-format=1.2e-1]
		S[scientific-notation=true, retain-zero-exponent=true,
		  round-mode=places, round-precision=2, table-format=1.2e-1]
		S[round-mode=places, round-precision=1,
		  group-digits=none, table-format=2.1]
	}
		\toprule
		{mesh level} & {$\dim V$}
			& {$\overline{c}$} & {$\underline{c}$} & {$\overline{c}/\underline{c}$} \\
		\midrule
		1 & \num{25}    & \HelmholtzUpperI   & \HelmholtzLowerI   & \HelmholtzRatioI   \\
		2 & \num{81}    & \HelmholtzUpperII  & \HelmholtzLowerII  & \HelmholtzRatioII  \\
		3 & \num{289}   & \HelmholtzUpperIII & \HelmholtzLowerIII & \HelmholtzRatioIII \\
		4 & \num{1089}  & \HelmholtzUpperIV  & \HelmholtzLowerIV  & \HelmholtzRatioIV  \\
		5 & \num{4225}  & \HelmholtzUpperV   & \HelmholtzLowerV   & \HelmholtzRatioV   \\
		6 & \num{16641} & \HelmholtzUpperVI  & \HelmholtzLowerVI  & \HelmholtzRatioVI  \\
		7 & \num{66049} & \HelmholtzUpperVII & \HelmholtzLowerVII & \HelmholtzRatioVII \\
		\bottomrule
	\end{tabular}
	\caption{%
		Discretization levels and number of (complex) unknowns for the 2D Helmholtz problem (\cref{subsection:numerical-experiments:Helmholtz}).
		Each level is obtained by a uniform refinement of the previous level.
		Also shown are the equivalence constants $\overline{c}$ and $\underline{c}$ observed on the dual Krylov subspace spanned by the columns of~$\aq{V_k}$ and their ratio, see \eqref{eq:equivalence-constants:on-krylov-subspace:Helmholtz}, at the final iteration of $\GMRES{A}{P^{-1}}{M^{-1}}{\aq{b}}{\pq{x_0}}$.
	}
	\label{table:Helmholtz2D:discretization-levels}
\end{table}

\section{Conclusion}
\label{section:conclusion}

Rederiving \gmres from first principles for $\cA \in \cL(X,\antiDualSpace{X})$ has led us to canonical \gmres, in which the preconditioner~$P$ determines the Krylov subspaces being built and the inner product~$M$ determines, through~$M^{-1}$, the norm in which the residual is minimized and measured.
This canonical setting makes the method independent of the basis and gives a common language for the variants in the literature.
For a suitable choice of~$M$, it also lets the residual norm, and with it the stopping criterion, keep its meaning under mesh refinement and across the physical parameters of a problem.
The Oseen experiment of \cref{subsubsection:numerical-experiments:Oseen:standard} shows that stopping in the standard $\ell_2$-norm, as common implementations of \gmres do, terminates the iteration prematurely, demonstrating an inappropriate measurement of accuracy, which increases as the mesh is refined.

On the other hand, we have shown that an additional role of the preconditioner~$P$ is to ensure that the method is working in proper physical units; \ie, $A \, P^{-1}$ is dimensionless so that its powers do not accumulate stray units.
We conjectured in \cite{Herzog:2021:1} and \cref{subsection:dimensional-consistency} that dimensional consistency is strongly related to robust convergence; the parameter study of \cref{subsection:numerical-experiments:Oseen:parameter-robustness} supports this, but a corresponding theorem is outstanding.

Viewing a square matrix~$A \in \C^{n \times n}$ as the representation of a map~$\cA \in \cL(X,\antiDualSpace{X})$ into the antidual space~$\antiDualSpace{X}$ reflects the prevalent case in applications, such as discretized partial differential equations.
It makes Hermitianness, or symmetry in the real case, a property independent of the basis.
This view is not specific to \gmres; it has proved fruitful for preconditioning \cite{Kirby:2010:1,MalekStrakos:2015:1,GuennelHerzogSachs:2014:1}, and it applies equally to other tasks in numerical linear algebra, such as eigenvalue problems, where a map from~$X$ to~$\antiDualSpace{X}$ leads to the generalized problem $A \, \pq{x} = \lambda \, M \, \pq{x}$ with an inner product~$M$.

A range of convergence results from the literature, based on eigenvalues, on the spectral and Schur decompositions, and on the field of values, remains valid in the canonical setting, once rephrased for the endomorphism $A \, P^{-1} \in \cL(\antiDualSpace{X})$ and the $M^{-1}$-inner product (\cref{section:convergence-analysis}).

Our implementation \cite{HerzogSoodhalter:2026:2} allows the user to specify the inner product~$M$ independently of the preconditioner~$P$.
It also allows residual subvector norms to be monitored individually, a feature relevant for saddle-point problems.
We hope that future implementations of \gmres will adopt both features, and, more broadly, that canonical \gmres will become the accepted view of the method, in research as well as in teaching.

\section*{Acknowledgments}

Roland Herzog would like to thank Lars Grüne (University of Bayreuth) for discussions related to \cref{corollary:optimal-H-normal}.
The authors would like to thank Axel Klawonn (University of Cologne) and Mark Embree (Virginia Tech) for helpful comments and pointers to related works in the literature.

\makeatletter
\@ifclassloaded{acta_2022}{%
}{%
	\section*{Use of AI}
}
\makeatother

Parts of this work were carried out with the assistance of the large language model Claude (Anthropic), used through Claude Code with the models Claude Sonnet~4.6, Opus~4.8, Sonnet~5, Opus~5, Fable~5.1 and Opus~5.5.
It contributed to drafting and revising prose, which the authors reviewed and edited.
It reviewed the manuscript for mathematical correctness and internal consistency and checked citations and pinpoint references against the cited sources; the authors examined every resulting suggestion before adopting it.
It assisted with the software, namely the \python reimplementation of \cref{algorithm:subgmres} originally written in \matlab, the assembly of the test problems in \firedrake, tests and corrections of both implementations, and the pipeline that produces the numerical experiments, as well as with the analysis of their results (see \cref{section:numerical-experiments}).
In addition, the equivalence statements of \cref{section:variants-of-gmres-in-the-literature} were verified numerically using test cases constructed by Claude.
The authors reviewed and verified all mathematical statements and take full responsibility for the content of this paper.

%% file: appendix.tex
\section{The Primal-Only Variant of Canonical \gmres}
\label{section:primal-only-gmres}

Throughout the paper we adhere to the convention that $A$ and $P$ are maps in $\cL(X,\antiDualSpace{X})$, which we believe is by far the more relevant setting from an applications point of view.
Only in \cref{subsection:case-A-endomorphism}, and in the discussion of \cite{PestanaWathen:2013:1} in \cref{section:variants-of-gmres-in-the-literature}, do we give up this standing convention and consider the case of a linear system $A \, \pq{x} = \pq{b}$, where $A \in \cL(X)$, so that the linear system and hence its residual are posed entirely in the primal space.
Likewise, the preconditioner $P$ is now an endomorphism of~$X$.
The inner product, on the other hand, remains a map $M \in \cL(X,\antiDualSpace{X})$, since it continues to represent a sesquilinear form on the primal space.

We refer to the resulting method as
\begin{equation}
	\label{eq:gmres-primal-calling-convention}
	\GMRESprimal{A}{P^{-1}}{M}{\pq{b}}{\pq{x_0}}
	,
\end{equation}
where the subscript names the space in which the residual and the Krylov vectors now live.
As in \eqref{eq:gmres-calling-convention}, the first three arguments are the maps the user must be able to apply.
Consequently, the third argument is~$M$ rather than $M^{-1}$: in the primal setting the inner product is applied \emph{forward}.
We retain $P^{-1}$ in the second argument, although $P$ and $P^{-1}$ are both endomorphisms of~$X$ here and either would be a valid choice, in order to convey that applying the preconditioner amounts to solving a linear system.

\begin{algorithm}[\protect{The primal-only variant of canonical \gmres for solving $A \, \pq{x} = \pq{b}$}] \hfill
	\label{algorithm:gmres-primal}
	\begin{algorithmic}[1]
		\Require $A \in \cL(X)$ invertible
		\Require right-hand side $\pq{b} \in X$
		\Require initial guess $\pq{x_0} \in X$
		\Require $M \in \cL(X,\antiDualSpace{X})$ HPD
		\Comment{$M$ represents a user-defined inner product in the space~$X$ and may be provided in the form of matrix-vector products $M \pq{v}$}
		\Require $P \in \cL(X)$ invertible
		\Comment{$P$ is a general \enquote{preconditioner} and may be provided in the form of matrix-vector products $P^{-1} \pq{v}$}
		\Ensure $\pq{x} \in X$ such that $\norm{\pq{r}}_M = \norm{\pq{b} - A \, \pq{x}}_M$ satisfies some convergence criteria
		\State Set $\pq{v_1} \coloneqq \pq{b} - A \, \pq{x_0}$
		\State Set $\aq{w_1} \coloneqq M \, \pq{v_1}$
		\State Set $\gamma \coloneqq \dual{\aq{w_1}}{\pq{v_1}}^{1/2} = \paren[auto](){\aqsup{w_1}{\transp} \complexconjugate{\pq{v_1}}}^{1/2}$
		\Comment{$\gamma = \norm{\pq{r_0}}_M$}
		\State Set $\vg \coloneqq \gamma$
		\Comment{initially, $\vg = \norm{\pq{r_0}}_M$}
		\State Set $\pq{v_1} \coloneqq \pq{v_1}/\gamma$
		\Comment{$\norm{\pq{v_1}}_M = 1$}
		\State Set $\aq{w_1} \coloneqq \aq{w_1}/\gamma$
		\Comment{$\norm{\aq{w_1}}_{M^{-1}} = 1$}
		\State Set $\pq{m} \coloneqq \pq{v_1}$
		\State Set $\eta_0 \coloneqq \gamma$
		\Comment{$\eta_0 = \norm{\pq{r_0}}_M$}
		\For{$\ell = 1, 2, \ldots$}
		\Comment{preconditioned Arnoldi loop}
		\State{Test for convergence}
		\State Set $\pq{z_\ell} \coloneqq P^{-1} \pq{v_\ell}$
		\Comment{preconditioned basis vector}
		\State Set $\pq{v_{\ell+1}} \coloneqq A \, \pq{z_\ell}$
		\Comment{new Krylov vector}
		\For{$j = 1, 2, \ldots, \ell$}
		\State Set $h_{j,\ell} \coloneqq \complexconjugate{\dual{\aq{w_j}}{\pq{v_{\ell+1}}}} = \aqsup{w_j}{\hermitian} \pq{v_{\ell+1}}$
		\Comment{orthogonalization coefficients}
		\State Set $\pq{v_{\ell+1}} \coloneqq \pq{v_{\ell+1}} - h_{j,\ell} \, \pq{v_j}$
		\Comment{$\pq{v_{\ell+1}} \perp_M \pq{v_j}$}
		\EndFor
		\State Set $\aq{w_{\ell+1}} \coloneqq M \, \pq{v_{\ell+1}}$
		\label{step:gmres-primal:dual-companion}
		\State Set $h_{\ell+1,\ell} \coloneqq \dual{\aq{w_{\ell+1}}}{\pq{v_{\ell+1}}}^{1/2} = \paren[auto](){\aqsup{w_{\ell+1}}{\transp} \complexconjugate{\pq{v_{\ell+1}}}}^{1/2}$
		\Comment{$h_{\ell+1,\ell} = \norm{\pq{v_{\ell+1}}}_M = \norm{\aq{w_{\ell+1}}}_{M^{-1}}$}
		\If{$h_{\ell+1,\ell} \neq 0$}
		\State Set $\pq{v_{\ell+1}} \coloneqq \pq{v_{\ell+1}}/h_{\ell+1,\ell}$
		\Comment{$\norm{\pq{v_{\ell+1}}}_M = 1$}
		\State Set $\aq{w_{\ell+1}} \coloneqq \aq{w_{\ell+1}}/h_{\ell+1,\ell}$
		\Comment{$\norm{\aq{w_{\ell+1}}}_{M^{-1}} = 1$}
		\EndIf
		\For{$j = 1, 2, \ldots, \ell-1$}
		\Comment{apply previous Givens rotations}
		\State Set $\xi_1 \coloneqq h_{j,\ell}$ and $\xi_2 \coloneqq h_{j+1,\ell}$
		\State Set $h_{j,\ell} \coloneqq c_j \, \xi_1 + s_j \, \xi_2$
		\State Set $h_{j+1,\ell} \coloneqq -\complexconjugate{s_j} \, \xi_1 + \complexconjugate{c_j} \, \xi_2$
		\EndFor
		\State Set $\alpha \coloneqq \paren[auto](){\abs{h_{\ell,\ell}}^2 + \abs{h_{\ell+1,\ell}}^2}^{1/2}$
		\State Set $c_\ell \coloneqq \abs{h_{\ell,\ell}} / \alpha$ and $s_\ell \coloneqq \sgn(h_{\ell,\ell}) \, \complexconjugate{h_{\ell+1,\ell}} / \alpha$
		\Comment{new Givens rotation}
		\State Set $h_{\ell,\ell} \coloneqq \sgn(h_{\ell,\ell}) \, \alpha$
		\State Set $h_{\ell+1,\ell}\coloneqq 0$
		\State Set $\vg \coloneqq \begin{pmatrix} \vg \\ -\complexconjugate{s_\ell} \, g_\ell \end{pmatrix} \in \C^{\ell+1}$
		\Comment{extend least-squares right-hand side}
		\State Set $g_\ell \coloneqq c_\ell \, g_\ell$
		\Comment{apply Givens rotation}
		\State Set $\eta \coloneqq \abs{g_{\ell+1}}$
		\Comment{$\eta = \norm{\pq{r_\ell}}_M$}
		\State Set $\pq{m} \coloneqq - s_\ell \, \pq{m} + c_\ell \, \pq{v_{\ell+1}}$
		\State Set $\vy_\ell \coloneqq [H]_{1:\ell,1:\ell}^{-1}\paren[auto][]{\vg}_{1:\ell}$
		\Comment{$[H]_{1:\ell,1:\ell}$ is upper triangular}
		\State Set $\pq{x_\ell} \coloneqq \pq{x_0} + P^{-1} [\pq{V}]_{:,1:\ell} \, \vy_\ell$
		\Comment{$[\pq{V}]_{:,1:\ell} = \begin{bmatrix} \pq{v_1}, \ldots, \pq{v_\ell} \end{bmatrix}$}
		\EndFor
	\end{algorithmic}
\end{algorithm}

Comparing \cref{algorithm:gmres-primal} with \cref{algorithm:gmres} line by line, the differences are ones of naming: the roles of the two sequences are interchanged, so that $\pq{v_\ell}$ is now primal and its companion $\aq{w_\ell}$ antidual; $M^{-1}$ is replaced by~$M$; and the Givens block together with the least-squares solve are literally unchanged.
Run on the same data, with the inner product supplied in the form each algorithm expects, the two produce the same Arnoldi basis, the same Hessenberg matrix and the same iterates.
One line, however, has to be written differently.
Both algorithms orthogonalize the new Krylov vector against the older ones, so both need a coefficient antilinear in the \emph{older} of its two arguments, and both in fact compute the inner product of the older vector with the new one, namely $\inner{\aq{v_j}}{\aq{v_{\ell+1}}}_{M^{-1}} = \aqsup{v_j}{\hermitian} M^{-1} \aq{v_{\ell+1}}$ in \cref{algorithm:gmres} and $\inner{\pq{v_j}}{\pq{v_{\ell+1}}}_M = \pqsup{v_j}{\hermitian} M \pq{v_{\ell+1}}$ here.
The duality pairing, though, is antilinear in its \pq{primal} argument, whichever vector that happens to be.
In \cref{algorithm:gmres} the older vector~$\pq{w_j}$ is the primal one, so the matrix entry is $h_{j,\ell} = \dual{\aq{v_{\ell+1}}}{\pq{w_j}}$.
Here the older vector~$\aq{w_j}$ is the antidual one, which is why the coefficient reads $h_{j,\ell} = \complexconjugate{\dual{\aq{w_j}}{\pq{v_{\ell+1}}}} = \aqsup{w_j}{\hermitian} \pq{v_{\ell+1}}$.
The remaining two pairings are unaffected: each is a squared norm and therefore real, so the placement of the conjugate is immaterial there.
The conjugate is thus a feature of the notation rather than of the computation.

We add a word on the basis independence of \cref{algorithm:gmres-primal}, since the argument of \cref{remark:basis-independence} does not carry over verbatim.
	There, $A$, $P$ and $M$ all represented linear maps in $\cL(X,\antiDualSpace{X})$ and therefore all obeyed one and the same Hermitian congruence.
Here they do not.
Under a change of basis, with a primal coefficient vector transforming as $\pq{x} \mapsto S^{-1} \pq{x}$ and an antidual one as $\aq{\xi} \mapsto S^\hermitian \aq{\xi}$, the endomorphisms' representation matrices transform by \emph{similarity},
\begin{equation*}
	A \mapsto S^{-1} \! A \, S
	\quad \text{and} \quad
	P \mapsto S^{-1} \! P S
	,
\end{equation*}
whereas $M \in \cL(X,\antiDualSpace{X})$, representing an inner product, still transforms by Hermitian \emph{congruence}, $M \mapsto S^\hermitian \! M S$.
Two different laws are thus at work.
The similarity law gives $A \, P^{-1} \mapsto S^{-1} \! A \, P^{-1} S$, so the Krylov subspaces transform as $\krylov{k}{A \, P^{-1}}{\pq{r_0}} \mapsto S^{-1} \krylov{k}{A \, P^{-1}}{\pq{r_0}}$; the congruence law is precisely what leaves the residual norm
\begin{equation*}
	\norm{\pq{r}}_M^2
	=
	\pqsup{r}{\hermitian} M \pq{r}
	\mapsto
	\paren[big](){S^{-1} \pq{r}}^\hermitian \paren[big](){S^\hermitian \! M S} \paren[big](){S^{-1} \pq{r}}
	=
	\pqsup{r}{\hermitian} M \pq{r}
\end{equation*}
unchanged.
Transforming the data accordingly, $\pq{b} \mapsto S^{-1} \pq{b}$ and $\pq{x_0} \mapsto S^{-1} \pq{x_0}$, the iterates and residuals produced by \cref{algorithm:gmres-primal} satisfy $\pq{x_k} \mapsto S^{-1} \pq{x_k}$ and $\pq{r_k} \mapsto S^{-1} \pq{r_k}$, and the residual norms and the stopping criterion are unaffected.
The caveat of \cref{remark:basis-independence} applies verbatim: fixing $M = \idmatrix$ ties the residual measurement to one particular basis.

\section{Linear Systems with Values in the Dual Space}
\label{section:linear-systems-dual-space}

Suppose that $X$ is a finite-dimensional complex vector space with dual space~$\dualSpace{X}$ and antidual space~$\antiDualSpace{X}$.
Any linear system $\cA \, \pq{\bx} = \aq{\bb}$ with $\cA \in \cL(X,\antiDualSpace{X})$ and $\aq{\bb} \in \antiDualSpace{X}$ can be equivalently rewritten as a linear system into the dual space and vice versa, so there is no loss in generality in our preference of the antidual.
In fact, as we argued in \cref{subsection:why-the-antidual-space}, the antidual is the more natural choice from the perspective of numerical linear algebra.

The conversion between the dual and the antidual formulations of a linear system requires the introduction of an additional structure, an abstract conjugation operation on~$X$.
Conjugation is an antilinear involution; \ie, $\Phi \colon X \to X$ such that $\Phi^2 = \id_X$ and $\Phi(\alpha \, \pq{\bx}) = \complexconjugate{\alpha} \, \Phi(\pq{\bx})$ for all $\alpha \in \C$ and $\pq{\bx} \in X$.
This extends the notion of conjugation of complex scalars to elements of a complex vector space.
A conjugation $\Phi \colon X \to X$ on the primal space~$X$ induces the linear pull-back $\Phi^\sharp \colon \antiDualSpace{X} \ni \aq{\bxi} \mapsto \aq{\bxi} \circ \Phi \in \dualSpace{X}$, which then serves as a bijection between the antidual space~$\antiDualSpace{X}$ and the dual space~$\dualSpace{X}$.
Given a conjugation~$\Phi$, we can write $\cA \, \pq{\bx} = \aq{\bb}$ with $\cA \in \cL(X,\antiDualSpace{X})$ and $\aq{\bb} \in \antiDualSpace{X}$ equivalently as the linear system $\cA^\sharp \pq{\bx} = \aqsup{\bb}{\sharp}$, where $\cA^\sharp \coloneqq \Phi^\sharp \circ \cA \in \cL(X,\dualSpace{X})$ and $\aqsup{\bb}{\sharp} \coloneqq \Phi^\sharp(\aq{\bb}) \in \dualSpace{X}$.

A conjugation map~$\Phi$ also induces a \emph{real structure} on~$X$, namely it allows the unique decomposition of any vector into its real part $\Re \pq{\bx} \coloneqq \frac{1}{2} (\Phi(\pq{\bx}) + \pq{\bx})$ and its imaginary part $\Im \pq{\bx} \coloneqq \frac{1}{2 \, \iu} (\pq{\bx} - \Phi(\pq{\bx}))$, yielding $\pq{\bx} = \Re \pq{\bx} + \iu \, \Im \pq{\bx}$.
Provided that a real basis $\family{\pq{\bvarphi_j}}$ of~$X$ is chosen, satisfying $\Phi(\pq{\bvarphi_j}) = \pq{\bvarphi_j}$, the representation matrix of~$\Phi$ is the identity matrix, and the linear systems $\cA \, \pq{\bx} = \aq{\bb}$ and $\cA^\sharp \pq{\bx} = \aqsup{\bb}{\sharp}$ on the matrix-vector level both read $A \, \pq{x} = \aq{b}$.

The Helmholtz problem of \cref{subsection:numerical-experiments:Helmholtz} is an instance of precisely this situation, and it is the typical one.
Its finite element space is the complexification of a real space: the discretization uses piecewise affine, globally continuous basis functions, which are real-valued, and the assembly is carried out in real arithmetic, producing the real matrices $K$, $M_\Omega$ and $M_{\textup{open}}$.
Only afterwards are the complex data formed, as $A = K - k^2 M_\Omega - \iu \, k \, M_{\textup{open}}$ for the system matrix, and likewise for the preconditioner~$P$ and the inner product~$M$.
The nodal basis is therefore a real basis in the sense above, for the conjugation~$\Phi$ acting on coefficient vectors by complex conjugation, and the representation matrix of the pull-back~$\Phi^\sharp$ is the identity.
Consequently the antidual and the dual reading of the discretized Helmholtz problem share one and the same representation matrix and one and the same right-hand side.
The assembled system $A \, \pq{x} = \aq{b}$ carries no trace of which of the two it came from --- which is the point already made in \cref{subsection:why-the-antidual-space}: on the matrix-vector level the two conventions are indistinguishable, and what separates them is only the mapping properties one has in mind, together with the transformation behavior these entail.

Two qualifications keep this coincidence in proportion.
First, it is tied to the basis.
The two representation matrices continue to agree under a change of basis exactly when $\complexconjugate{S} = S$, since the antidual one transforms as $A \mapsto S^\hermitian \! A S$ and the dual one as $A \mapsto S^\transp \! A S$; a real change of basis preserves the agreement, a genuinely complex one destroys it.
Second, for this example the agreement extends to the inner product as well: $M = K + k^2 M_\Omega$ is real, so the inner product it induces on the dual space, represented by $M^{-\transp}$, coincides with the one it induces on the antidual space, represented by $M^{-1}$; \cf the comparison table in \cref{subsection:why-the-antidual-space}.
The two conventions therefore agree completely here, and nothing in the computation could distinguish them.
We note in passing that $A$ is complex symmetric but not Hermitian, which is a property of the Helmholtz operator and not of the convention chosen to represent it.